\documentclass[twoside,11pt]{article}

\usepackage{graphicx}
\usepackage{placeins}
\usepackage{needspace}
\usepackage[english]{babel}
\usepackage{amsmath}
\usepackage{amsthm}
\usepackage{amsfonts}
\usepackage{amssymb}
\usepackage{mathrsfs}
\usepackage{mathtools}
\usepackage{bm}
\usepackage{enumitem}
\usepackage{booktabs}
\usepackage{cite}
\usepackage[colorlinks=true]{hyperref}

\hypersetup{linkcolor=blue,citecolor=blue,urlcolor=blue,
  pdftitle={Cylindrical wave fronts for scalar viscous conservation laws in n-D cylinder: Part I. Existence},
  pdfauthor={Yang Cai, Changchun Liu, Ming Mei}}
\setlist{itemsep=2pt,topsep=4pt}
\allowdisplaybreaks[3]
\numberwithin{equation}{section}

\newtheorem{lemma}{Lemma}[section]
\newtheorem{theorem}{Theorem}[section]
\newtheorem{proposition}{Proposition}[section]
\newtheorem{corollary}{Corollary}[section]
\theoremstyle{remark}
\newtheorem{remark}{Remark}[section]
\theoremstyle{definition}

\newcommand{\norm}[1]{\left\lVert #1\right\rVert}

\newcommand{\ip}[2]{\left\langle #1,#2\right\rangle}
\title{\vspace*{-54pt}{Cylindrical wave fronts for scalar viscous conservation laws in  cylinder: Part I. Existence in $n$-$D$}
\footnotetext{\small $^\dagger$ Corresponding author. $^*$ Corresponding author.}
\footnotetext{\small E-mail addresses: caiyang23@mails.jlu.edu.cn (Y. Cai), liucc@jlu.edu.cn (C. Liu), ming.mei@mcgill.ca (M. Mei). \ \ }}

\author{{Yang Cai$^1$, Changchun Liu$^{1,\dagger}$, Ming Mei$^{2,3,4,*}$}\\[2mm]
\small\it $^1$School of Mathematics, Jilin University, Changchun, 130012,  China \\
\small\it $^2$School of Mathematics and Statistics, and Jiangxi Center of Applied Mathematics,\\
\small\it Jiangxi Normal University, Nanchang, Jiangxi, 330022, China \\
\small\it $^3$Department of Mathematics, Champlain College Saint-Lambert,\\
\small\it Saint-Lambert, Quebec, J4P 3P2, Canada\\
\small\it $^4$Department of Mathematics and Statistics, McGill University,\\
\small\it Montreal, Quebec, H3A 2K6, Canada}
\date{}

\begin{document}
\maketitle
\vspace{-22pt}

\begin{abstract}
In this paper, we consider the scalar viscous conservation law
\[
u_t-\Delta u+\bigl(f(u)+\alpha(y)\bigr)u_{x_1}=0,
\qquad (x_1,y)\in\Sigma:=\mathbb R\times\omega,
\]
where $\Sigma=\mathbb R\times\omega$ is a cylinder with a cross section $\omega\subset\mathbb R^{n-1}$ which is  bounded and connected  with smooth boundary.  The main purpose of this paper is to prove the existence and uniqueness of cylindrical wave fronts $U(x_1+c_*t,y)$ connecting $0$ and $1$. Inspired by Berestycki-Nirenberg's constructing technique of cylindrical fronts for reaction--diffusion equations by approximation on finite cylinders and
 the sliding method to establish waves' axial monotonicity [{\it Ann. Inst. H. Poincar\'e C Anal. Non Lin\'eaire}, 9(5) (1992), 497-572], we succeed in obtaining the cylindrical wave fronts for the scalar viscous conservation law. However, different from  Berestycki-Nirenberg's study of cylindrical wave fronts for reaction-diffusion equations, the nonlinear convection effect makes the finite-cylindrical construction relate to axial derivatives, which possess some singularity at
 the corner junctions of Dirichlet and Neumann boundaries. In order to overcome such a difficulty, we propose a new technique for topological method to Fredholm operators on the infinite cylinder, and present some new ideas  for the application of open-closed set theory and relative topology theory.


\indent \textbf{AMS (2020) Subject Classification}: 35C07,  35K55, 35B40, 47A53.

\end{abstract}

\tableofcontents

\section{Introduction}\label{sec:introduction}

In this series of studies, we consider the scalar viscous conservation law
\begin{equation}\label{new1}
u_t-\Delta u+\bigl(f(u)+\alpha(y)\bigr)u_{x_1}=0,
\qquad (x_1,y)\in\Sigma:=\mathbb R\times\omega,
\end{equation}
where $x_1$ is the axial coordinate and $y$ the transverse variable.
The cross-section $\omega\subset\mathbb R^{n-1}$ is bounded and connected
with $C^\infty$ boundary, and $\alpha\in C^0(\overline\omega)$.
The flux term $f(u)u_{x_1}=\partial_{x_1}H(u)$,
with $H'=f$, represents nonlinear axial transport. The field
$\alpha(y)e_1$ supplies an additional prescribed axial shear flow.
It is tangent to the lateral boundary and independent of $x_1$, so its
contribution is $\partial_{x_1}(\alpha(y)u)$. The total conservative flux
is $\bigl(H(u)+\alpha(y)u\bigr)e_1-\nabla u$.

\begin{figure}[htbp]
\centering
\includegraphics[width=.76\textwidth]{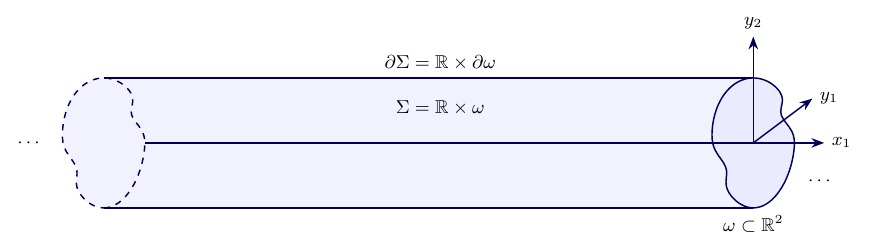}
\caption{A finite portion of the three-dimensional infinite cylinder
	\(\Sigma=\mathbb R\times\omega\). The cross-section shown is illustrative.
	The theorem allows \(\omega\) to be any bounded, connected domain with
	smooth boundary.}
\label{fig:existence-cylinder}
\end{figure}

A physical source of this shear is a pressure-driven viscous flow through
a pipe: friction at stationary walls creates a nonuniform axial velocity.
For example, in a circular pipe of radius $R$, a constant pressure gradient
$G=-\partial_{x_1}p>0$ gives
$\alpha(y)=G(R^2-|y|^2)/(4\mu)$, where $\mu>0$ is dynamic viscosity.
Between parallel walls at $y=0,\ell$, the corresponding profile is
$\alpha(y)=Gy(\ell-y)/(2\mu)$;
see \cite[Section~2.2.3]{TongFluids}.
Figure~\ref{fig:existence-cylinder} illustrates the cylinder in three dimensions.

In the present paper, as the first part of this series of studies,  we investigate the existence and uniqueness of  the  traveling waves  $u(t,x_1,y)=U(x_1+ct,y)$ connecting $0$ and $1$ to  \eqref{new1} in the cylinder $\Sigma$ by imposing the homogeneous Neumann condition on the lateral boundary, where $c$ is the wave speed.
The solution  $u(t,x_1,y)=U(x_1+ct,y)$ connecting $0$ and $1$ to  \eqref{new1} in the cylinder $\Sigma$ is called a {\it cylindrical wave front}: its profile may depend
on $y\in \omega$ as well as the moving coordinate $x_1+ct\in \mathbb R$. A front independent of $y$
is called a {\it planar traveling wave}.
The stability of these traveling waves is studied in Part II \cite{CaiLiuMei}.

Relabeling the moving coordinate $x_1+ct$ as $x_1$, we obtain
the following equation for the cylindrical wave fronts $U(x_1,y)$ in the cylinder $\Sigma$ with the homogeneous Neumann condition:
\begin{equation}\label{1-1}
\begin{cases}
-\Delta U+\bigl(f(U)+\alpha(y)+c\bigr)U_{x_1}=0,\quad\text{in }\Sigma,\\
\partial_\nu U=0,\quad\text{on }\partial\Sigma,\\
U(-\infty,y)=0,\quad U(+\infty,y)=1.
\end{cases}
\end{equation}
The end-state limits are understood to be uniform in
$y\in\overline\omega$. The nonlinearity in \eqref{1-1} is of Burgers type
and appears in the first-order axial term $f(U)U_{x_1}$.

\begin{figure}[!htbp]
\centering
\includegraphics[width=.62\textwidth]{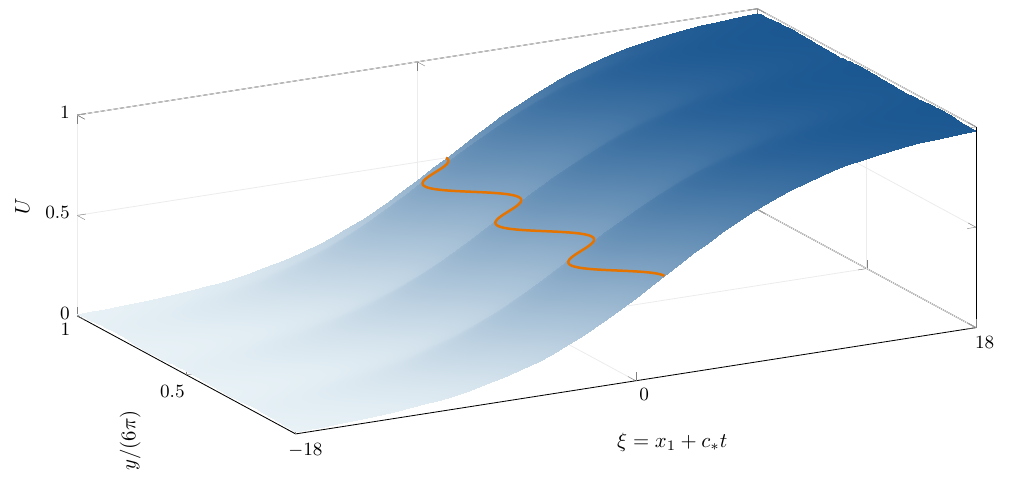}
\caption{Numerical cylindrical front in two dimensions for $f(u)=-u$,
$\alpha(y)=2+\tfrac32\cos y$, and $\omega=(0,6\pi)$, connecting $0$ to $1$.
The speed parameter is $c=-3/2$, with $\xi=x_1+ct$.
The orange curve marks $U=1/2$.}
\label{fig:existence-front}
\end{figure}

For a direct visualization of cylindrical front, we use a
two-dimensional example in Figure~\ref{fig:existence-front}.
\FloatBarrier

Throughout the paper we impose the standing assumptions
\begin{equation*}\tag{H}\label{H}
	\begin{gathered}
		\omega\subset\mathbb{R}^{n-1}\ \text{is bounded and connected with }C^\infty\text{ boundary},\\
		\alpha\in C^0(\overline\omega),\qquad
		f\in C^3(\mathbb{R}),\qquad f'(s)<0\ \ (0\le s\le1).
	\end{gathered}
\end{equation*}
We also define
\[
H(s):=\int_0^s f(r)\,\mathrm{d} r,
\qquad
\bar\alpha:=\frac1{|\omega|}\int_\omega \alpha(y)\,\mathrm{d} y.
\]

Travelling fronts in infinite cylinders have a long history, especially for reaction--diffusion and combustion models. Among the early multidimensional existence results, Gardner \cite{Gardner1986} studied travelling waves for an initial--boundary value problem in several space dimensions. In a two-dimensional flame-propagation model, Berestycki and Larrouturou \cite{BerestyckiLarrouturou1989} considered a semilinear elliptic equation in an infinite strip and established travelling-wave existence through a normalization and topological-degree argument. Berestycki, Larrouturou and Lions \cite{BerestyckiLarrouturouLions1990} subsequently treated a multidimensional flame-propagation model with a prescribed transverse axial flow. Berestycki and Nirenberg \cite{BerestyckiNirenberg1990Qualitative,BerestyckiNirenberg1991Sliding,BerestyckiNirenberg1992} then developed a systematic theory for semilinear fronts in cylinders, including existence, uniqueness, axial monotonicity and precise asymptotic behavior.

Concerning wave fronts in heterogeneous or periodic media, Xin \cite{Xin1992} proved the existence of planar flame fronts for reaction--diffusion--convection equations with periodic diffusion and convection coefficients by a continuation argument combining spectral theory and maximum-principle methods, and later studied existence, nonexistence and front propagation in periodic media \cite{Xin1993}. Hamel \cite{Hamel1997I,Hamel1997II} considered reaction--convection--diffusion equations in infinite cylinders without axial translation invariance. For periodic domains and periodic diffusion/advection fields, Berestycki and Hamel \cite{BerestyckiHamel2002} developed an existence, uniqueness and monotonicity theory for pulsating fronts. Other studies of perturbative constructions include the work by Heinze \cite{Heinze2001} for travelling waves in periodically perforated domains from a nondegenerate homogenized wave by an implicit-function argument, and the work by Bages and Martinez \cite{BagesMartinez2009} for ignition-type periodic advection--reaction--diffusion equations.

On the other hand, a functional-analytic approach based on solvability and Fredholm properties provides another useful perspective. Volpert, Ka\'zmierczak, Massot and Peradzy\'nski \cite{VolpertEtAl2002} derived solvability conditions for elliptic problems with non-Fredholm operators and used them, together with the implicit-function theorem, to prove persistence of travelling waves under spatially periodic perturbations. Texier-Picard and Volpert \cite{TexierPicardVolpert2003} studied Fredholmness, properness and topological degree for reaction--diffusion--convection problems in unbounded cylinders, with applications to bifurcation and existence of convective waves.

Berestycki and Nirenberg \cite{BerestyckiNirenberg1992} developed the technique of finite-cylinder construction to
establish the existence of cylindrical wave fronts for reaction-diffusion equations with Dirichlet conditions on the end faces and Neumann
condition on the lateral boundary, by passing the approximated finite-cylinders to the infinite cylinder.
  Therein,  in order to
establish axial monotonicity by the sliding theorem, the crucial step is to obtain the uniform Lipschitz continuity for
the elliptic operator without convection in the zeroth- and first-order variables
\cite[condition~(1.23) and Theorem~2.4]{BerestyckiNirenberg1991Sliding}.

 For our modeling equation \eqref{new1}, the main issue of this paper is to investigate the structure of cylindrical wave fronts to \eqref{new1}. The adopted approach is still the  Berestycki-Nirenberg's constructing technique of cylindrical fronts for reaction--diffusion equations by approximation on finite cylinders and
 the sliding method to establish waves' axial monotonicity
 \cite{BerestyckiNirenberg1992}. However,  different from  Berestycki-Nirenberg's study of cylindrical wave fronts for reaction-diffusion equations, the nonlinear convection effect makes the finite-cylindrical construction relate to axial derivatives, which possess some singularity at
 the corner junctions of Dirichlet and Neumann boundaries. In fact,  for \eqref{1-1}, the nonlinear convection $f(U)U_{x_1}$ is uniformly
Lipschitz in $U_{x_1}$ for $0\le U\le1$, whereas
$\partial_U \bigl(f(U)U_{x_1}\bigr) =f'(U)U_{x_1}$, so its Lipschitz bound in $U$ involves
$|U_{x_1}|$, where such  derivatives $|U_{x_1}|$ cause some singularities when $(x_1,y)$ is near the sharp corner of finite-cylinders, the corner of $x_1$-surface  and the $y$-cross-section $\omega$, in the constructive approximation.  To establish the boundary estimates on such corners is  necessary but challenging.

  In order to overcome such a difficulty, we apply the topological  method of continuity with some new development,
by using an open-and-closed argument in the continuation parameter.
Precisely, starting from the planar front for the constant coefficient
\(\bar\alpha\), we vary the transverse coefficient from \(\bar\alpha\)
to \(\alpha(y)\) along a mean-preserving path indexed by
\(\tau\in[0,1]\). Let \(\mathcal S\) be the set of parameters for which
a normalized cylindrical wave front exists. The planar front gives
\(0\in\mathcal S\). We show that \(\mathcal S\) is both open and closed
relatively to \([0,1]\). Since \([0,1]\) is connected, it follows that
\(\mathcal S=[0,1]\), so a front exists at \(\tau=1\).

\Needspace{3\baselineskip}
The key step in proving openness is to show that the linearization,
augmented by a phase condition that fixes axial translations, is
invertible in two-sided exponentially weighted Sobolev spaces.
This allows us to apply the implicit function theorem near any existing
normalized front. For closedness, local elliptic compactness gives a
limiting profile, and the axial first integral \eqref{8-4} in Proposition~\ref{proposition 8.1} is used to recover its prescribed end states.

We introduce the mean-preserving path
\begin{equation}\label{1-4}
 \alpha_\tau(y):=(1-\tau)\bar\alpha+\tau\alpha(y),
 \qquad 0\le\tau\le1.
\end{equation}
For a parameter $\tau$, we study
\begin{equation}\label{1-5}
 \begin{cases}
 -\Delta u+\bigl(f(u)+\alpha_\tau(y)+c\bigr)u_{x_1}=0, \quad \text{in }\Sigma,\\
 \partial_\nu u=0, \quad \text{on }\partial\Sigma,\\
 u(-\infty,y)=0,\quad u(+\infty,y)=1.
 \end{cases}
\end{equation}

With the convention $U(x_1+ct,y)$, the signed propagation speed in
the $e_1$ direction is $-c$. Theorem~\ref{theorem 4.1} determines the
speed parameter of every cylindrical front of \eqref{1-5}:
\begin{equation}\label{1-6}
 c=c_*:=-H(1)-\bar\alpha
 =-\int_0^1 f(s)\,\mathrm{d} s-\frac1{|\omega|}\int_\omega\alpha(y)\,\mathrm{d} y.
\end{equation}
Since the path \eqref{1-4} preserves the mean of $\alpha_\tau$,
$c_*$ is independent of $\tau$. In the continuation argument
developed in Sections~\ref{sec:local-continuation}--\ref{sec:global-continuation},
we fix $c=c_*$.

Notice that strict monotonicity of $f$ implies
\begin{equation}\label{1-7}
 f(0)+\bar\alpha+c_*=f(0)-H(1)>0,
 \qquad
 f(1)+\bar\alpha+c_*=f(1)-H(1)<0.
\end{equation}
To fix translations, we define the smooth average phase by
\begin{equation}\label{1-8}
 \Phi(u):=\frac1{|\omega|}\int_\omega u(0,y)\,\mathrm{d} y-\frac12.
\end{equation}
Let $\mathcal S\subset[0,1]$ be the set of $\tau$ for which \eqref{1-5}, with $c=c_*$, admits a normalized front satisfying
\[
 \Phi(u)=0,
 \qquad
 0<u<1,
 \qquad
 u_{x_1}>0.
\]

At $\tau=0$, the planar profile satisfies
\[
U'=H(U)-UH(1).
\]
Theorem~\ref{theorem 8.1} constructs its strictly increasing
connecting solution, so $0\in\mathcal S$. To reach $\tau=1$, we
prove that $\mathcal S$ is open and closed relative to $[0,1]$.

For openness, fix $\tau_0\in\mathcal S$ and look for a nearby
profile $U=u_{\tau_0}+h$ in a two-sided exponentially weighted
Sobolev space. The axial translation of $u_{\tau_0}$ gives a kernel
direction of the linearized equation. We fix this freedom with the
phase condition \eqref{1-8}. The key step is to prove that the
augmented linearization $D_h\mathscr G(0,\tau_0)=(L,\ell)$ is an
isomorphism with the equation component posed in the zero-integral
subspace. Theorem~\ref{theorem 6.2} establishes Fredholmness, and
Theorem~\ref{theorem 7.2} gives the isomorphism after identifying the
kernel and range. The implicit function theorem then gives normalized
fronts for nearby parameters. For closedness, local elliptic compactness
gives a limiting profile. Monotonicity and the axial first integral \eqref{8-4} in Proposition~\ref{proposition 8.1} allow us to recover the prescribed end states.

\begin{theorem}\label{theorem 1.1}
Under the standing assumptions \eqref{H}, problem \eqref{1-5} at $\tau=1$ admits a cylindrical wave front
\[
 u\in W^{2,p}_{\mathrm{loc}}(\overline\Sigma)\cap C^1(\overline\Sigma),
 \qquad\text{for some }p>n,
\]
with speed parameter $c_*$ given by \eqref{1-6}, such that
\[
 0<u<1,
 \qquad
 u_{x_1}>0,
 \qquad
 u(-\infty,\cdot)=0,
 \qquad
 u(+\infty,\cdot)=1.
\]
The profile is unique up to translation in $x_1$.
\end{theorem}

\paragraph{Notation.}
We write $x=(x_1,y)\in\Sigma=\mathbb R\times\omega$, where
$e_1=(1,0,\cdots,0)$ is the axial unit vector. The symbol $\nu$ denotes
the outward unit normal on $\partial\omega$, identified with $(0,\nu)$
on $\partial\Sigma=\mathbb R\times\partial\omega$. For a multi-index
$\gamma\in\mathbb N^n$, we use the notation $D^\gamma$ for weak
derivatives. If $1<p<+\infty$, then $p'=p/(p-1)$ is the conjugate exponent.
Unless a complexification is explicitly used in the spectral analysis,
all function spaces are over $\mathbb R$. In complex Hilbert spaces,
we use $(v,w)_{L^2}=\int v\overline w$.

For an open set $D$, $L^p(D)$ is the space of measurable functions
with finite norm
\[
\|v\|_{L^p(D)}=
\begin{cases}
	\left(\displaystyle\int_D |v(x)|^p\,\mathrm{d}x\right)^{1/p},
	&1\le p<+\infty,\\[1ex]
	\operatorname*{ess\,sup}_{x\in D}|v(x)|,&p=+\infty.
\end{cases}
\]
For $k\in\mathbb N$, the Sobolev space is
\[
W^{k,p}(D):=
\{v\in L^p(D):D^\gamma v\in L^p(D)\text{ for }|\gamma|\le k\},
\qquad
\|v\|_{W^{k,p}(D)}:=\sum_{|\gamma|\le k}\|D^\gamma v\|_{L^p(D)}.
\]
In particular, $H^k(D):=W^{k,2}(D)$; the displayed norm is equivalent
to the usual Hilbert norm. Local regularity up to the lateral boundary
is expressed by
\[
W^{k,p}_{\mathrm{loc}}(\overline\Sigma)
:=\{v:\ v|_{I\times\omega}\in W^{k,p}(I\times\omega)
\text{ for every bounded open interval }I\Subset\mathbb R\}.
\]
The space $C^k(\overline\Sigma)$ consists of functions whose derivatives
up to order $k$ extend continuously to the lateral boundary.
We write
\[
C_b^k(\overline\Sigma)
:=\left\{v\in C^k(\overline\Sigma):
\|v\|_{C_b^k}:=\sum_{|\gamma|\le k}
\sup_{\overline\Sigma}|D^\gamma v|<+\infty\right\}.
\]
For $0<\theta<1$, define
\[
C_b^{1,\theta}(\overline\Sigma)
:=\{v\in C_b^1(\overline\Sigma):[\nabla v]_{\theta}<+\infty\},
\qquad
[\nabla v]_{\theta}:=
\sup_{\substack{x,z\in\overline\Sigma\\x\ne z}}
\frac{|\nabla v(x)-\nabla v(z)|}{|x-z|^\theta},
\]
with norm
\[
\|v\|_{C_b^{1,\theta}}
:=\|v\|_{C_b^1}+[\nabla v]_{\theta}.
\]
We use the analogous local notation $C_{\mathrm{loc}}^{1,\theta}$
on bounded axial slabs. The subscript $N$ indicates a homogeneous
Neumann condition, for example
\[
W_N^{2,p}(\omega):=
\{v\in W^{2,p}(\omega):\partial_\nu v=0\text{ on }\partial\omega\},
\]
with the boundary condition understood in the Sobolev trace sense.
On $\Sigma$, the Neumann condition is imposed on the lateral boundary.

Let $\rho=\rho(x_1)$ be smooth with bounded first and second derivatives.
For $1<p<+\infty$ and $k=0,1,2$, define
\[
W^{k,p}_\rho(\Sigma)
:=\{v\in W^{k,p}_{\mathrm{loc}}(\overline\Sigma):
e^\rho D^\gamma v\in L^p(\Sigma)\text{ for }|\gamma|\le k\},
\]
with the derivative-weight norm
\begin{equation}\label{1-2}
	\|v\|_{W^{k,p}_\rho}
	:=\sum_{|\gamma|\le k}\|e^\rho D^\gamma v\|_{L^p(\Sigma)}.
\end{equation}
Thus the weight is applied after differentiation. We set
\[
\begin{aligned}
	L^p_\rho(\Sigma)&:=W^{0,p}_\rho(\Sigma),
	&H^k_\rho(\Sigma)&:=W^{k,2}_\rho(\Sigma),\\
	X^p_\rho:=W^{2,p}_{\rho,N}(\Sigma)
	&:=\{v\in W^{2,p}_\rho(\Sigma):\partial_\nu v=0\},
	&Y^p_\rho&:=L^p_\rho(\Sigma).
\end{aligned}
\]
Multiplication by $e^\rho$ is an isomorphism from
$W^{2,p}_\rho(\Sigma)$ onto $W^{2,p}(\Sigma)$, and
\begin{equation}\label{1-3}
	\|e^\rho v\|_{W^{2,p}(\Sigma)}
	\asymp \sum_{|\gamma|\le2}\|e^\rho D^\gamma v\|_{L^p(\Sigma)}.
\end{equation}
For fixed $n$ and $p$, the equivalence constants depend only on
$\|\rho'\|_{L^\infty}$ and $\|\rho''\|_{L^\infty}$.
Since $\rho$ is axial, multiplication by $e^\rho$ also preserves
the lateral Neumann condition. The common two-sided exponential weight
used below is specified in \eqref{5-11}--\eqref{5-12} in
Section~\ref{sec:local-continuation}.

For Banach spaces $X,Y$, $\mathcal L(X,Y)$ and $\mathcal K(X,Y)$
denote the bounded and compact linear operators from $X$ to $Y$,
respectively. We abbreviate $\mathcal L(X):=\mathcal L(X,X)$ and
$\mathcal K(X):=\mathcal K(X,X)$. The notation $A\asymp B$ means
$cB\le A\le CB$ for some constants $0<c\le C<+\infty$ independent
of the variables under consideration. Finally, $C$ denotes a positive
constant whose value may change from line to line; any relevant
parameter dependence will be specified.

The paper is organized as follows. Sections~\ref{qual:sec:exponential-decay}--\ref{qual:sec:monotonicity-uniqueness} establish the decay, spatial asymptotics, monotonicity, speed and uniqueness results for cylindrical fronts. Section~\ref{sec:local-continuation} constructs a common two-sided weight from the endpoint exponents, establishes the weighted regularity of the axial derivative, and formulates the local perturbation problem. Section~\ref{sec:endpoint-fredholm} constructs the endpoint inverses and proves Fredholmness. Section~\ref{sec:linear-invertibility} identifies the kernel and cokernel, proves the phase-augmented isomorphism, and concludes openness. Section~\ref{sec:global-continuation} proves nonemptiness and closedness and completes the continuation.

The following three sections establish the qualitative and asymptotic properties
of cylindrical fronts for a general transversely varying coefficient $\alpha(y)$,
conditional on the existence of a front. These results will be used in
the subsequent continuation and Fredholm arguments.

\section{Exponential decay of solutions}\label{qual:sec:exponential-decay}
In this section we study the decay of cylindrical fronts in $\Sigma$. Specifically, let $u$ solve
\begin{equation}
	\label{2-1}
	\begin{cases}
		-\Delta u+\left(f(u)+\alpha(y)+c\right)u_{x_1}=0,\quad\text{in}~\Sigma,
		\\
		\partial_\nu u=0,\quad \text{on }\partial\Sigma,
		\\
		u(-\infty,y)=0,~u(+\infty,y)=1,
	\end{cases}
\end{equation}
where $f\in C^0([0,1])$, $c$ is a constant (wave speed), $\alpha\in C^0(\overline\omega)$ and $u\in W^{2,p}_{\mathrm{loc}}(\overline\Sigma)$ for $p>n$. The maximum principle and the Hopf lemma give $0<u<1$ in $\overline\Sigma$. Let us define the half-cylinders by
\begin{equation}\label{half-cylinders}
	\Sigma^-:=(-\infty,0) \times \omega, \ \mbox{ and }  \
	\Sigma^+:=(0,\infty) \times \omega.
\end{equation}
We first study the decay of $u$ on the half-cylinder $\Sigma^-$. Let $a,\beta\in C^0(\overline\omega)$ and let us consider the linear equation
\begin{equation}\label{2-2}
\begin{cases}
\Delta w-\beta(y)w_{x_1}-a(y)w=0,\quad\text{in}~\Sigma,\\
\partial_\nu w=0,\quad\text{on }\partial\Sigma.
\end{cases}
\end{equation}
We seek the solutions with spatial exponential decay in the form:
\begin{equation}\label{2-3}
w=e^{\lambda x_1}\psi(x_1,y),~\partial_\nu\psi=0,\quad\text{for}~y\in \partial\omega,
\end{equation}
where $\psi(x_1,y)$ is a polynomial in $x_1$:
\begin{equation}\label{2-4}
\psi(x_1,y)=x_1^k\psi_k(y)+x_1^{k-1}\psi_{k-1}(y)+\cdots+\psi_0(y),\qquad \psi_k\not\equiv0.
\end{equation}
Substitution gives a system of $k+1$ linear elliptic problems for $\psi_0,\cdots,\psi_k$, depending on the parameter $\lambda$:
\[
\begin{gathered}
(\Delta_y+\lambda^{2}-\lambda\beta-a)\psi_{k}=0,\\
\left(\Delta_y+\lambda^2-\lambda\beta-a\right)\psi_{k-1}+\left(2\lambda-\beta\right)k\psi_k=0,\\
\left(\Delta_y+\lambda^2-\lambda\beta-a\right)\psi_{k-2}+\left(2\lambda-\beta\right)\left(k-1\right)\psi_{k-1}+k\left(k-1\right)\psi_{k}=0,\\
\vdots\\
\left(\Delta_y+\lambda^{2}-\lambda\beta-a\right)\psi_{0}+\left(2\lambda-\beta\right)\psi_{1}+2\psi_{2}=0,\\
\frac{\partial\psi_{k}}{\partial \nu}=\frac{\partial\psi_{k-1}}{\partial \nu}=\cdots=\frac{\partial\psi_{0}}{\partial \nu}=0,\quad\mathrm{on}~\partial\omega.
\end{gathered}
\]
For arbitrary \(k\), the leading-order term \(\psi_k=\varphi\) in \eqref{2-4} satisfies
\begin{equation}
	\label{2-5}
	\begin{cases}
		-\Delta_y\varphi+a\left(y\right)\varphi=\left(\lambda^{2}-\lambda\beta\left(y\right)\right)\varphi,\quad\text{in~}\omega,
\\
\partial_\nu \varphi=0,\quad\text{on~}\partial\omega.
	\end{cases}
\end{equation}
This is the generalized eigenvalue problem studied in \cite{BerestyckiNirenberg1990Qualitative,BerestyckiNirenberg1992}. The associated $\lambda$-dependent eigenvalue problem is
\begin{equation}
	\label{2-6}
	\begin{cases}
		-\Delta_y\varphi+\left(\lambda\beta\left(y\right)+ a\left(y\right)\right)\varphi=\mu_1(\lambda)\varphi,\quad\text{in~}\omega,
\\
\partial_\nu \varphi=0,\quad\text{on~}\partial\omega,
	\end{cases}
\end{equation}
where $\mu_1(\lambda)$ denotes the first eigenvalue of \eqref{2-6}. They showed that $\lambda$ and the principal eigenfunction of \eqref{2-6} are the principal eigenvalue and the associated eigenfunction of \eqref{2-5}, respectively, if and only if
\[\mu_1(\lambda)=\lambda^2,\]
and related \eqref{2-6} to the linear eigenvalue problem with Neumann condition
\begin{equation}
	\label{2-7}
	\begin{cases}
		-\Delta_y\sigma+a\left(y\right)\sigma=\mu_1\sigma,\quad\mathrm{in~\omega},
		\\
		\partial_\nu\sigma=0,\quad\mathrm{on~\partial\omega},
	\end{cases}
\end{equation}
where $\mu_1$ is the first eigenvalue with $\mu_1(0)=\mu_1$ and $\sigma > 0$ is the associated eigenfunction.

We first record the following property of the principal eigenvalue.
\begin{proposition} [\cite{BerestyckiNirenberg1992}]
	\label{proposition 2.1}
The function $\lambda\mapsto\mu_1(\lambda)$ is $C^1$ on $\mathbb R$, and
\[
 \mu_1'(\lambda)
 =\int_\omega\beta(y)|\varphi(\lambda,y)|^2\,\mathrm{d}y,
\]
where $\varphi(\lambda,\cdot)>0$ is the first eigenfunction of
\eqref{2-6}, normalized by $\|\varphi(\lambda,\cdot)\|_{L^2(\omega)}=1$.
\end{proposition}
\begin{remark}
	\label{remark 2.1}
	When $\beta(y)$ is a constant, then $\mu_1'(\lambda)=\beta$ and $\mu_1(\lambda)=\beta\lambda+\mu_{1}$.
\end{remark}

\begin{remark}
	\label{remark 2.2}
	For each $\lambda\in\mathbb R$, the first eigenvalue of \eqref{2-6}
is given by the Rayleigh quotient over nonzero trial functions $\psi\in H^1(\omega)$:
	\[
	\mu_1(\lambda)
	=
	\inf_{\substack{\psi\in H^1(\omega)\\ \psi\not\equiv0}}
	\frac{
	\displaystyle\int_{\omega}
	\left(|\nabla_y\psi|^2+\bigl(\lambda\beta(y)+a(y)\bigr)|\psi|^2\right)\,\mathrm{d}y
	}{
	\displaystyle\int_{\omega}|\psi|^2\,\mathrm{d}y
	}.
	\]
	In particular, if the positive principal eigenfunction $\varphi(\lambda)$ of \eqref{2-6} is normalized by $\|\varphi(\lambda)\|_{L^2(\omega)}=1$, then it holds
	
	\[
	\mu_1(\lambda)
	=
	\int_{\omega}
	\left(
	|\nabla_y\varphi(\lambda)|^2
	+\bigl(\lambda\beta(y)+a(y)\bigr)|\varphi(\lambda)|^2
	\right)\,\mathrm{d}y.
	\]
\end{remark}
Based on the sign of \(\mu_1\), we have the following lemma:
\begin{lemma}[\cite{BerestyckiNirenberg1992}]
	\label{lemma 2.1}
Let $a,\beta\in C^0(\overline\omega)$. Then \eqref{2-5} possesses $0$, $1$ or $2$ principal real eigenvalues. The following characterization holds, where $\mu_1$ and $\sigma>0$ are defined by \eqref{2-7}.

	\begin{itemize}
		\item[$(a)$] If $\mu_1>0$, then \eqref{2-5} admits exactly one positive and one negative principal eigenvalue.
		
		\item[$(b)$] If $\mu_1 = 0$, then, aside from $\lambda = 0$, \eqref{2-5} admits exactly one principal eigenvalue which is positive (resp.\ negative) if $\displaystyle\int_{\omega}\beta(y)\sigma(y)^2\,\mathrm{d}y>0$ (resp.\ $< 0$). If $\displaystyle\int_{\omega}\beta(y)\sigma(y)^2\,\mathrm{d}y = 0$, then \eqref{2-5} admits no principal eigenvalues aside from $\lambda = 0$.
		
		\item[$(c)$] If $\mu_1 < 0$, \eqref{2-5} may admit 0, 1 or 2 principal eigenvalues. When two exist, they always have the same sign, namely that of $\displaystyle\int_{\omega}\beta(y)\sigma(y)^2\,\mathrm{d}y$. If $\displaystyle\int_{\omega}\beta(y)\sigma(y)^2\,\mathrm{d}y = 0$, then no principal eigenvalue exists.
		
		\item[$(d)$] Furthermore, in cases $(a)$ and $(b)$, i.e., $\mu_1 \geq 0$, the positive principal eigenvalue is the smallest positive eigenvalue of \eqref{2-5} and, likewise, the negative one is the largest negative eigenvalue. In all cases, the eigenspace associated with a principal eigenvalue is always one-dimensional.
		
		\item[$(e)$] Suppose $\mu_1\geq0$, and suppose $\beta \lvertneqq \widetilde\beta$. If the principal positive eigenvalue $\lambda$ corresponding to $\beta$ exists, then so does the principal positive eigenvalue $\bar{\lambda}$ for $\widetilde\beta$, and $\lambda < \bar{\lambda}$. Similarly, if the principal negative eigenvalue $-\widetilde r$ corresponding to $\widetilde\beta$ exists, so does the one $-r$ for $\beta$, and $-r < -\widetilde r$.
	\end{itemize}
\end{lemma}

\begin{remark}
	\label{remark 2.3}
	From Theorems 2.3 and 2.4 in \cite{BerestyckiNirenberg1992}, we further obtain the following conclusions:
	\begin{itemize}
		\item  If there exists a real principal eigenvalue of \eqref{2-5}, then all eigenvalues of \eqref{2-5} are real.
		\item  Suppose that $\lambda>0$ is a principal eigenvalue of \eqref{2-5}. Suppose that $w$ defined in \eqref{2-3}-\eqref{2-4} is an exponential solution of \eqref{2-2} with $\psi_{k}=\varphi>0$ being an eigenfunction of \eqref{2-5} associated with $\lambda$. Then $k\leqq1$.
		Furthermore, $k=0$ and $w$ is of the form $w=e^{\lambda x_1}\varphi(y)$ in each of the following cases:
		\\
		$~(a)$ $\mu_1\geq0$
		\\
		or
		\\
		$~(b)$ $\mu_1<0$ and \eqref{2-5} has two distinct positive principal eigenvalues.
	\end{itemize}
\end{remark}
We now introduce the following linear comparison problem:
\begin{equation}\label{2-8}
 \begin{cases}
 \Delta v-(m_\delta+\alpha(y)+c)v_{x_1}=0,\quad\text{in }\Sigma,\\
 \partial_\nu v=0,\quad\text{on }\partial\Sigma,
 \end{cases}
\end{equation}
which is related to the linear eigenvalue problem
\begin{equation}
	\label{2-9}
	\begin{cases}
		-\Delta_y\sigma=\mu_1\sigma, \quad \mathrm{in}\;\omega,\\
		\partial_\nu\sigma=0, \quad \mathrm{on}\;\partial\omega.
	\end{cases}
\end{equation}
This eigenvalue problem admits the first eigenvalue $0$.

We define
\[
m_\delta:=f(0)-\delta,\qquad \delta>0.
\]
We then apply Lemma~\ref{lemma 2.1}\,(b) and Remark~\ref{remark 2.3} to construct exponential solutions and use them as comparison functions to prove the following decay theorem.
\begin{theorem}	
	\label{theorem 2.1}
	For some positive constants $\kappa_-, \widetilde{C}$ independent of $(x_1,y)$, the solution $0<u<1$ of \eqref{2-1} satisfies the following estimate
	\begin{equation}\label{2-10}
u+|\nabla u|\leq \widetilde{C}e^{\kappa_- x_1},\quad \text{in}~\Sigma^-,
\end{equation}
	where $\Sigma^-$ is defined in \eqref{half-cylinders}, and  $\kappa_-$ denotes the principal eigenvalue of \eqref{2-5}
	with $\beta(y)=m_\delta+\alpha(y)+c$ and $a(y)=0$,
	provided that
	\begin{equation}
m_\delta+\dfrac{1}{|\omega|}\int_{\omega}\alpha(y)\,\mathrm{d}y+c>0.
\end{equation}
\end{theorem}
\begin{proof}
	Since $u\to0$ as $x_1\to-\infty$, there exists a constant $x_\delta$ such that $f(u)\geq m_\delta$ for $x_1\leq x_\delta$.
	We denote
	$\bar{x}_{\delta}=\min\{x_\delta,0\}$, and
	\[
	\Sigma^\delta:=\{x_1< \bar{x}_\delta,y\in \omega\}, \ \mbox{ and }  \
	\overline\Sigma^\delta:=\{x_1\leq \bar{x}_\delta,y\in \overline\omega\}.
	\]	
	 Thus we have $f(u)\geq m_\delta~\text{in}~\overline\Sigma^\delta$. From Lemma~\ref{lemma 2.1}, there exist a positive principal eigenvalue $\kappa_-$ of \eqref{2-5}
	and an associated positive eigenfunction $\varphi$ satisfying
	\begin{equation}
		\label{2-12}
		\begin{cases}
			-\Delta_y\varphi=\left(\kappa_-^{2}-\kappa_-\left(m_\delta+\alpha(y)+c\right)\right)\varphi,\quad\mathrm{in~\omega},
\\
\partial_\nu \varphi=0,\quad\mathrm{on~\partial\omega}.
		\end{cases}
	\end{equation}
	From Remark~\ref{remark 2.3}, we know that $Ce^{\kappa_- x_1}\varphi(y)$ is an exponential  solution of \eqref{2-8} for some positive constant $C$, thus, $\bar{u}=Ce^{\kappa_- x_1}\varphi(y)$ satisfies
	\begin{equation}
\Delta \bar{u}-(f(u)+\alpha(y)+c)\bar{u}_{x_1}=\left(m_\delta-f(u)\right)\bar{u}_{x_1}\leq 0,\quad\text{in}~\Sigma^\delta,
\end{equation}
	because $m_\delta\leq f(u)$ and $\bar{u}_{x_1}>0$ in $\Sigma^\delta$. For some  sufficiently large constant $C$, the function $w=u-\bar{u}=u-Ce^{\kappa_- x_1}\varphi(y)\leq 0$ for $x_1=\bar{x}_\delta$ and any $y\in \overline\omega$. Moreover, it satisfies
	\begin{equation}
\begin{cases}
-\Delta w+(f(u)+\alpha(y)+c)w_{x_1}\leq 0,\quad\text{in}~\Sigma^\delta,\\
\partial_\nu w=0,~ \text{on }(-\infty,\bar{x}_\delta)\times\partial\omega.
\end{cases}
\end{equation}
	Thus, the Hopf lemma together with the condition $\partial_\nu w=0$ on $\partial\omega$ yields that the maximum of $w$ cannot occur on $(-\infty,\bar{x}_{\delta})\times\partial\omega$. Then, from $w(-\infty,y)=0$, $w(\bar{x}_{\delta},y)\leq0$ and the maximum principle, $w\leq 0$ in $\Sigma^\delta$, which implies
	\begin{equation}\label{2-15}
u\leq \widetilde{C}e^{\kappa_- x_1},\quad \text{in}~\Sigma^-.
\end{equation}
The local $W^{2,p}$ estimates up to the lateral boundary and Sobolev embedding give, for $x_1\le-2$,
\[
 |\nabla u(x_1,y)|
 \le C\|u\|_{L^\infty((x_1-2,x_1+2)\times\omega)}
 \le \widetilde C_1e^{\kappa_- x_1}.
\]
Here the estimate is taken on the nested axial intervals
$(x_1-1,x_1+1)\Subset(x_1-2,x_1+2)$ and includes the lateral boundary.
	This completes the proof.
\end{proof}
For the right-end estimate on $\Sigma^+=(0,+\infty)\times\omega$, set
\[
 \widetilde u(s,y)=1-u(-s,y),\qquad s<0.
\]
The function $\widetilde u$ satisfies
\[
 \begin{cases}
 -\Delta\widetilde u-\bigl(f(1-\widetilde u)+\alpha(y)+c\bigr)
       \widetilde u_s=0,\quad\text{in }\Sigma^-,\\
 \partial_\nu\widetilde u=0,\quad\text{on }(-\infty,0)\times\partial\omega,\\
 \widetilde u(-\infty,y)=0.
 \end{cases}
\]
Applying the comparison argument in the proof of Theorem~\ref{theorem 2.1} to the reflected equation, with $M_\delta=f(1)+\delta$ and $\delta>0$, gives the following result.

\begin{theorem}	
	\label{theorem 2.2}
	For some positive constants $\kappa_+, \widetilde{C}$ independent of $(x_1,y)$, the solution of \eqref{2-1} satisfies the following estimate
	\begin{equation}\label{2-16}
1-u+|\nabla u|\leq \widetilde{C}e^{-\kappa_+ x_1},\quad \text{in}~\Sigma^+,
\end{equation}
	where $\Sigma^+$ is defined in \eqref{half-cylinders}, $\kappa_+$ denotes the principal eigenvalue of \eqref{2-5} under $\beta(y)=-\left(M_\delta+\alpha(y)+c\right)$ and $a(y)=0$, provided that
	\begin{equation}
M_\delta+\frac{1}{|\omega|}\int_{\omega}\alpha(y)dy+c<0.
\end{equation}
\end{theorem}

\section{Spatial Asymptotic Behavior}\label{qual:sec:spatial-asymptotic-behavior}
Theorems~\ref{theorem 2.1}--\ref{theorem 2.2}, specifically estimates \eqref{2-10} and \eqref{2-16}, give the exponential decay of $u$ and $1-u$ as $x_1\to-\infty$ and $x_1\to+\infty$, respectively. Based on this observation, we investigate the spatial asymptotic behavior of $u$ under an additional assumption in this section:
\begin{equation}
	\label{3-1}
	f(0)+\frac{1}{|\omega|}\int_{\omega}\alpha(y)dy+c>0>f(1)+\frac{1}{|\omega|}\int_{\omega}\alpha(y)dy+c.
\end{equation}
\begin{lemma}
	\label{lemma 3.1}
	Assume \eqref{3-1} holds. For some positive constants $0<\kappa_-<\varepsilon_1$, $0<\kappa_+<\varepsilon_2$ and $d_1,d_2,d_3,d_4$, the solution $0<u<1$ of \eqref{2-1} satisfies the following inequalities
	\begin{itemize}
		\item when $x_1\leq0$,
		\begin{equation}\label{3-2}
d_1e^{\varepsilon_1x_1}\leq u(x_1,y)\leq d_2e^{\kappa_- x_1}, \ \mbox{ uniformly in } y\in\omega;
\end{equation}
		\item when $x_1\geq0$,
		\begin{equation}\label{3-3}
d_3e^{-\varepsilon_2x_1}\leq 1-u(x_1,y)\leq d_4e^{-\kappa_+ x_1},
\ \mbox{ uniformly in } y\in\omega,
\end{equation}
	\end{itemize}
	where $\kappa_-$ and $\kappa_+$ denote the principal eigenvalues of \eqref{2-5} under $\beta(y)=f(0)-\delta+\alpha(y)+c$ and $\beta(y)=-(f(1)+\delta+\alpha(y)+c)$, respectively.
\end{lemma}
\begin{proof}
	From \eqref{3-1}, there exists $\delta>0$ such that
	\[f(0)-\delta+\frac{1}{|\omega|}\int_{\omega}\alpha(y)dy+c>0>f(1)+\delta+\frac{1}{|\omega|}\int_{\omega}\alpha(y)dy+c.\]
	Hence Theorem~\ref{theorem 2.1} and \ref{theorem 2.2} yield the second inequalities of \eqref{3-2} and \eqref{3-3}, and Theorem 3.2 in \cite{BerestyckiNirenberg1992} yields the first inequalities of \eqref{3-2} and \eqref{3-3}.
\end{proof}

All pointwise $o$ and $O$ estimates in this section are uniform in
$y\in\overline\omega$. We next prove the following endpoint expansions:
\begin{itemize}
	\item for $x_1\to-\infty$
	\begin{equation}
		\label{3-4}
		\begin{cases}
			u(x_1,y)={A_-} e^{\lambda_- x_1}\varphi(y)+o(e^{\lambda_- x_1}),
			\\
			\nabla u(x_1,y)=\nabla\left({A_-} e^{\lambda_- x_1}\varphi(y)\right)+o(e^{\lambda_- x_1});
		\end{cases}
	\end{equation}
	\item for $x_1\to+\infty$
	\begin{equation}
		\label{3-5}
		\begin{cases}
			1-u(x_1,y)={A_+} e^{-\lambda_+ x_1}\widetilde{\varphi}(y)+o(e^{-\lambda_+ x_1}),
			\\
			-\nabla u(x_1,y)=\nabla\left({A_+} e^{-\lambda_+ x_1}\widetilde{\varphi}(y)\right)+o(e^{-\lambda_+ x_1}),
		\end{cases}
	\end{equation}
\end{itemize}
for some $A_-,A_+>0$. In the original coordinate, the modes
$e^{\lambda_- x_1}\varphi(y)$ and $e^{-\lambda_+x_1}\widetilde\varphi(y)$
solve the linear equation
\begin{equation}\label{3-6}
 \begin{cases}
 \Delta w-\beta(y)w_{x_1}=0,\quad\text{in }\Sigma,\\
 \partial_\nu w=0,\quad\text{on }\partial\Sigma,
 \end{cases}
\end{equation}
with $\beta=f(0)+\alpha(y)+c$ and $\beta=f(1)+\alpha(y)+c$, respectively.
Under the reflection $s=-x_1$, the right-end mode becomes
$e^{\lambda_+s}\widetilde\varphi(y)$ and the corresponding coefficient $\beta$ is
$-(f(1)+\alpha(y)+c)$. Thus $\lambda_->0$ and $\lambda_+>0$ are the
positive principal eigenvalues of \eqref{2-5} for
$\beta=f(0)+\alpha(y)+c$ and $\beta=-(f(1)+\alpha(y)+c)$, respectively,
with $a=0$. We normalize the associated positive eigenfunctions by
$\|\varphi\|_{L^2(\omega)}=\|\widetilde\varphi\|_{L^2(\omega)}=1$.
The following lemma refines the exponential bounds in Lemma~\ref{lemma 3.1}.
\begin{lemma}
	\label{lemma 3.2}
	Assume \eqref{3-1} holds. Let $0<u<1$ be a solution of \eqref{2-1}. Then for any $\varepsilon>0$, there exist positive constants $A_\varepsilon,B_\varepsilon,\bar{A}_\varepsilon,\bar{B}_\varepsilon$ such that
	\begin{itemize}
		\item when $x_1\leq0$, it holds
		\begin{equation}\label{3-7}
A_\varepsilon e^{\left(\lambda_-+\varepsilon\right)x_1}\leq u(x_1,y)\leq \bar{A}_\varepsilon e^{\left(\lambda_--\varepsilon\right)x_1};
\end{equation}
		\item when $x_1\geq0$, it holds
		\begin{equation}\label{3-8}
B_\varepsilon e^{-\left(\lambda_++\varepsilon\right)x_1}\leq 1-u(x_1,y)\leq \bar{B}_\varepsilon e^{-\left(\lambda_+-\varepsilon\right)x_1}.
\end{equation}
	\end{itemize}
	Here,  $\lambda_-$ and $\lambda_+$ denote the principal eigenvalues of \eqref{2-5} under $\beta(y)=f(0)+\alpha(y)+c$ and $\beta(y)=-(f(1)+\alpha(y)+c)$, respectively.
\end{lemma}
\begin{proof}
We first consider $x_1\le0$. For sufficiently small $\delta>0$, let
$\lambda_\delta^-$ and $\lambda_\delta^+$ be the positive principal
eigenvalues of \eqref{2-5} for
$\beta=f(0)-\delta+\alpha(y)+c$ and $\beta=f(0)+\delta+\alpha(y)+c$,
respectively, with $a=0$. By Lemma~\ref{lemma 2.1}\,(e)
and the continuity of the principal eigenvalue,
\[
 \lambda_\delta^-<\lambda_-<\lambda_\delta^+,
 \qquad \lambda_\delta^\pm\longrightarrow\lambda_-,
 \quad(\delta\to0).
\]
Given $\varepsilon>0$, choose $\delta$ so small that
\[
 0<\lambda_--\lambda_\delta^-<\varepsilon,
 \qquad 0<\lambda_\delta^+-\lambda_-<\varepsilon,
 \qquad f(0)-\delta+\bar\alpha+c>0.
\]
Since $u\to0$ uniformly as $x_1\to-\infty$, there is $r_\delta\le0$
such that $f(0)-\delta\le f(u)\le f(0)+\delta$ for $x_1\le r_\delta$.
Let $\varphi_\delta^\pm>0$ be the corresponding eigenfunctions and put
\[
 v_-=a_\delta e^{\lambda_\delta^+x_1}\varphi_\delta^+(y),
 \qquad
 v_+=b_\delta e^{\lambda_\delta^-x_1}\varphi_\delta^-(y).
\]
Choose $a_\delta>0$ small and $b_\delta>0$ large enough that
$v_-\le u\le v_+$ at $x_1=r_\delta$. With
$\mathcal A_u:=\Delta-(f(u)+\alpha(y)+c)\partial_{x_1}$, we have
\[
 \mathcal A_u(v_--u)
   =(f(0)+\delta-f(u))(v_-)_{x_1}\ge0,
\]
\[
 \mathcal A_u(v_+-u)
   =(f(0)-\delta-f(u))(v_+)_{x_1}\le0.
\]
Both differences tend uniformly to zero as $x_1\to-\infty$ and
satisfy the homogeneous lateral Neumann condition. The maximum
principle and the Hopf lemma therefore give $v_-\le u\le v_+$ on
$(-\infty,r_\delta)\times\omega$. The choice of the exponents yields
\eqref{3-7} there. Decreasing the lower constant and increasing
the upper constant extend this estimate to $r_\delta\le x_1\le0$.

For the right end, apply the same argument to
$v(s,y)=1-u(-s,y)$. Its nonlinear first-order coefficient is $-f(1-v)-\alpha(y)-c$,
and the positive principal exponent of the reflected limiting problem
is $\lambda_+$. This gives \eqref{3-8}.
\end{proof}
\begin{remark}
	The proof of \eqref{3-7} only requires the left inequality in
	\eqref{3-1}, while the proof of \eqref{3-8} only requires the
	right inequality in \eqref{3-1}.
\end{remark}

The proofs of \eqref{3-4} and \eqref{3-5} rely on the following two lemmas.
The following lemma is a direct consequence of Theorem 5.6 in
\cite{AgmonNirenberg1963} and Theorem 4.2 in \cite{BerestyckiNirenberg1992}.

\begin{lemma}[\cite{AgmonNirenberg1963,BerestyckiNirenberg1992} ]
\label{lemma 3.3}
Let $u^0\in W^{2,p}_{\mathrm{loc}}(\overline\Sigma)$, $p>n$, solve
\eqref{3-6} on $\Sigma^-$ with $\beta=f(0)+\alpha(y)+c$.
Let $\lambda_->0$ be the principal characteristic exponent, and let
$\lambda_2>\lambda_-$ be the smallest positive root of
$\mu_2(\zeta)=\zeta^2$, where $\mu_2(\zeta)$ is the second
eigenvalue of \eqref{2-6} with $a=0$ and parameter $\zeta$.
If $u^0$ satisfies \eqref{3-7} for some
$0<\varepsilon<\min\{\lambda_-,\lambda_2-\lambda_-\}$, then \eqref{3-4} holds for
$u^0$, with $e^{\lambda_-x_1}\varphi(y)$ solving \eqref{3-6}.
\end{lemma}

\begin{remark}
	\label{remark 3.2}
	In Lemma~\ref{lemma 3.3}, the continuity of
	$\mu_1(\zeta)$ and $\mu_2(\zeta)$ with respect to
	$\zeta$ follows from the standard min--max principle. More
	precisely,
	\[
	\mu_1(\zeta)
	=
	\inf_{\substack{
			v\in H^1(\omega),v\neq0
	}}
	\frac{\int_{\omega}
	\left(
	|\nabla_y v|^2+\zeta\beta(y)v^2
	\right)\,\mathrm{d}y}{\int_{\omega}
	v^2\,\mathrm{d}y},
	\]
	and
	\[
	\mu_2(\zeta)
	=
	\inf_{\substack{
			v\in H^1(\omega),v\neq0\\
			\int_{\omega}
			v(y)\varphi_1(\zeta,y)\,\,\mathrm{d}y=0
	}}
	\frac{\int_{\omega}
		\left(
		|\nabla_y v|^2+\zeta\beta(y)v^2
		\right)\,\mathrm{d}y}{\int_{\omega}
		v^2\,\mathrm{d}y},
	\]
	where $\varphi_1(\zeta)>0$ is the normalized first
	eigenfunction corresponding to $\mu_1(\zeta)$.
Lemma~\ref{lemma 3.3} shows that solutions of the homogeneous linear equation \eqref{3-6} converge asymptotically to an exponential solution of the form \eqref{3-4}.
	In fact, a more precise description can be obtained.
	By Theorem 5.6 in \cite{AgmonNirenberg1963} and
	Theorem 2.1 in \cite{BerestyckiNirenberg1990Qualitative}, there exists a constant $\lambda_-'$ with $\lambda_-'>\lambda_-$ such that
	the asymptotic behavior of $u^0$ in Lemma~\ref{lemma 3.3} can be more precisely described  as follows
	\begin{equation}
		\begin{cases}
			u^0(x_1,y)=Ce^{\lambda_- x_1}\varphi(y)+O(e^{\lambda_-' x_1}),
			\\
			\nabla u^0(x_1,y)=\nabla\left(Ce^{\lambda_- x_1}\varphi(y)\right)+O(e^{\lambda_-' x_1}),
		\end{cases}
	\end{equation}
	for $x_1\to-\infty$.
\end{remark}
The following inhomogeneous decomposition follows from
\cite[Theorem~4.3]{BerestyckiNirenberg1992}, which is based on
Pazy's result \cite{Pazy1967}; see also
\cite[Theorem~2.2]{BerestyckiNirenberg1990Qualitative}.
\begin{lemma}
	\label{lemma 3.4}
	Let $u\in W_{\mathrm{loc}}^{2,p}\big(\overline{\Sigma^{-}}\big)$, $p>n$, be a solution of
	\begin{equation}
		\label{3-10}
		\begin{cases} \Delta u-\beta(y)u_{x_1}-a(y)u=r(x_1,y), \quad \text{in } \Sigma^{-},
\\ \partial_\nu u=0,\quad  \text{on }(-\infty,0)\times\partial\omega, \end{cases}
	\end{equation}
where $a,\beta\in C^0(\overline\omega)$ and
\[
 |r(x_1,y)|\le Ce^{\zeta x_1}\quad\text{in }\Sigma^-,
 \qquad \zeta>0.
\]
 Then $u=u^0+u^*$, where
\[
 \Delta u^0-\beta(y)u^0_{x_1}-a(y)u^0=0,
 \qquad \partial_\nu u^0=0,
\]
and $u^*$ solves \eqref{3-10}. For every $\varepsilon>0$,
\[
 |u^*(x_1,y)|+|\nabla u^*(x_1,y)|
 \le C_\varepsilon e^{(\zeta-\varepsilon)x_1},
 \quad(x_1\le-1).
\]
\end{lemma}

\begin{theorem}
	\label{theorem 3.1}
Assume $f\in C^\theta([0,1])$, $0<\theta<1$, and let
$u\in W^{2,p}_{\mathrm{loc}}(\overline\Sigma)$, $p>n$, be a solution of
\eqref{2-1} with $0<u<1$. Then $u$ satisfies \eqref{3-4} if
	\begin{equation}
f(0)+\frac{1}{|\omega|}\int_{\omega}\alpha(y)dy+c>0.
\end{equation}
\end{theorem}
\begin{proof}
	We  rewrite \eqref{2-1} in the form:
	\begin{equation}\label{3-12}
\begin{cases}
\Delta u-(f(0)+\alpha(y)+c)u_{x_1}=r(x_1,y),\quad\text{in}~\Sigma^-,\\
\partial_\nu u=0,\quad\text{on }(-\infty,0)\times\partial\omega,
\end{cases}
\end{equation}
	where $r(x_1,y)=\left(f(u)-f(0)\right)u_{x_1}$.	Lemma~\ref{lemma 3.2} yields that
	\[
C_\varepsilon e^{\left(\lambda_-+\bar{\varepsilon}\right) x_1}\leq u(x_1,y)\leq \bar{C}_\varepsilon e^{\left(\lambda_--\varepsilon\right) x_1},\quad\text{in } \Sigma^{-},
\]
	with $\varepsilon=\frac{\theta\lambda_-}{2(2+\theta)}$ and $\bar{\varepsilon}=\min\{\frac{\theta\lambda_-}{2(2+\theta)},\frac{\lambda_2-\lambda_-}{2}\}$, where $\lambda_2$ is denoted in Lemma~\ref{lemma 3.3}. Since $f\in C^{\theta}([0,1])$, from the local $W^{2,p}$ estimates and the Sobolev embedding theorem, the above inequalities imply that
	\[
|r(x_1,y)|\leq C|u^\theta||u_{x_1}|\leq  Ce^{\left(\lambda_--\varepsilon\right)(1+\theta) x_1}=Ce^{\left(\lambda_-+\frac{\left(3+\theta\right)\theta\lambda_-}{2(2+\theta)}\right) x_1},\quad \text{in } \Sigma^{-},
\]
	where $\lambda_-$ is the positive eigenvalue of \eqref{2-5} for $\beta(y)=f(0)+c+\alpha(y)$. Then, from Lemma~\ref{lemma 3.4}, there exist solutions $u^0$ of \eqref{3-6} and $u^{*}$ of \eqref{3-12} such that $u=u^0+u^{*}$. Moreover, for any $\varepsilon'>0$, there exists $C_{\varepsilon'}$  such that
	\begin{equation}\label{3-13}
\left|u^{*}(x_{1},y)\right|+\left|\nabla u^{*}(x_{1},y)\right|\leq C_{\varepsilon'} e^{\left(\lambda_-+\frac{\left(3+\theta\right)\theta\lambda_-}{2(2+\theta)}-\varepsilon'\right) x_1},\quad \text{in } \Sigma^{-}.
\end{equation}
		By choosing
	$\varepsilon'=\frac{\theta\lambda_-}{2(2+\theta)}$,
	we derive
	\[
	|u^*(x_1,y)|+|\nabla u^*(x_1,y)|
	\leq
	Ce^{\left(\lambda_-+\frac{\theta\lambda_-}{2}\right)x_1},
	\qquad\text{in } \Sigma^{-}.
	\]
	We now choose
	$0<\varepsilon_1<
	\min\left\{\frac{\theta\lambda_-}{2},\lambda_2-\lambda_-\right\}$.
	Applying Lemma~\ref{lemma 3.2} once again with
	$\varepsilon=\varepsilon_1$, we obtain
	\[
	C_1e^{(\lambda_-+\varepsilon_1)x_1}
	\leq u(x_1,y)
	\leq
	C_2e^{(\lambda_--\varepsilon_1)x_1},
	\quad\text{in } \Sigma^{-},
	\]
	for some positive constants $C_1$ and $C_2$.
	Since
	$\lambda_-+\frac{\theta\lambda_-}{2}>
	\lambda_-+\varepsilon_1$,
	there exists a sufficiently large constant $R>0$ such that
	\[
	\frac{C_1}{2}e^{(\lambda_-+\varepsilon_1)x_1}
	\leq u^0(x_1,y)
	\leq
	Ce^{(\lambda_--\varepsilon_1)x_1},
	\quad -x_1\geq R.
	\]
	Since $u^0(x_1-R,y)$ is also a solution of \eqref{3-6}, the above inequality  together with Lemma~\ref{lemma 3.3} yields that
	\begin{equation}
		\begin{cases}
			u(x_1,y)=Ce^{\lambda_- x_1}\varphi(y)+o(e^{\lambda_- x_1}),
			\\
			\nabla u(x_1,y)=\nabla\left(Ce^{\lambda_- x_1}\varphi(y)\right)+o(e^{\lambda_- x_1}),
		\end{cases}
	\end{equation}
	for $x_1\to-\infty$.
\end{proof}

Theorem~\ref{theorem 3.1} establishes the left-end expansion \eqref{3-4}.
Applying the transformation
$
v(-x_1,y)=1-u(x_1,y),
$
we obtain the corresponding asymptotic behavior of $u$ as $x_1\to+\infty$, which is stated in the following theorem.
\begin{theorem}
	\label{theorem 3.2}
Assume $f\in C^\theta([0,1])$, $0<\theta<1$, and let
$u\in W^{2,p}_{\mathrm{loc}}(\overline\Sigma)$, $p>n$, be a solution of
\eqref{2-1} with $0<u<1$. Then $u$ satisfies \eqref{3-5} if
	\begin{equation}
f(1)+\frac{1}{|\omega|}\int_{\omega}\alpha(y)dy+c<0.
\end{equation}
\end{theorem}

\begin{remark}
	\label{remark 3.3}
Remark~\ref{remark 3.2} gives an exponentially smaller remainder
for the homogeneous part and its gradient.
The particular part has a strictly higher exponential order by Lemma~\ref{lemma 3.4} and estimate \eqref{3-13}, with $\varepsilon'=\theta\lambda_-/(2(2+\theta))$ as chosen in the proof of Theorem~\ref{theorem 3.1}.
Choosing the exponents below these improvements and using reflection
at the right end, we obtain, for some $\delta_-,\delta_+>0$,
the following bounds for the remainders in \eqref{3-4} and \eqref{3-5}:
\[
 \begin{aligned}
 |u-A_-e^{\lambda_- x_1}\varphi|
 +|\nabla u-\nabla(A_-e^{\lambda_- x_1}\varphi)|
 &=O(e^{(\lambda_-+\delta_-)x_1}),&&x_1\to-\infty,\\
 |1-u-A_+e^{-\lambda_+x_1}\widetilde\varphi|
 +|\nabla u+\nabla(A_+e^{-\lambda_+x_1}\widetilde\varphi)|
 &=O(e^{-(\lambda_++\delta_+)x_1}),&&x_1\to+\infty.
 \end{aligned}
\]
\end{remark}

The following lower bound will be used in the next section.
\begin{theorem}
	\label{theorem 3.3}
	Let
	\[
	u\in W_{\mathrm{loc}}^{2,p}\left(\overline{\Sigma^{-}}\right)
	\cap C^1\left(\overline{\Sigma^{-}}\right),\qquad p>n,
	\]
	be a positive solution of the following linear problem
	\begin{equation}
		\begin{cases}
			\label{3-16}
			\Delta u-(\beta(y)+h_1(x_1,y))u_{x_1}-\left(a(y)+h_2(x_1,y)\right)u=0,\quad\text{in}~\Sigma^{-},
			\\
			\partial_\nu u=0,\quad \text{on }(-\infty,0)\times\partial\omega.
		\end{cases}
	\end{equation}
	Assume that
	\[
	a,\beta\in C^0(\overline\omega),
	\qquad
	h_1,h_2\in L^\infty(\Sigma^{-}),
	\]
	and that
	\[
	\lim_{x_1\to-\infty}
	\left(
	\|u(x_1,\cdot)\|_{L^\infty(\omega)}
	+
	\|h_1(x_1,\cdot)\|_{L^\infty(\omega)}
	+
	\|h_2(x_1,\cdot)\|_{L^\infty(\omega)}
	\right)
	=0.
	\] Assume that $\mu_1\geq0$ and, in the case $\mu_1=0$, that
	$
	\int_{\omega}
	\beta(y)\sigma^2(y)\,\,\mathrm{d}y>0.
	$ Here $\mu_1$ is the first eigenvalue of
	\begin{equation}
		\label{3-17}
		\begin{cases}
			-\Delta_y\sigma+a\left(y\right)\sigma=\mu_1\sigma,\quad\mathrm{in~\omega},
			\\
			\partial_\nu\sigma=0,\quad\mathrm{on~\partial\omega}.
		\end{cases}
	\end{equation}
	Then for any $\varepsilon>0$, $\exists$ positive constant $C_\varepsilon$ such that
	\begin{equation}
C_\varepsilon e^{\left(\lambda_-+\varepsilon\right)x_1}\leq u(x_1,y),
\end{equation}
	where $\lambda_-$ is the principal eigenvalue of \begin{equation}
		\label{3-19}
		\begin{cases}
			-\Delta_y\varphi+a\left(y\right)\varphi=\left(\lambda_-^{2}-\lambda_-\beta(y)\right)\varphi,\quad\mathrm{in~\omega},\\\partial_\nu \varphi=0,\quad y\in\partial\omega.
		\end{cases}
	\end{equation}
\end{theorem}
\begin{proof}
	For any $\delta_1,\delta_2>0$, we consider the following linear equations
	\begin{equation}
		\label{3-20}
		\begin{cases}
			\Delta w-\beta(y) w_{x_1}-\left(a(y)+\delta_2\right)w=0,
			\quad\text{in}~\Sigma^{\bar{\delta}},
			\\
			\partial_\nu w=0,\quad \text{on }(-\infty,x_{\bar{\delta}})\times\partial\omega,
		\end{cases}
	\end{equation}
	and
	\begin{equation}
		\label{3-21}
		\begin{cases}
			\Delta \bar{w}
			-\left(\beta(y)+\delta_1\right)\bar{w}_{x_1}
			-\left(a(y)+\delta_2\right)\bar{w}=0,
			\quad\text{in}~\Sigma^{\bar{\delta}},
			\\
			\partial_\nu \bar{w}=0,\quad \text{on }(-\infty,x_{\bar{\delta}})\times\partial\omega.
		\end{cases}
	\end{equation}
	Since $h_1(x_1,y)$ and $h_2(x_1,y)$ tend to zero uniformly
	with respect to $y\in\overline\omega$ as
	$x_1\to-\infty$, we choose $x_{\bar{\delta}}<0$ sufficiently
	negative such that
	\[
	|h_1(x_1,y)|\leq\delta_1,\qquad
	|h_2(x_1,y)|\leq\delta_2
	\]
	for all
	\[
	(x_1,y)\in\Sigma^{\bar{\delta}}
	:=(-\infty,x_{\bar{\delta}})\times\omega.
	\]
	By Lemma~\ref{lemma 2.1}\,(a) and Remark~\ref{remark 2.3},
	$Ce^{\lambda_{\delta_2}x_1}\varphi_{\delta_2}(y)$ and
	$Ce^{\lambda_{\delta_1,\delta_2}x_1}
	\varphi_{\delta_1,\delta_2}(y)$ are solutions of
	\eqref{3-20} and \eqref{3-21}, respectively, for some positive
	constant $C$, because $\mu_{1,\delta_2}$, the first eigenvalue of
	$(-\Delta_y+a(y)+\delta_2)$ with the homogeneous
	Neumann boundary condition, is positive with
	$\mu_{1,\delta_2}=\mu_1+\delta_2$.
	Here $\lambda_{\delta_2},\varphi_{\delta_2}(y)$ and
	$\lambda_{\delta_1,\delta_2},\varphi_{\delta_1,\delta_2}(y)$
	are the positive principal eigenvalues and associated positive
	eigenfunctions of the generalized eigenvalue problems
	\begin{equation}
		\label{3-22}
		\begin{cases}
			-\Delta_y\varphi+\left(a(y)+\delta_2\right)\varphi
			=\left(\zeta^2-\zeta\beta(y)\right)\varphi,
			\quad\mathrm{in}~\omega,
			\\
			\partial_\nu \varphi=0,\quad y\in\partial\omega,
		\end{cases}
	\end{equation}
	and
	\begin{equation}
		\label{3-23}
		\begin{cases}
			-\Delta_y\varphi+\left(a(y)+\delta_2\right)\varphi
			=\left(\zeta^2-\zeta\left(\beta(y)+\delta_1\right)\right)
			\varphi,
			\quad\mathrm{in}~\omega,
			\\
			\partial_\nu \varphi=0,\quad y\in\partial\omega,
		\end{cases}
	\end{equation}
	respectively.
	
As in the passage from \eqref{2-5} to \eqref{2-6}, the generalized problem \eqref{3-22} is associated with the following $\zeta$-dependent eigenvalue problem:
	\begin{equation}
		\label{3-24}
		\begin{cases}
			-\Delta_y\varphi+\left(a(y)+\delta_2\right)\varphi
			+\zeta\beta(y)\varphi
			=\mu_{1,\delta_2}(\zeta)\varphi,
			\quad\mathrm{in}~\omega,
			\\
			\partial_\nu \varphi=0,\quad y\in\partial\omega,
		\end{cases}
	\end{equation}
	where $\mu_{1,\delta_2}(\zeta)$ is the first eigenvalue of
\eqref{3-24}. The positive principal root is characterized by
$\mu_{1,\delta_2}(\zeta)=\zeta^2$, and
	$\mu_{1,\delta_2}(\zeta)=\delta_2+\mu_1(\zeta)$.
	Here $\mu_1(\zeta)$ is the first eigenvalue of the
	$\zeta$-dependent eigenvalue problem associated with
	\eqref{3-19}. Thus,
	$\mu_{1,\delta_2}(\zeta)>\mu_1(\zeta)$ and
	$\lambda_{\delta_2}>\lambda_-$, where
	$\mu_{1,\delta_2}(\zeta)-\mu_1(\zeta)$ and
	$\lambda_{\delta_2}-\lambda_-$ tend to zero as $\delta_2\to0$.
	By the definition of the first eigenvalue, the first eigenvalue of the
	$\zeta$-dependent eigenvalue problem associated with \eqref{3-23} is
	\[
	\mu_{1,\delta_1,\delta_2}(\zeta)
	:=\mu_{1,\delta_2}(\zeta)+\delta_1\zeta.
	\]
	Hence, by Lemma
	\ref{lemma 2.1}~$(e)$ and Proposition~\ref{proposition 2.1}, we have
	$\lambda_{\delta_1,\delta_2}>\lambda_{\delta_2}$, with
	$\lambda_{\delta_1,\delta_2}-\lambda_{\delta_2}$ tending to zero
	as $\delta_1\to0$. Furthermore, for any $\varepsilon>0$, there
	exist $\delta_1,\delta_2>0$ such that
	\begin{equation}\label{3-25}
\lambda_-<\lambda_{\delta_1,\delta_2}<\lambda_-+\varepsilon.
\end{equation}
	We denote
	\[
	\bar{w}(x_1,y)
	=Ce^{\lambda_{\delta_1,\delta_2}x_1}
	\varphi_{\delta_1,\delta_2}(y)
	\]
	and set
	\[
	z(x_1,y)=\bar{w}(x_1,y)-u(x_1,y),
	\]
	where $C>0$ is sufficiently small so that
	\[
	z(x_{\bar{\delta}},y)
	=Ce^{\lambda_{\delta_1,\delta_2}x_{\bar{\delta}}}
	\varphi_{\delta_1,\delta_2}(y)
	-u(x_{\bar{\delta}},y)
	\leq0, \mbox{ for any }y\in\overline\omega.
	\]
	Let us introduce the operator
	\[
	\mathcal{L}
	:=
	\Delta-\left(\beta(y)+h_1(x_1,y)\right)\partial_{x_1}
	-\left(a(y)+|h_2(x_1,y)|\right).
	\]
	Since
	\[
	\bar{w}_{x_1}
	=\lambda_{\delta_1,\delta_2}\bar{w}>0,
	\]
	we have
	\[
	\left(\delta_1-h_1\right)\bar{w}_{x_1}\geq0,\qquad
	\left(\delta_2-|h_2|\right)\bar{w}\geq0,\qquad
	\left(|h_2|-h_2\right)u\geq0, \mbox{ in } \Sigma^{\bar{\delta}}.
	\]
	From \eqref{3-16} and \eqref{3-21}, we see
	\begin{equation}
		\label{3-26}
		\begin{cases}
			\mathcal{L}z
			=R_\delta(h_1,h_2,u,\bar{w})\geq0,
			\quad\text{in}~\Sigma^{\bar{\delta}},
			\\
			\partial_\nu z=0,\quad \text{on }(-\infty,x_{\bar{\delta}})\times\partial\omega,
		\end{cases}
	\end{equation}
	where
	\[
	\begin{aligned}
		R_\delta(h_1,h_2,u,\bar{w})
		={}&
		\left(\delta_1-h_1(x_1,y)\right)\bar{w}_{x_1}
		+\left(\delta_2-|h_2(x_1,y)|\right)\bar{w}
		\\
		&+\left(|h_2(x_1,y)|-h_2(x_1,y)\right)u.
	\end{aligned}
	\]
	
	To prove that $z\leq0$ in
	$\Sigma^{\bar{\delta}}$, we write
	\[
	z=\sigma\bar z,
	\]
	where $\sigma$ is the positive eigenfunction satisfying
	\eqref{3-17}. Then $\bar z$ satisfies
	\[
	\begin{cases}
		\Delta\bar z
		-\left(\beta(y)+h_1(x_1,y)\right)\bar z_{x_1}
		+\dfrac{2}{\sigma}\nabla_y\sigma\cdot\nabla_y\bar z
		-\left(\mu_1+|h_2(x_1,y)|\right)\bar z\geq0,\quad
		\text{in } \Sigma^{\bar{\delta}},
		\\
		\partial_\nu\bar z=0,\quad
		\text{on }(-\infty,x_{\bar{\delta}})\times\partial\omega.
	\end{cases}
	\]
	Since $\mu_1\geq0$, the zero-order coefficient satisfies
	\[
	-\left(\mu_1+|h_2(x_1,y)|\right)\leq0.
	\]
	Therefore, the maximum principle and the Hopf lemma yield
	\[
	\bar{z}\leq0
	\quad\text{in}~\Sigma^{\bar{\delta}}.
	\]
	Thus, we have
	\[
	Ce^{\lambda_{\delta_1,\delta_2}x_1}
	\varphi_{\delta_1,\delta_2}(y)
	\leq u
	\quad\text{in}~\Sigma^{\bar{\delta}}.
	\]
	By \eqref{3-25}, after decreasing the constant if necessary, we
	have
	\[
	C_\varepsilon e^{(\lambda_-+\varepsilon)x_1}
	\leq
	Ce^{\lambda_{\delta_1,\delta_2}x_1}
	\varphi_{\delta_1,\delta_2}(y)
	\leq u,
	\quad\text{in}~\Sigma^{-}
	\]
	for some positive constant $C_\varepsilon$.
\end{proof}

\section{Monotonicity and Uniqueness}\label{qual:sec:monotonicity-uniqueness}
We now establish the monotonicity and uniqueness of cylindrical fronts $(c,u)$ solving
\begin{equation}
	\label{4-1}
	\begin{cases}
		\Delta u-\left(f(u)+\alpha(y)+c\right)u_{x_1}=0,\quad\text{in}~\Sigma,
		\\
		\partial_\nu u=0,\quad \text{on }\partial\Sigma,
		\\
		u(-\infty,y)=0,~u(+\infty,y)=1,
	\end{cases}
\end{equation}
where $u\in C^1(\overline\Sigma)$.    We assume that
\begin{equation}\label{4-2}
f\text{ is a  Lipschitz
		continuous function on } [0,1] \text{ and } \alpha(y)\in C^0(\overline\omega).
\end{equation}
Local $W^{2,p}$ estimates and Sobolev embedding give
$u\in W_{\mathrm{loc}}^{2,p}(\overline\Sigma)
\cap C_{\mathrm{loc}}^{1,\theta}(\overline\Sigma)$
for $p>n$ and $0<\theta<1-n/p$.
The maximum principle and the Hopf lemma then yield
$0<u<1$ in $\overline\Sigma$.
The parameter $c$ in \eqref{4-1} is real.
The monotonicity of $u$ is understood with respect to the
$x_1$-direction, and the uniqueness of $u$ is understood
up to translation in the $x_1$-direction. Precisely, for any two solutions $(c,u_1)$ and $(c,u_2)$ of \eqref{4-1}, there exists a real constant $r$ such that
\[u_1(x_1+r,y)=u_2(x_1,y).\]

The speed is determined by the following identity.
\begin{theorem}
	\label{theorem 4.1}
	Assume  that \eqref{4-2} holds. Then, the parameter $c$ of \eqref{4-1} is unique. Furthermore, we have $c=-\int_0^1 f(s)ds-\frac{1}{|\omega|}\int_{\omega}\alpha(y)\,\mathrm{d}y$.
\end{theorem}
\begin{proof}
Let $(c,u)$ solve \eqref{4-1}. Since $0<u<1$ and the first-order coefficient is
bounded, local $W^{2,p}$ estimates on translated slabs give uniform
$C^{1,\theta}$ bounds for some $0<\theta<1$. The uniform end states
then imply $u_{x_1}(x_1,y)\to0$ uniformly as $x_1\to\pm\infty$.
Integrating first over $(-R,R)\times\omega$ and using
$\partial_{x_1}H(u)=f(u)u_{x_1}$, we obtain
\[
 0=\int_\omega\bigl[u_{x_1}(R,y)-u_{x_1}(-R,y)\bigr]\,\mathrm{d}y
 -\int_\omega
 \bigl[H(u)+(\alpha(y)+c)u\bigr]_{x_1=-R}^{x_1=R}\,\mathrm{d}y.
\]
Letting $R\to+\infty$ gives
\[
 0=-|\omega|H(1)-\int_\omega\alpha(y)\,\mathrm{d}y-c|\omega|,
\]
which proves that $c=-\int_0^1 f(s)ds-\frac{1}{|\omega|}\int_{\omega}\alpha(y)\,\mathrm{d}y$.
\end{proof}
\begin{remark}
If $\alpha(y)\equiv\alpha_{\mathrm c}$ is a constant, let us define
\[
\widetilde{H}(u):=H(u)+\alpha_{\mathrm c}u,
\]
Then equation \eqref{4-1} with $\alpha(y)\equiv\alpha_{\mathrm c}$ is spatially homogeneous, and Theorem~\ref{theorem 4.1} gives
\[
c=-\int_0^1f(s)\,\mathrm{d}s-\alpha_{\mathrm c}
=-\frac{\widetilde{H}(1)-\widetilde{H}(0)}{1-0},
\]
which is precisely the Rankine--Hugoniot condition under the convention that the travelling wave is written as $\phi(x_1+ct)$. In particular, when $\alpha_{\mathrm c}=0$, this reduces to the Rankine-Hugoniot condition:
\[
c=-\frac{H(1)-H(0)}{1-0}.
\]
\end{remark}
We record the regularity needed when differentiating the profile equation.
\begin{lemma}\label{lemma 4.1}
Let $u$ be a front solving \eqref{4-1}, with $f\in C^1(\mathbb R)$.
Then $w=u_{x_1}\in W^{2,p}_{\mathrm{loc}}(\overline\Sigma)$ for every
$1<p<+\infty$, and
\[
 -\Delta w+(f(u)+\alpha(y)+c)w_{x_1}+f'(u)u_{x_1}w=0,
 \qquad \partial_\nu w=0.
\]
If $w\ge0$, then $w>0$ in $\overline\Sigma$.
\end{lemma}
\begin{proof}
The local $W^{2,p}$ estimates for the profile equation, together with
$0<u<1$, give a uniform bound for $\nabla u$ on translated slabs.
For $h\ne0$, set $d_hu=(u(x_1+h,y)-u(x_1,y))/h$. Since $\alpha(y)$ is independent of $x_1$, subtraction of the two profile equations gives
\[
 -\Delta d_hu+b_h\partial_{x_1}d_hu+q_h d_hu=0,
 \qquad \partial_\nu d_hu=0,
\]
where
\[
 b_h=f(u(x_1+h,y))+\alpha(y)+c,
 \quad
 q_h=u_{x_1}(x_1,y)\int_0^1
 f'\bigl(u(x_1,y)+t(u(x_1+h,y)-u(x_1,y))\bigr)\,\mathrm{d}t.
\]
These coefficients and $d_hu$ are uniformly bounded. Applying the
local $W^{2,p}$ estimate and passing to the limit as $h\to0$ gives
the asserted regularity, equation and boundary condition for $w$.
If $w\ge0$, the strong maximum principle and the lateral Hopf lemma
give either $w>0$ or $w\equiv0$. The latter is excluded by the distinct
end states.
\end{proof}

We now establish monotonicity in Theorem~\ref{theorem 4.4}
and uniqueness in Theorem~\ref{theorem 4.5}.
The next two results prepare their proofs.
\begin{theorem}
	\label{theorem 4.2}
	Assume that \eqref{3-1} and \eqref{4-2} hold.
	Let $u,\bar{u}\in C^1(\overline\Sigma)$  be  solutions of \eqref{4-1} with $u\leq\bar{u}$ and $u_{x_1},\bar{u}_{x_1}\geq 0$. Furthermore, we assume that $u$ and $\bar{u}$ satisfy  \eqref{3-4} with the same constant ${A_-}$ or \eqref{3-5} with the same constant ${A_+}$. Then, $u\equiv\bar{u}$.
\end{theorem}
\begin{proof}
	We first prove that $u\equiv\bar{u}$ under the condition that both
	$u$ and $\bar{u}$ satisfy \eqref{3-4} with the same constant
	${A_-}$. Let $z=\bar{u}-u$. Then $z\geq0$ satisfies
	\[
	\begin{cases}
		\Delta z-\left(f(\bar{u})+\alpha(y)+c\right)z_{x_1}
		-\left(f(\bar{u})-f(u)\right)u_{x_1}=0,
		\quad\text{in}~\Sigma,
		\\
		\partial_\nu z=0,\quad \text{on }\partial\Sigma,
		\\
		z(-\infty,y)=0,\quad z(+\infty,y)=0.
	\end{cases}
	\]
	For some positive constant $C$, the above equation can be
	rewritten as
	\[
	\begin{cases}
		\Delta z-\left(f(\bar{u})+\alpha(y)+c\right)z_{x_1}
		-Cz=h_3(x_1,y),
		\quad\text{in}~\Sigma,
		\\
		\partial_\nu z=0,\quad \text{on }\partial\Sigma,
		\\
		z(-\infty,y)=0,\quad z(+\infty,y)=0,
	\end{cases}
	\]
	where
	\[
	h_3(x_1,y)
	=-\left(f(u)-f(\bar{u})\right)u_{x_1}-Cz.
	\]
	From Theorem~\ref{theorem 3.1} and Remark~\ref{remark 3.3},
	we obtain
	\begin{equation}\label{4-3}
z=\kappa e^{\lambda_- x_1}\varphi(y)
		+O(e^{\widetilde\lambda_-x_1}),
		\quad\text{as}~x_1\to-\infty,
\end{equation}
	for some $\widetilde\lambda_->\lambda_-$.
	By applying Theorem~\ref{theorem 2.1} and Theorem
	\ref{theorem 2.2}, both $u$ and $\bar{u}$ satisfy
	\eqref{2-10} and \eqref{2-16} for some
	$\kappa_-,\kappa_+>0$, which shows that
	\[
	\begin{aligned}
		|f(u)-f(\bar{u})|\,|u_{x_1}|
		\leq L|u-\bar{u}|\,|u_{x_1}|
		\leq L\bar{C}|u-\bar{u}|
		\leq\widetilde{C}z,
		\quad\text{in}~\overline{\Sigma}.
	\end{aligned}
	\]
	Thus, we choose $C\geq\widetilde{C}$ such that
	\begin{equation}\label{4-4}
h_3(x_1,y)\leq0,
		\quad\text{in}~\overline{\Sigma}.
\end{equation}
	By applying the maximum principle and the Hopf lemma, we obtain
	\[
	z>0\quad\text{in}~\overline{\Sigma},
	\qquad\text{if}~z\not\equiv0.
	\]
	If $z\equiv0$, then $\bar{u}\equiv u$ and the proof is complete.
	Hence, in what follows, we assume that $z\not\equiv0$, so that
	\[
	\bar{u}-u=z>0,
	\quad\text{in}~\overline{\Sigma}.
	\]
	
	We may now define
	\[
	h_1(x_1,y)=f(\bar{u})-f(0),
	\qquad
	h_2(x_1,y)
	=\frac{f(\bar{u})-f(u)}{\bar{u}-u}u_{x_1}.
	\]
	The quotient defining $h_2$ is well defined since
	$\bar{u}-u>0$. Then $z$ satisfies
	\begin{equation}
		\label{4-5}
		\begin{cases}
			\Delta z
			-\left(f(0)+\alpha(y)+c+h_1(x_1,y)\right)z_{x_1}
			-h_2(x_1,y)z=0,
			\quad\text{in}~\Sigma,
			\\
			\partial_\nu z=0,\quad \text{on }\partial\Sigma,
			\\
			z(-\infty,y)=0,\quad z(+\infty,y)=0.
		\end{cases}
	\end{equation}
	Since $f$ is a Lipschitz continuous function on $[0,1]$, we have
	\[
	|h_2(x_1,y)|
	\leq L|u_{x_1}(x_1,y)|.
	\]
	Since both $u$ and $\bar{u}$ satisfy \eqref{3-4},
	$h_1(x_1,y)$ and $h_2(x_1,y)$ tend to $0$ uniformly with
	respect to $y\in\overline{\omega}$ as
	$x_1\to-\infty$.
	
	Then, by Theorem~\ref{theorem 3.3}, it holds that
	\begin{equation}\label{4-6}
C_\varepsilon e^{(\lambda_-+\varepsilon)x_1}
		\leq z(x_1,y),
		\quad\text{in}~\overline{\Sigma}^{-},
\end{equation}
	for some positive constant $\varepsilon$ satisfying
	$\varepsilon<\widetilde\lambda_--\lambda_-$.
	Equation \eqref{4-3} together with \eqref{4-6} shows that
	$\kappa>0$. This contradicts
	\[
	\bar{u}-u=o(e^{\lambda_- x_1}),
	\quad\text{as}~x_1\to-\infty,
	\]
	which follows from the assumption that both $u$ and $\bar{u}$
	satisfy \eqref{3-4} with the same constant ${A_-}$.
	Therefore, we have $\bar{u}\equiv u$.
	
	Similarly, under the condition that both $u$ and $\bar{u}$
	satisfy \eqref{3-5} with the same constant ${A_+}$, we can also
	prove that $\bar{u}\equiv u$.
\end{proof}
\begin{theorem}
	\label{theorem 4.3}
	Let $u,\bar{u}\in C^1
	(\overline{\Sigma})$ be two solutions of
	\eqref{4-1} satisfying $0<u,\bar{u}<1$. Assume that $u,\bar{u}$ satisfy \eqref{3-4} with
	respective positive constants ${A_-},\lambda_-$ and $\widetilde A_-,\lambda_-$, and satisfy
	\eqref{3-5} with respective constants ${A_+},\lambda_+$ and
	$\widetilde A_+,\lambda_+$, where
	$
	{A_-}>\widetilde A_-,$
	${A_+}<\widetilde A_+.
	$ Then, there exists $r>0$ such that $u^r=u(x_1+r,y)>\bar{u}(x_1,y)~\text{in}~\overline\Sigma.$
\end{theorem}
\begin{proof}
	We claim that
	\begin{equation}
		\label{4-7}
		\begin{cases}
			\text{there exists}~ R>0 \text{ such that }u(x_{1}',y)> \bar{u}(x_1,y) ~\text{for any}~x_{1}'\geq x_1,y\in\overline\omega,
			\\
			\text{whenever}~ x_1\geq R ~\text{or}~ x_{1}'\leq -R.
		\end{cases}
	\end{equation}
	Suppose that the above assertion is false. Then there exist sequences $N\to +\infty$, and $(x_{N}',y_N)$, $(x_N,y_N)\in\overline\Sigma$ with $x_N\geq N$ or $x_{N}'\leq-N$ such that
	\[u(x_{N}',y_N)\leq\bar{u}(x_N,y_N),\] where $x_{N}'\geq x_{N}$. Thus, there exists a subsequence $N_i\to+\infty$ such that $u(x'_{N_i}, y_{N_i}) \le \bar u(x_{N_i},y_{N_i})$ for all $i$,
	and either $x_{N_i} \ge N_i$ for all $i$, or $x'_{N_i} \le -N_i$ for all $i$. As $N_i\to+\infty$, this result contradicts the assumption that $u$ and $\bar{u}$ satisfy \eqref{3-4} with respective constants ${A_-},\widetilde A_-$ and \eqref{3-5}  with respective constants ${A_+},\widetilde A_+$, where ${A_-}>\widetilde A_-$ and ${A_+}<\widetilde A_+$. We also claim that
	\begin{equation}
		\label{4-8}
		\begin{cases}
			\text{there exists a positive constant $r_1$ such that } u(x_1+r,y)> \bar{u}(x_1,y),
			\\
			~\text{for any}~ r\geq r_1, y\in\overline\omega~ \text{and}~ x_1\leq -R.
		\end{cases}
	\end{equation}
	
	Suppose that the assertion above is false. Then there exist sequences $n\to+\infty$ and $(x_n+r_n,y_n)\in\overline\Sigma$ with $r_n\geq n$ such that
	\[u(x_n+r_n,y_n)\leq \bar{u}(x_n,y_n),\]
	where $x_n\leq -R$. Thus, there exists a subsequence $n_j\to +\infty$ such that $x_{n_j}+r_{n_j}$ converges to $x^*$, where $x^*$ has 3 possibilities: $+\infty$, a constant $c$ and $-\infty$. If $x^*=+\infty$,  $u(x_{n_j}+r_{n_j},y_{n_j})\to1$ as $n_j\to+\infty$ while $\bar{u}(x_{n_j},y_{n_j})\leq 1-\delta$ for some $\delta>0$, which is impossible. If $x^*=c$, $r_{n_j}\to+\infty$ and $x_{n_j}\to -\infty$ as $n_j\to+\infty$. Thus, $\bar{u}(x_{n_j},y_{n_j})\to 0$ as $n_j\to+\infty$ while $u(x_{n_j}+r_{n_j},y_{n_j})\geq \delta_1$ for some $\delta_1>0$, which is impossible. If $x^*=-\infty$, $r_{n_j}\to+\infty$ and $x_{n_j}\to -\infty$ as $n_j\to+\infty$. Since $u$ and $\bar{u}$ satisfy \eqref{3-4}, there exists a large $R'$ such that
	$C_1e^{\lambda_- x_1}\leq u,\bar{u}\leq C_2e^{\lambda_- x_1}$
	for $x_1\leq-R'$ and some positive constants $C_1,C_2$ with $C_1<C_2$. Then there exists a constant $n^*$ such that
	\[x_{n_j}<x_{n_j}+r_{n_j}\leq-R'~\text{and}~e^{\lambda_- r_{n_j}}>\frac{C_2}{C_1},\]
	for $n_j>n^*$. This implies that $\bar{u}(x_{n_j},y_{n_j})\leq C_2e^{\lambda_- x_{n_j}}$ and $C_2e^{\lambda_- x_{n_j}}<C_1e^{\lambda_- r_{n_j}}e^{\lambda_- x_{n_j}}\leq u(x_{n_j}+r_{n_j},y_{n_j})$ for $n_j>n^*$,  which is again impossible.
	
	Let $\bar{u}^*=\max\limits_{-R\leq x_1\leq R,y\in\overline\omega}\bar{u}(x_1,y)$, which satisfies $0<\bar{u}^*<1$. Since $0<u<1$ and $u$ satisfies \eqref{3-5}, it holds that
	\begin{equation}\label{4-9}
\text{there exists }x_1^*\geq R \text{ such that } u(x_1,y)>\bar{u}^*  \text{ for any } x_1\geq x_1^* \text{ and } y\in\overline\omega.
\end{equation}
	Therefore, by choosing $r\geq r_1+x_1^*+R$, \eqref{4-7} implies that
	\[
u^r(x_1,y)>\bar{u}(x_1,y),\quad\text{for}~x_1 \geq R;
\]
	\eqref{4-8} implies that
	\[u^r(x_1,y)>\bar{u}(x_1,y),\quad\text{for}~x_1 \leq -R;\]
	\eqref{4-9} implies that
	\[
u^r(x_1,y)>\bar{u}^*\geq\bar{u}(x_1,y),~\text{for}~-R\leq x_1 \leq R.
\]
Consequently, we have $u^r>\bar{u}~\text{in}~\overline\Sigma$ for  $r\geq r_1+x_1^*+R$.
\end{proof}

Suppose $u$ is a solution of \eqref{4-1} under the conditions  \eqref{3-1} and \eqref{4-2}, then, by applying Theorem~\ref{theorem 3.1} and Theorem~\ref{theorem 3.2}, it satisfies
\begin{itemize}
	\item for $x_1\to-\infty$
	\begin{equation}
		\label{4-10}
					u_{x_1}(x_1,y)=\lambda_-{A_-} e^{\lambda_- x_1}\varphi(y)+o(e^{\lambda_- x_1});
	\end{equation}
	\item for $x_1\to+\infty$
	\begin{equation}
		\label{4-11}
					u_{x_1}(x_1,y)=\lambda_+{A_+} e^{-\lambda_+ x_1}\widetilde{\varphi}(y)+o(e^{-\lambda_+ x_1}),
	\end{equation}
\end{itemize}
for some ${A_-},{A_+}>0$. Here $\lambda_->0$ is the principal eigenvalue of \eqref{2-5}
corresponding to $\beta(y)=f(0)+\alpha(y)+c$ and $a(y)=0$,
and $\varphi$ is the associated eigenfunction.
Similarly, $\lambda_+>0$ is the principal eigenvalue of \eqref{2-5}
corresponding to $\beta(y)=-(f(1)+\alpha(y)+c)$ and the same
$a(y)$, and $\widetilde{\varphi}$ is the associated eigenfunction. Therefore, from \eqref{4-10} and \eqref{4-11}, there exists $R>0$ such that $u_{x_1}\geq0$ for $|x_1|\geq R$. In fact, we can prove that any solution $u$ of \eqref{4-1} under assumptions
\eqref{3-1} and \eqref{4-2}
satisfies $u_{x_1}\ge0$ in $\overline\Sigma$, i.e., $u$ is monotonically increasing with respect to $x_1$, which will be established in the theorem below.

\begin{theorem}
	\label{theorem 4.4}
	Assume that \eqref{3-1} and \eqref{4-2} hold. Then, for any solution $u$ of \eqref{4-1}, it holds that
	\[u_{x_1}\geq 0,\quad\text{in}~\overline\Sigma.\]
\end{theorem}
\begin{proof}
The endpoint expansions \eqref{3-4}--\eqref{3-5}
hold with positive coefficients. Let us fix $r_0>0$. Then the front $u^{r_0}$ has
left coefficient $A_-e^{\lambda_- r_0}>A_-$ and right coefficient
$A_+e^{-\lambda_+r_0}<A_+$. Applying
Theorem~\ref{theorem 4.3} to $u^{r_0}$ and $u$, we obtain
$u^r>u$ for sufficiently large $r>0$. Here $u^r=u(x_1+r,y)$.
We now decrease $r$. If there were no contact at a finite point and
both endpoint coefficient inequalities remained strict, the endpoint
expansions and the positive gap on a bounded middle cylinder would
allow the shift to be decreased further.
	Then there necessarily exists $0\leq s<r$ such that one of the following three cases occurs first.
	\begin{enumerate}
	[label=\textup{Case~\arabic*.},leftmargin=*,itemsep=2pt]
\item ${A_-} e^{\lambda_- s}={A_-}$;
\item $u^s=u$ somewhere in $\overline\Sigma$;
\item ${A_+} e^{-\lambda_+ s}={A_+}$.
\end{enumerate}
	In all of the above cases, we have
	\begin{equation}\label{4-12}
u^{s+r'}> u,\quad\text{ for any }r'>0.
\end{equation}
	In Cases 1 and 3, it follows immediately that $s=0$. For Case 2, let $\bar{z}=u^s-u$, then it is non-negative and satisfies the following linear equation
	\begin{equation}
		\label{4-13}
		\begin{cases}
			\Delta \bar{z}-\left(f(u^s)+\alpha(y)+c\right)\bar{z}_{x_1}-C\bar{z}=h(u,u^s,u_{x_1})-C\bar{z},\quad\text{in}~\Sigma,
			\\
			\partial_\nu \bar{z}=0,\quad \text{on }\partial\Sigma,
		\end{cases}
	\end{equation}
	for $C>0$, where $h(u,u^s,u_{x_1})=-\left(f(u)-f(u^s)\right)u_{x_1}$.  Since $f$ is a  Lipschitz
	continuous function on $[0,1]$ and $u$ satisfies \eqref{4-10} and \eqref{4-11}, we obtain
	\begin{equation}
-\left(f(u)-f(u^s)\right)u_{x_1}-C\bar{z}\leq L|u^s-u||u_{x_1}|-C\bar{z}\leq \bar{C}\bar{z}-C\bar{z}\leq0,
\end{equation}
	by choosing $C\geq \bar{C}>0$. Thus, for $C\geq \bar{C}>0$, by applying the maximum principle and the Hopf lemma to \eqref{4-13}, we obtain
	\[
u^s\equiv u,\quad\text{in}~\overline\Sigma,
\]
	because  $\bar{z}\geq0$ in $\overline\Sigma$ and $\bar{z}=0$ somewhere in $\overline\Sigma$. Since $\lim\limits_{x_1\to-\infty}u(x_1,y)=0$ and $\lim\limits_{x_1\to+\infty}u(x_1,y)=1$, $u^s\equiv u~\text{in}~\overline\Sigma$ yields that $s=0$. Thus, in all three cases, we have $s=0$, which together with \eqref{4-12} implies that
	\[
u_{x_1}\geq 0,\quad\text{in}~\overline\Sigma.
\]
The proof is complete.
\end{proof}

Now, we are going to  prove the following theorem by applying Theorems \ref{theorem 4.2}-\ref{theorem 4.4}.
\begin{theorem}
	\label{theorem 4.5}
	Assume that \eqref{4-2} holds and $f$ is strictly decreasing on $[0,1]$.  Then,  the solution $u$ of \eqref{4-1}  is unique up to translation in the $x_1$-direction.
\end{theorem}
\begin{proof}
	Since $f$ is strictly decreasing on $[0,1]$, Theorem~\ref{theorem 4.1} yields \eqref{3-1}.
	From \eqref{3-1}, Theorem~\ref{theorem 3.1} together with Theorem~\ref{theorem 3.2} yields that any solution $u$ of \eqref{4-1} satisfies \eqref{3-4} and \eqref{3-5}
	for some respective ${A_-},\lambda_-,\varphi(y)>0$ and ${A_+},\lambda_+,\widetilde{\varphi}(y)>0$.
	
	Suppose that $u$ and $\widetilde u$ are solutions of \eqref{4-1} under the condition \eqref{3-1} and \eqref{4-2}, where they satisfy \eqref{3-4} with respective positive constants ${A_-},\widetilde A_-$ and satisfy \eqref{3-5}  with respective positive constants ${A_+},\widetilde A_+$. We know that $u^r$, the function obtained by translating $u$ arbitrarily in the $x_1$-direction, remains a solution to \eqref{4-1}, where $u^r = u(x_1+r,y)$ for some real number $r$, and $|r|$ denotes the translation distance. $u^r = u(x_1+r,y)$ satisfies \eqref{3-4} and \eqref{3-5} with ${A_-}$ replaced by ${A_-} e^{\lambda_- r}$ and ${A_+}$ replaced by ${A_+} e^{-\lambda_+ r}$. By choosing sufficiently large $r'$, we have ${A_-} e^{\lambda_- r'}>\widetilde A_-$ and ${A_+} e^{-\lambda_+ r'}<\widetilde A_+$. Then, Theorem~\ref{theorem 4.3} yields that there exists $r>0$ such that $u^{r'+r}>\widetilde{u}~\text{in}~\overline\Sigma$.
	
	Next, we decrease the shift $r'+r$. If there were no contact at a
finite point and both endpoint coefficient inequalities remained
strict, the endpoint expansions and the positive gap on a bounded
middle cylinder would allow the shift to be decreased further.
Thus we arrive at a shift $s$ at which one of the following first happens:
	\begin{enumerate}[label=\textup{Case~\Alph*.},leftmargin=*,itemsep=2pt]
\item ${A_-} e^{\lambda_- s}=\widetilde A_-$;
\item $u^s=\widetilde u$ somewhere in $\overline\Sigma$;
\item ${A_+} e^{-\lambda_+ s}=\widetilde A_+$.
\end{enumerate}
	We now prove that $u^s\equiv \widetilde{u}~\text{in}~ \overline\Sigma$ holds whenever any of these cases occurs. For Cases A and C, Theorems \ref{theorem 4.2}
	and \ref{theorem 4.4} imply that
	\[
	u^s\equiv \widetilde{u},
	\quad\text{in}~\overline\Sigma.
	\]
	For Case B, let $z:=u^s-\widetilde{u}\geq0$. Then $z$ satisfies
	\begin{equation}
		\label{4-15}
		\begin{cases}
			\Delta z-\left(f(u^s)+\alpha(y)+c\right)z_{x_1} -Cz=h(\widetilde{u},u^s,\widetilde{u}_{x_1}),\quad\text{in}~\Sigma,
			\\
			\partial_\nu z=0,\quad \text{on }\partial\Sigma,
		\end{cases}
	\end{equation}
	for $C>0$, where $h(\widetilde{u},u^s,\widetilde{u}_{x_1})=-\left(f(\widetilde{u})-f(u^s)\right)\widetilde{u}_{x_1}-Cz$. Then, we choose $C=\widetilde{C}$, where $\widetilde{C}$ satisfies
	\[
|-\left(f(\widetilde{u})-f(u^s)\right)\widetilde{u}_{x_1}|\leq L|u^s-\widetilde{u}||\widetilde{u}_{x_1}|\leq L\cdot\bar{C}|u^s-\widetilde{u}|\leq \widetilde{C}z,\quad\text{in}~\overline\Sigma,
\]
	because both $u$ and $\widetilde{u}$ satisfy \eqref{4-10} and \eqref{4-11}, and $f$ is a Lipschitz continuous function. For $C=\widetilde{C}$, by applying the maximum principle and the Hopf lemma to \eqref{4-15}, we can prove that
	\[
u^s\equiv \widetilde{u},\quad\text{in}~ \overline\Sigma,
\]
	when Case B happens. Consequently, for any solution $\bar{u}$ of \eqref{4-1}, we have $u^d=\bar{u}$, where $d\in\mathbb R$.
\end{proof}

\section{Weighted Setting and Local Continuation}\label{sec:local-continuation}

We first choose a common weight along the continuation path and establish
weighted bounds for the axial derivative of an existing cylindrical wave front.
We then formulate the local perturbation problem in these spaces.

\subsection{Endpoint exponents and the two-sided weight}

We begin with the principal characteristic exponents and establish a spectral gap common to the continuation path.

For the left and reflected right endpoints, we define
\begin{equation}\label{5-1}
 \widehat b_{\tau,-}(y):=f(0)+\alpha_\tau(y)+c_*,
 \qquad
 \widehat b_{\tau,+}(y):=-\bigl(f(1)+\alpha_\tau(y)+c_*\bigr).
\end{equation}
Their means are independent of $\tau$:
\begin{equation}\label{5-2}
 m_-:=\frac1{|\omega|}\int_\omega\widehat b_{\tau,-}\,\mathrm{d} y=f(0)-H(1)>0,
 \qquad
 m_+:=\frac1{|\omega|}\int_\omega\widehat b_{\tau,+}\,\mathrm{d} y=H(1)-f(1)>0.
\end{equation}
For $s\in\{-,+\}$ and $(\tau,\lambda)\in[0,1]\times\mathbb{R}$, let $\mu_s(\tau,\lambda)$ denote the principal Neumann eigenvalue of
\begin{equation}\label{5-3}
 \begin{cases}
 -\Delta_y\varphi+\lambda\widehat b_{\tau,s}(y)\varphi=\mu_s(\tau,\lambda)\varphi, \quad \text{in }\omega,\\
 \partial_\nu\varphi=0, \quad \text{on }\partial\omega.
 \end{cases}
\end{equation}
Its variational characterization is
\begin{equation}\label{5-4}
 \mu_s(\tau,\lambda)
 =\inf_{\substack{\varphi\in H^1(\omega)\\ \norm{\varphi}_{L^2(\omega)}=1}}
 \left\{\int_\omega|\nabla_y\varphi|^2\,\mathrm{d} y
 +\lambda\int_\omega\widehat b_{\tau,s}(y)\varphi^2\,\mathrm{d} y\right\}.
\end{equation}
A left-end mode $e^{\lambda x_1}\varphi(y)$ and a right-end decaying mode $e^{-\lambda x_1}\varphi(y)$ both lead to
\begin{equation}\label{5-5}
 \mu_s(\tau,\lambda)=\lambda^2.
\end{equation}

\begin{lemma}\label{lemma 5.1}
For each $s\in\{-,+\}$ the map $(\tau,\lambda)\mapsto\mu_s(\tau,\lambda)$ is continuous. More precisely, one has
\[
 |\mu_s(\tau,\lambda)-\mu_s(\sigma,\eta)|
 \le \norm{\lambda\widehat b_{\tau,s}-\eta\widehat b_{\sigma,s}}_{L^\infty(\omega)}.
\]
\end{lemma}

\begin{proof}
Apply \eqref{5-4} to the same unit vector for both parameter pairs and then interchange the pairs. Since
\[
 \norm{\widehat b_{\tau,s}-\widehat b_{\sigma,s}}_{L^\infty(\omega)}
 \le |\tau-\sigma|\norm{\alpha-\bar\alpha}_{L^\infty(\omega)},
\]
the asserted continuity follows.
\end{proof}

\begin{lemma}\label{lemma 5.2}
For fixed $\tau$ and $s$, the function $\lambda\mapsto\mu_s(\tau,\lambda)$ is concave. The principal eigenvalue is simple and depends $C^1$ on $\lambda$. If $\varphi_{\tau,s,\lambda}>0$ is normalized in $L^2(\omega)$, then we have
\begin{equation}\label{5-6}
 \partial_\lambda\mu_s(\tau,\lambda)
 =\int_\omega\widehat b_{\tau,s}(y)\varphi_{\tau,s,\lambda}^2(y)\,\mathrm{d} y,
\end{equation}
and
\begin{equation}\label{5-7}
 \partial_\lambda\mu_s(\tau,0)=m_s.
\end{equation}
\end{lemma}

\begin{proof}
The principal eigenvalue is simple, and
Proposition~\ref{proposition 2.1} gives its $C^1$ dependence
and derivative formula.
Concavity follows directly from \eqref{5-4}: for each normalized $\varphi$ the Rayleigh quotient is affine in $\lambda$, and the infimum of affine functions is concave. At $\lambda=0$ the normalized principal eigenfunction is $|\omega|^{-1/2}$, so \eqref{5-7} follows from \eqref{5-6}.
\end{proof}

\begin{lemma}\label{lemma 5.3}
For every $\tau\in[0,1]$ and $s\in\{-,+\}$, equation \eqref{5-5} has exactly one positive root besides $\lambda=0$. Denote it by $\lambda_s(\tau)$. Moreover, there is a constant $\underline\lambda_s>0$, independent of $\tau$, such that
\[
 \lambda_s(\tau)\ge\underline\lambda_s.
\]
\end{lemma}

\begin{proof}
Set
\[
 G_s(\tau,\lambda):=\mu_s(\tau,\lambda)-\lambda^2.
\]
By Lemma~\ref{lemma 5.2}, $G_s(\tau,\cdot)$ is strictly concave, with
\[
 G_s(\tau,0)=0,
 \qquad
 \partial_\lambda G_s(\tau,0)=m_s>0.
\]
Thus it is positive for small positive $\lambda$. Testing \eqref{5-4} with the normalized constant gives
\[
 \mu_s(\tau,\lambda)\le m_s\lambda,
\]
so $G_s(\tau,\lambda)\le m_s\lambda-\lambda^2\to-\infty$ as $\lambda\to+\infty$. Strict concavity yields exactly one positive zero.

It remains to keep that zero away from the origin uniformly in $\tau$. We first claim that there exists $r_s>0$ such that
\[
 \partial_\lambda\mu_s(\tau,\lambda)\ge\frac{m_s}{2}
 \qquad(\tau\in[0,1],\ 0\le\lambda\le r_s).
\]
Otherwise there are $\tau_j\to\tau_\infty$ along a subsequence and $\lambda_j\downarrow0$ such that the inequality fails. The corresponding normalized positive eigenfunctions are bounded in
$H^1(\omega)$. After passing to a further subsequence, they converge
weakly in $H^1(\omega)$ and, by compact Sobolev embedding, strongly in
$L^2(\omega)$. Their limit $\varphi_\infty$ satisfies
\[
 -\Delta_y\varphi_\infty=0\quad\hbox{in }\omega,
 \qquad \partial_\nu\varphi_\infty=0\quad\hbox{on }\partial\omega,
 \qquad \|\varphi_\infty\|_{L^2(\omega)}=1.
\]
Connectedness of $\omega$ therefore gives $\varphi_\infty=|\omega|^{-1/2}$. Formula \eqref{5-6} then yields $\partial_\lambda\mu_s(\tau_j,\lambda_j)\to m_s$ as $j\to+\infty$, a contradiction.

Consequently, for $0\le\lambda\le r_s$, we have
\[
 \mu_s(\tau,\lambda)-\mu_s(\tau,0)
 =\int_0^\lambda \partial_\ell\mu_s(\tau,\ell)\,\mathrm d\ell
 \ge\frac{m_s}{2}\lambda.
\]
If in addition $0<\lambda<m_s/4$, then $\mu_s(\tau,\lambda)>\lambda^2$. Hence the positive root satisfies
\[
 \lambda_s(\tau)\ge
 \underline\lambda_s:=\min\left\{r_s,\frac{m_s}{4}\right\}>0.
\]
\end{proof}

\begin{proposition}\label{proposition 5.1}
The functions $\tau\mapsto\lambda_-(\tau)$ and $\tau\mapsto\lambda_+(\tau)$ are continuous on $[0,1]$. In particular, we have
\begin{equation}\label{5-8}
 \lambda_*:=\min_{\tau\in[0,1]}\min\{\lambda_-(\tau),\lambda_+(\tau)\}>0.
\end{equation}
\end{proposition}

\begin{proof}
At a positive root, one has
\[
 \lambda_s(\tau)^2=\mu_s(\tau,\lambda_s(\tau))\le m_s\lambda_s(\tau),
\]
so $0<\lambda_s(\tau)\le m_s$. If $\tau_j\to\tau$, every subsequence of $\lambda_s(\tau_j)$ has a further convergent subsequence with a strictly positive limit by Lemma~\ref{lemma 5.3}. Joint continuity of $\mu_s$ from Lemma~\ref{lemma 5.1} shows that the limit solves \eqref{5-5} at $\tau$, and uniqueness of the positive root identifies it with $\lambda_s(\tau)$. Thus the whole sequence converges. Compactness of $[0,1]$ and the uniform lower bound yield \eqref{5-8}.
\end{proof}

We now record an elementary fact that is particularly useful for the scalar endpoint pencils. For a real-valued $\beta\in C^0(\overline\omega)$ and $z\in\mathbb C$, define the differential pencil
\[
 P_\beta(z)\varphi:=-\Delta_y\varphi+z\beta(y)\varphi-z^2\varphi,
 \qquad \partial_\nu\varphi=0.
\]
Whenever an operator realization is needed, we use
\[
 P_\beta(z):W^{2,p}_N(\omega)\longrightarrow L^p(\omega),
 \qquad 1<p<+\infty.
\]

\begin{lemma}\label{lemma 5.4}
If $P_\beta(z)\varphi=0$ for some nonzero $\varphi$, then we have $z\in\mathbb{R}$.

Since $0$ is a real principal eigenvalue for $a=0$,
the conclusion follows from Remark~\ref{remark 2.3}.
\end{lemma}

For $0<\lambda<\lambda_s(\tau)$, strict concavity gives $\mu_s(\tau,\lambda)>\lambda^2$. Since every eigenvalue of $-\Delta_y+\lambda\widehat b_{\tau,s}$ is at least its principal eigenvalue, no characteristic root can occur in that interval. Lemma~\ref{lemma 5.4} rules out nonreal characteristic values. Thus
$P_{\widehat b_{\tau,s}}$ has no characteristic value $z$ with
$0<\operatorname{Re}z<\lambda_s(\tau)$.

We next recall a uniform local elliptic estimate on translated slabs.

We shall repeatedly use the standard local $W^{2,p}$ estimate up to the lateral boundary under the homogeneous Neumann condition. Let
\[
 \mathscr L_j z=-\Delta z+a_j(x_1,y)z_{x_1}+c_j(x_1,y)z,
 \qquad \partial_\nu z=0,
\]
where the lower-order coefficients are uniformly bounded, and set
\[
 Q_k=(k-2,k+2)\times\omega,
 \qquad Q'_k=(k-1,k+1)\times\omega.
\]
Then, we have
\begin{equation}\label{5-9}
 \|z\|_{W^{2,p}(Q'_k)}
 \le C\bigl(\|\mathscr L_jz\|_{L^p(Q_k)}+\|z\|_{L^p(Q_k)}\bigr),
\end{equation}
here $C$ is independent of $j$ and $k$. Summing the $p$-th powers over $k\in\mathbb Z$ and using finite overlap gives the global estimate
\begin{equation}\label{5-10}
 \|z\|_{W^{2,p}(\Sigma)}
 \le C\bigl(\|\mathscr L_j z\|_{L^p(\Sigma)}+\|z\|_{L^p(\Sigma)}\bigr),
 \qquad z\in W^{2,p}_N(\Sigma),\quad 1<p<+\infty.
\end{equation}
The same local estimates and Sobolev embedding on uniformly translated slabs will also be used to obtain pointwise bounds.

We now construct a common two-sided exponential weight.

The notation and derivative-weight convention were fixed in Section~\ref{sec:introduction}.  We first record a density fact needed below.

\begin{lemma}\label{lemma 5.5}
Let $1<p<+\infty$ and let $\rho=\rho(x_1)$ be smooth with bounded first two derivatives.  Define
\[
 \mathscr D_N
 :=\{\phi\in C^\infty(\overline\Sigma):
       \operatorname{supp}_{x_1}\phi\Subset\mathbb R,
       \ \partial_\nu\phi=0\hbox{ on }\partial\Sigma\}.
\]
Then $\mathscr D_N$ is dense in $W^{2,p}_{\rho,N}(\Sigma)$.
\end{lemma}

\begin{proof}
Since $\rho=\rho(x_1)$ depends only on $x_1$, one has
\[
 \partial_\nu(e^\rho u)=e^\rho\partial_\nu u,
 \quad\text{on }\partial\Sigma.
\]
Moreover, because $\rho'$ and $\rho''$ are bounded, multiplication by $e^\rho$ is an isomorphism between the weighted and unweighted $W^{2,p}$ spaces by \eqref{1-3}. It is therefore enough to prove density in $W^{2,p}(\Sigma)$ under the homogeneous Neumann boundary condition.

Let $\chi_R=\chi_R(x_1)$ be a standard axial cutoff. Since $\chi_R$ is independent of $y$, the Neumann condition is preserved, and the standard cutoff estimate gives
\[
 \chi_Ru\longrightarrow u
 \quad\text{in }W^{2,p}(\Sigma)\quad\text{as }R\to+\infty.
\]
For fixed $R$, ordinary smooth approximation
\cite[Theorem~1.4.2.1]{Grisvard1985}, followed by a fixed axial cutoff,
gives $v_j\in C^\infty(\overline\Sigma)$ such that
\[
 \operatorname{supp}_{x_1}v_j\subset[-a,a],
 \qquad v_j\longrightarrow\chi_Ru
 \quad\text{in }W^{2,p}(\Sigma)\quad\text{as }j\to+\infty,
\]
where $a>0$ is fixed. Choose $b>a+1$ and identify the ends of
$(-b,b)\times\omega$, obtaining the periodic cylinder
$M=(\mathbb R/2b\mathbb Z)\times\omega$. Since $v_j$ vanish near the
identified ends, they define smooth functions on $M$. The normal traces
$g_j=\partial_\nu v_j$ satisfy
\[
 g_j\longrightarrow0
 \quad\text{in }W^{1-1/p,p}(\partial M)\quad\text{as }j\to+\infty
\]
by the trace theorem \cite[Theorem~1.5.1.2]{Grisvard1985}; for $p=2$,
see also \cite[Chapter~1, Theorem~8.3]{LionsMagenes}.

On $M$, consider the auxiliary problem
\[
 \begin{cases}
  (-\Delta+1)\widetilde z_j=0,\quad\text{in }M,\\
  \partial_\nu\widetilde z_j=g_j,\quad\text{on }\partial M.
 \end{cases}
\]
Since $g_j$ is smooth, the Lax--Milgram theorem gives a unique
$H^1(M)$ solution. Elliptic boundary regularity then gives
$\widetilde z_j\in C^\infty(\overline M)$, in particular
$\widetilde z_j\in W^{2,p}(M)$. For every $w\in W^{2,p}(M)$, the $W^{2,p}$ estimate gives
\[
 \|w\|_{W^{2,p}(M)}
 \le C\bigl(\|(-\Delta+1)w\|_{L^p(M)}
       +\|\partial_\nu w\|_{W^{1-1/p,p}(\partial M)}
       +\|w\|_{L^p(M)}\bigr).
\]
The last term can be removed by compactness and uniqueness.
Suppose that the estimate without this term were false. Then there
would exist $w_k\in W^{2,p}(M)$ such that
\[
\|w_k\|_{W^{2,p}(M)}=1,
\qquad
\|(-\Delta+1)w_k\|_{L^p(M)}
+\|\partial_\nu w_k\|_{W^{1-1/p,p}(\partial M)}
<\frac1k.
\]
By compactness, we may extract a subsequence, still denoted \(w_k\), such that, as \(k\to+\infty\),
\[
w_k\rightharpoonup w \quad\text{in }W^{2,p}(M),
\qquad
w_k\longrightarrow w \quad\text{in }L^p(M).
\]
Passing to the weak limit under the bounded differential and trace
operators gives
\[
(-\Delta+1)w=0 \quad\text{in }M,
\qquad
\partial_\nu w=0, \quad\text{on }\partial M.
\]
Elliptic regularity for the homogeneous Neumann problem gives
$w\in H^1(M)$. Testing the equation with $\overline w$ yields
\[
0=\int_M(-\Delta w+w)\overline w
=\int_M\bigl(|\nabla w|^2+|w|^2\bigr),
\]
so $w=0$ and therefore $\|w_k\|_{L^p(M)}\to0$ as $k\to+\infty$.
The preceding $W^{2,p}$ estimate therefore yields
\[
\begin{aligned}
1=\|w_k\|_{W^{2,p}(M)}
&\le C\Bigl(\|(-\Delta+1)w_k\|_{L^p(M)}
 +\|\partial_\nu w_k\|_{W^{1-1/p,p}(\partial M)}
 +\|w_k\|_{L^p(M)}\Bigr)\\
&\le C\Bigl(\frac1k+\|w_k\|_{L^p(M)}\Bigr)\longrightarrow0\qquad\text{as }k\to+\infty,
\end{aligned}
\]
a contradiction. Consequently, we have
\[
\|\widetilde z_j\|_{W^{2,p}(M)}
\le C\|g_j\|_{W^{1-1/p,p}(\partial M)}
\longrightarrow0\qquad\text{as }j\to+\infty.
\]
Choose $\eta\in C_c^\infty((-b,b))$ equal to one on $[-a,a]$.
On the representative cylinder $(-b,b)\times\omega$, set
$z_j=\eta(x_1)\widetilde z_j$ and extend it by zero to $\Sigma$.
Then $z_j$ is smooth with compact axial support. Since $\eta$ is axial
and equals one on the support of $g_j$,
\[
 \partial_\nu z_j=\eta g_j=g_j,
 \qquad
 \|z_j\|_{W^{2,p}(\Sigma)}
 \le C_\eta\|\widetilde z_j\|_{W^{2,p}(M)}\longrightarrow0\qquad\text{as }j\to+\infty.
\]
Hence $v_j-z_j\in\mathscr D_N$ and $v_j-z_j\to\chi_Ru$ in
$W^{2,p}(\Sigma)$ as $j\to+\infty$. A diagonal choice as $R\to+\infty$, followed by
conjugation by $e^{-\rho}$, proves the claim.
\end{proof}

Choose
\begin{equation}\label{5-11}
 0<\eta_-<\frac{\lambda_*}{2},
 \qquad
 0<\eta_+<\frac{\lambda_*}{2},
\end{equation}
and a smooth nonnegative two-sided weight $\rho$ such that
\begin{equation}\label{5-12}
 \rho(x_1)=-\eta_-x_1\quad(x_1\le-2),
 \qquad
 \rho(x_1)=\eta_+x_1\quad(x_1\ge2).
\end{equation}

\begin{proposition}\label{proposition 5.2}
Let $\tau\in\mathcal S$ and let $u_\tau$ be the corresponding front. Then, for every $1<p<+\infty$, one has
\[
 (u_\tau)_{x_1}\in X^p_\rho.
\]
\end{proposition}

\begin{proof}
Write $w_\tau=(u_\tau)_{x_1}$. The endpoint expansions in Theorems~\ref{theorem 3.1}--\ref{theorem 3.2} and Remark~\ref{remark 3.3} give the principal exponential decay of the first derivative: there are constants depending on $\tau$ such that
\[
 |w_\tau(x_1,y)|\le C_\tau e^{\lambda_-(\tau)x_1}\quad(x_1\le-1),
 \qquad
 |w_\tau(x_1,y)|\le C_\tau e^{-\lambda_+(\tau)x_1}\quad(x_1\ge1).
\]
By Lemma~\ref{lemma 4.1}, $w_\tau$ satisfies
\[
 -\Delta w_\tau+b_\tau(w_\tau)_{x_1}+q_\tau w_\tau=0,
 \qquad \partial_\nu w_\tau=0,
\]
where
\[
 b_\tau=f(u_\tau)+\alpha_\tau+c_*,
 \qquad q_\tau=f'(u_\tau)(u_\tau)_{x_1},
\]
and both lower-order coefficients are bounded. We now bootstrap the zero-order exponential decay to two derivatives by the translated-slab estimate \eqref{5-9}. For $k\le-3$, we have
\[
 \|w_\tau\|_{W^{2,p}(Q_k')}
 \le C\|w_\tau\|_{L^p(Q_k)}
 \le C_\tau e^{\lambda_-(\tau)k},
\]
where the constant in the first inequality is independent of $k$. Since $\rho(x_1)=-\eta_-x_1$ on the left end and $x_1$ differs from $k$ by a uniformly bounded amount on $Q_k'$, for every $|\gamma|\le2$ we have
\[
 \|e^\rho D^\gamma w_\tau\|_{L^p(Q_k')}
 \le C_\tau e^{(\lambda_-(\tau)-\eta_-)k}.
\]
Because $\eta_-<\lambda_-(\tau)$, summing the $p$-th powers over $k\le-3$ gives the required weighted $W^{2,p}$ integrability at the left end. The same argument on $k\ge3$ gives
\[
 \|e^\rho D^\gamma w_\tau\|_{L^p(Q_k')}
 \le C_\tau e^{-(\lambda_+(\tau)-\eta_+)k},
\]
which is summable because $\eta_+<\lambda_+(\tau)$. Taking any $p>n$ and using the local embedding $W^{2,p}\hookrightarrow C^1$ on the translated slabs gives the same exponential order for $|\nabla w_\tau|$ at both ends. The boundary condition is preserved by axial differentiation, so $\partial_\nu w_\tau=0$ on $\partial\Sigma$. Hence $w_\tau\in X^p_\rho$.
\end{proof}

\begin{remark}\label{remark 5.1}
The weight is chosen uniformly along the continuation path with
$\eta_-<\lambda_-(\tau)$ and $\eta_+<\lambda_+(\tau)$.
The constants $C_{\tau,\gamma}$ may depend on $\tau$.
\end{remark}

\subsection{Nonlinear perturbation and linearization}

Fix $\tau_0\in\mathcal S$ and let $u_{\tau_0}$ be the corresponding normalized front. The openness problem is local: for $\tau$ close to $\tau_0$ we seek a new front in the form
\[
U=u_{\tau_0}+h.
\]
Use the two-sided weight $\rho$ in \eqref{5-12}. Fix $p>n$ and recall $X^p_\rho=W^{2,p}_{\rho,N}(\Sigma)$ and $Y^p_\rho=L^p_\rho(\Sigma)$.
For $h\in X^p_\rho$, the norm equivalence \eqref{1-3} and the translated-slab Sobolev embedding used in the proof of Lemma~\ref{lemma 5.6} give
\[
 |h(x_1,y)|+|\nabla h(x_1,y)|\le C e^{-\rho(x_1)}\|h\|_{X^p_\rho}.
\]
By \eqref{5-12}, $h$ and its first derivatives therefore vanish uniformly at both ends. Hence $u_{\tau_0}+h$ has the same end states as $u_{\tau_0}$.

For the local implicit-function argument, extend the same affine formula in \eqref{1-4} to all $\tau\in\mathbb R$ and define
\begin{equation}\label{5-13}
\mathscr F(h,\tau)
:=-\Delta(u_{\tau_0}+h)
+\bigl(f(u_{\tau_0}+h)+\alpha_\tau(y)+c_*\bigr)(u_{\tau_0}+h)_{x_1}.
\end{equation}
Set
\begin{equation}\label{5-14}
\mathscr G(h,\tau):=\bigl(\mathscr F(h,\tau),\Phi(u_{\tau_0}+h)\bigr),
\end{equation}
then $\mathscr G(0,\tau_0)=0$.

We first identify the natural codomain and verify the nonlinear compatibility condition.

Define
\begin{equation}\label{5-15}
Y^p_{\rho,0}:=\left\{g\in Y^p_\rho:\int_\Sigma g=0\right\}.
\end{equation}
Define the continuous functional
\[
 m:Y^p_\rho\longrightarrow\mathbb R,\qquad m(g):=\int_\Sigma g.
\]
Since $e^{-\rho}\in L^{p'}(\Sigma)$, H\"older's inequality gives
\[
 |m(g)|\le \|e^\rho g\|_{L^p(\Sigma)}\|e^{-\rho}\|_{L^{p'}(\Sigma)}.
\]
The functional is nonzero, hence
$Y^p_{\rho,0}=\ker m$ is a closed codimension-one subspace of $Y^p_\rho$.
The next elementary estimate will be used twice: first to show that the nonlinear perturbation map is
$C^1$, and second to justify the decay of perturbations at the two ends.

\begin{lemma}\label{lemma 5.6}
Let $p>n$ and $h,k\in X^p_\rho$. Then, it holds that
\[
\|h\|_{C_b^1(\overline\Sigma)}\le C\|h\|_{X^p_\rho},
\qquad
\|h\,k_{x_1}\|_{Y^p_\rho}\le C\|h\|_{X^p_\rho}\|k\|_{X^p_\rho}.
\]
\end{lemma}
\begin{proof}
By \eqref{1-3}, $v=e^\rho h$ belongs to ordinary $W^{2,p}(\Sigma)$. Applying $W^{2,p}\hookrightarrow C^1$ on uniformly translated unit slabs and taking the supremum yields a uniform $C^1$ bound. Since $e^{-\rho}\le1$ and $\rho'$ is bounded, the same holds for $h$. Moreover, we have
\[
\|h\,k_{x_1}\|_{Y^p_\rho}
=\|h\,e^\rho k_{x_1}\|_{L^p(\Sigma)}
\le \|h\|_{L^\infty(\Sigma)}\|e^\rho k_{x_1}\|_{L^p(\Sigma)}.
\]
The proof is complete.
\end{proof}

The nonlinear residual $\mathscr F$ defined in \eqref{5-13} satisfies a zero-integral compatibility condition, which will be identified with the range condition $\operatorname{Ran}L=Y^p_{\rho,0}$ in \eqref{7-31}.

\begin{lemma}\label{lemma 5.7}
Let $p>n$. For $h\in X^p_\rho$ and $\tau\in\mathbb R$, one has
\[
\int_\Sigma\mathscr F(h,\tau)=0.
\]
Consequently, we have
\[
\mathscr G:X^p_\rho\times\mathbb R\longrightarrow Y^p_{\rho,0}\times\mathbb R.
\]
\end{lemma}
\begin{proof}
Put $U=u_{\tau_0}+h$. Proposition~\ref{proposition 5.2} gives
$(u_{\tau_0})_{x_1}\in X^p_\rho\subset Y^p_\rho$. Subtracting $\mathscr F(0,\tau_0)=0$ from \eqref{5-13}, we obtain
\begin{align*}
\mathscr F(h,\tau)
={}&-\Delta h+\bigl(f(U)+\alpha_\tau+c_*\bigr)h_{x_1}+\bigl(f(U)-f(u_{\tau_0})+\alpha_\tau-\alpha_{\tau_0}\bigr)
   (u_{\tau_0})_{x_1}.
\end{align*}
All coefficients are bounded because $U$ is bounded by
Lemma~\ref{lemma 5.6}. Hence $\mathscr F(h,\tau)\in Y^p_\rho$.
Also $U_{x_1},\Delta U\in Y^p_\rho$, using \eqref{1-5} for $u_{\tau_0}$ at $\tau=\tau_0$ and $c=c_*$, together with the definition of $X^p_\rho$. Both terms are absolutely integrable
by H\"older's inequality and $e^{-\rho}\in L^{p'}(\Sigma)$.
The norm equivalence \eqref{1-3}, the embedding argument in the proof of Lemma~\ref{lemma 5.6}, and the weight \eqref{5-12} imply that $h$ and $\nabla h$ vanish uniformly at both ends. Together with the endpoint expansions in Theorems~\ref{theorem 3.1}--\ref{theorem 3.2}, this gives
\[
U(-\infty,y)=0,\qquad U(+\infty,y)=1,\qquad
\nabla U(\pm\infty,\cdot)=0,
\]
uniformly in $y$. Integrating over bounded cylinders and taking the axial limits gives
\[
\int_\Sigma(-\Delta U)=0,\qquad
\int_\Sigma f(U)U_{x_1}=|\omega|H(1).
\]
Likewise, direct integration gives
\[
\int_\Sigma\alpha_\tau(y)U_{x_1}=|\omega|\bar\alpha,\qquad
\int_\Sigma c_*U_{x_1}=c_*|\omega|.
\]
Since $c_*=-H(1)-\bar\alpha$, the sum vanishes.
\end{proof}

\Needspace{5\baselineskip}
\begin{proposition}\label{proposition 5.3}
For $p>n$, there exist a neighborhood $\mathcal U\subset X^p_\rho$ of $0$ and an open interval $I\subset\mathbb R$ containing $\tau_0$ such that
\[
 \mathscr G:\mathcal U\times I\longrightarrow Y^p_{\rho,0}\times\mathbb R
\]
is $C^1$.  For every $(h,\tau)\in\mathcal U\times I$ and $\phi\in X^p_\rho$, one has
\begin{equation}\label{5-16}
D_h\mathscr G(h,\tau)\phi
=
\left(
-\Delta\phi+\bigl(f(U)+\alpha_\tau+c_*\bigr)\phi_{x_1}
+f'(U)U_{x_1}\phi,\,
\ell(\phi)
\right),
\end{equation}
where $U=u_{\tau_0}+h$ and
\[
\ell(\phi):=\frac1{|\omega|}\int_\omega\phi(0,y)\,\mathrm{d}y.
\]
Thus $D_h\mathscr G(h,\tau)\in\mathcal L(X^p_\rho,Y^p_{\rho,0}\times\mathbb R)$.
\end{proposition}
\begin{proof}
By Lemma~\ref{lemma 5.6}, $X^p_\rho\hookrightarrow C_b^1(\overline\Sigma)$. Hence, for $h$ in a fixed small neighborhood of $0$, the range of $U=u_{\tau_0}+h$ is contained in one compact interval. Therefore $f,f',f''$ are uniformly bounded there. For $\phi\in X^p_\rho$, direct differentiation gives
\[
D_h\mathscr F(h,\tau)\phi
=-\Delta\phi+\bigl(f(U)+\alpha_\tau+c_*\bigr)\phi_{x_1}
+f'(U)U_{x_1}\phi,
\]
while
\[
D\Phi(U)\phi=\frac1{|\omega|}\int_\omega\phi(0,y)\,\mathrm{d}y=\ell(\phi).
\]
This yields the formula in \eqref{5-16}. For an increment $k\in X^p_\rho$, define the remainder after subtracting this linear part by
\begin{align*}
R(k)&:=\mathscr F(h+k,\tau)-\mathscr F(h,\tau)-D_h\mathscr F(h,\tau)k\\
&=[f(U+k)-f(U)-f'(U)k]U_{x_1}+[f(U+k)-f(U)]k_{x_1}.
\end{align*}
Taylor's formula yields
\[
 |f(U+k)-f(U)-f'(U)k|\le C|k|^2,
 \qquad |f(U+k)-f(U)|\le C|k|.
\]
By Proposition~\ref{proposition 5.2},
$\|U_{x_1}\|_{Y^p_\rho}$ is bounded on a bounded neighborhood
$\mathcal U$ of $0$. This bound and Lemma~\ref{lemma 5.6} give
\[
 \|R(k)\|_{Y^p_\rho}\le C\|k\|_{X^p_\rho}^2=o(\|k\|_{X^p_\rho})\quad\text{as }\|k\|_{X^p_\rho}\to0.
\]
The same product estimates, together with the uniform continuity of $f'$ and $f''$ on the fixed compact range of $U$, give continuity of $(h,\tau)\mapsto D_h\mathscr G(h,\tau)$ in operator norm.  The $\tau$-derivative is
\[
 D_\tau\mathscr G(h,\tau)=\bigl((\alpha-\bar\alpha)U_{x_1},0\bigr),
\]
which is continuous by the same estimates.  Hence $\mathscr G$ is jointly $C^1$.
\end{proof}

We next compute the linearization and formulate the precise operator problem for openness.

Set
\[
b(x_1,y):=f(u_{\tau_0}(x_1,y))+\alpha_{\tau_0}(y)+c_*.
\]
The linearization at $(0,\tau_0)$ is
\begin{equation}\label{5-17}
L\phi:=D_h\mathscr F(0,\tau_0)\phi
=-\Delta\phi+b\phi_{x_1}+f'(u_{\tau_0})(u_{\tau_0})_{x_1}\phi.
\end{equation}
Since $b_{x_1}=f'(u_{\tau_0})(u_{\tau_0})_{x_1}$, we may equivalently write
\begin{equation}\label{5-18}
L\phi=-\Delta\phi+\partial_{x_1}(b\phi).
\end{equation}
By Lemma~\ref{lemma 4.1}, axial differentiation is justified and gives
\begin{equation}\label{5-19}
 w:=(u_{\tau_0})_{x_1}>0,\qquad Lw=0.
\end{equation}
Thus $L$ is not invertible because of translation invariance, while
\begin{equation}\label{5-20}
\ell(w)=\frac1{|\omega|}\int_\omega (u_{\tau_0})_{x_1}(0,y)\,\mathrm{d}y>0.
\end{equation}
The precise derivative needed by the implicit-function theorem is
\begin{equation}\label{5-21}
D_h\mathscr G(0,\tau_0)
=(L,\ell):X^p_\rho\longrightarrow Y^p_{\rho,0}\times\mathbb R.
\end{equation}

Thus the openness argument reduces to the following linear problem. With the weight fixed in \eqref{5-12}, we first prove that $L:X^p_\rho\to Y^p_\rho$ is Fredholm. We then identify the translation kernel and the one-dimensional cokernel, show that $\operatorname{Ran} L=Y^p_{\rho,0}$, and finally use $\ell(w)>0$ to remove the translation direction. Sections~\ref{sec:endpoint-fredholm} and \ref{sec:linear-invertibility} carry out these steps.

\section{Endpoint Inverses and Fredholm Property}\label{sec:endpoint-fredholm}

We study the full-cylinder endpoint operators by the Fourier pencil.

Consider the full-cylinder endpoint operator
\begin{equation}\label{6-1}
 A_\beta=-\partial_{x_1}^2-\Delta_y+\beta(y)\partial_{x_1},
 \qquad \partial_\nu u=0.
\end{equation}
For an exponential mode $u=e^{zx_1}\varphi(y)$, recall the pencil
\begin{equation}\label{6-2}
 P_\beta(z)\varphi
 :=-\Delta_y\varphi+z\beta(y)\varphi-z^2\varphi,
 \qquad \partial_\nu\varphi=0.
\end{equation}
A real number $d$ is called noncritical if the line $\{z\in\mathbb{C}:\Re z=d\}$ contains no characteristic value of \eqref{6-2}. Because of Lemma~\ref{lemma 5.4}, in the present scalar problem this is equivalent to $d$ itself not being a real characteristic root.

For the linear weight
\[
 \rho_d(x_1):=-dx_1,
\]
let
\[
 v=e^{-dx_1}u,
 \qquad u=e^{dx_1}v.
\]
Then
\begin{equation}\label{6-3}
 B_d:=e^{-dx_1}A_\beta e^{dx_1}
 =-(\partial_{x_1}+d)^2-\Delta_y+\beta(y)(\partial_{x_1}+d).
\end{equation}
Set $P_d(\xi):=P_\beta(d+i\xi)$ for $\xi\in\mathbb R$.
After the ordinary Fourier transform in $x_1$, we obtain
\begin{equation}\label{6-4}
 \widehat{B_dv}(\xi,\cdot)=P_d(\xi)\widehat v(\xi,\cdot).
\end{equation}
Thus the weighted Fourier transform is equivalently a Fourier--Laplace representation along the vertical line $\Re z=d$.

\paragraph{The $L^2$ endpoint estimate.}

We first prove the following $L^2$ estimate.

\begin{lemma}\label{lemma 6.1}
Assume $d$ is noncritical. Then there exists $C_d>0$ such that, for every $u\in\mathscr D_N$, one has
\begin{equation}\label{6-5}
 \norm{u}_{L^2_{\rho_d}(\Sigma)}
 \le C_d\norm{A_\beta u}_{L^2_{\rho_d}(\Sigma)}.
\end{equation}
By Lemma~\ref{lemma 5.5}, the estimate extends to $H^2_{\rho_d,N}(\Sigma)$.
\end{lemma}

\begin{proof}
Set
\[
 v=e^{-dx_1}u,
 \qquad
 g=e^{-dx_1}A_\beta u=B_dv.
\]
At zero order there are exact identities
\begin{equation}\label{6-6}
 \norm{v}_{L^2(\Sigma)}=\norm{u}_{L^2_{\rho_d}(\Sigma)},
 \qquad
 \norm{g}_{L^2(\Sigma)}=\norm{A_\beta u}_{L^2_{\rho_d}(\Sigma)}.
\end{equation}
Taking the Fourier transform in $x_1$ gives
\begin{equation}\label{6-7}
 P_d(\xi)\widehat v(\xi)=\widehat g(\xi).
\end{equation}
For each fixed $\xi$, write
\[
 P_d(\xi)=(-\Delta_y+1)+K_\xi.
\]
The map $K_\xi:H^2_N(\omega)\to L^2(\omega)$ factors as the compact
embedding $H^2_N(\omega)\Subset L^2(\omega)$ followed by multiplication
by a bounded function on $L^2(\omega)$. Hence $K_\xi$ is compact. Since $-\Delta_y+1:H^2_N(\omega)\to L^2(\omega)$ is an isomorphism, $P_d(\xi)$ is a compact perturbation of an isomorphism and hence Fredholm of index zero. Noncriticality gives $\operatorname{Ker} P_d(\xi)=\{0\}$. The Fredholm alternative therefore gives surjectivity, and hence
\[
 P_d(\xi):H^2_N(\omega)\longrightarrow L^2(\omega)
\]
is an isomorphism for every $\xi\in\mathbb R$.

We prove that the inverse is uniformly bounded on $L^2(\omega)$. Let
\[
 P_d(\xi)\varphi=h.
\]
With
\[
 A=\int_\omega|\nabla\varphi|^2,
 \qquad B=\int_\omega\beta|\varphi|^2,
 \qquad N=\int_\omega|\varphi|^2,
\]
taking the complex $L^2(\omega)$ inner product with $\varphi$ yields
\begin{equation}\label{6-8}
 A+(d+i\xi)B-(d+i\xi)^2N=\ip{h}{\varphi}_{L^2(\omega)}.
\end{equation}
For $\xi\ne0$, the imaginary part gives
\[
 B=2dN+\frac1\xi\Im\ip{h}{\varphi}.
\]
Substitution into the real part of \eqref{6-8} yields
\[
 A+(d^2+\xi^2)N
 =\Re\ip{h}{\varphi}-\frac d\xi\Im\ip{h}{\varphi}.
\]
Hence, for $|\xi|\ge1$, we obtain
\begin{equation}\label{6-9}
 \norm{\varphi}_{L^2(\omega)}
 \le \frac{C_d}{d^2+\xi^2}\norm{h}_{L^2(\omega)}.
\end{equation}
It remains to control $|\xi|\le1$. If no uniform constant existed, there would be $\xi_j\to\xi_*$ and $\varphi_j\in H^2_N(\omega)$ with
\[
 \norm{\varphi_j}_{L^2(\omega)}=1,
 \qquad
 \norm{P_d(\xi_j)\varphi_j}_{L^2(\omega)}\to0\quad\text{as }j\to+\infty.
\]
Uniformly for $|\xi|\le1$, the standard elliptic $H^2$ estimate under the homogeneous Neumann boundary condition gives
\[
 \norm{\varphi}_{H^2(\omega)}
 \le C\bigl(\norm{P_d(\xi)\varphi}_{L^2(\omega)}+\norm{\varphi}_{L^2(\omega)}\bigr).
\]
The constant is uniform because the zeroth-order coefficients of $P_d(\xi)$ remain uniformly bounded on the compact interval $|\xi|\le1$. Hence $\{\varphi_j\}$ is bounded in $H^2(\omega)$. By compactness, after a subsequence, $\varphi_j\to\varphi_*$ strongly in $L^2(\omega)$ and weakly in $H^2(\omega)$ as $j\to+\infty$. Passing to the limit gives
\[
 P_d(\xi_*)\varphi_*=0,
 \qquad
 \norm{\varphi_*}_{L^2(\omega)}=1,
\]
contradicting noncriticality. Therefore, we have
\begin{equation}\label{6-10}
 \sup_{\xi\in\mathbb{R}}\norm{P_d(\xi)^{-1}}_{\mathcal L(L^2(\omega))}<+\infty.
\end{equation}
Applying \eqref{6-10} to \eqref{6-7}, for a.e. $\xi$ we obtain
\[
 \|\widehat v(\xi,\cdot)\|_{L^2(\omega)}
 \le C_d\|\widehat g(\xi,\cdot)\|_{L^2(\omega)}.
\]
Squaring and integrating in $\xi$ yields
\[
 \int_\mathbb R\|\widehat v(\xi,\cdot)\|_{L^2(\omega)}^2\,d\xi
 \le C_d^2\int_\mathbb R\|\widehat g(\xi,\cdot)\|_{L^2(\omega)}^2\,d\xi.
\]
The Hilbert-valued Plancherel identity gives
\[
 \norm{v}_{L^2(\Sigma)}\le C_d\norm{g}_{L^2(\Sigma)}.
\]
The exact identities \eqref{6-6} give \eqref{6-5}.
\end{proof}

\begin{corollary}\label{corollary 6.1}
Under the assumptions of Lemma~\ref{lemma 6.1}, one has
\begin{equation}\label{6-11}
 \norm{u}_{H^2_{\rho_d}(\Sigma)}
 \le C_d\norm{A_\beta u}_{L^2_{\rho_d}(\Sigma)},
\end{equation}
for every $u\in H^2_{\rho_d,N}(\Sigma)$, where the weighted $H^2$ norm is understood in the derivative-weight sense \eqref{1-2}. Moreover, the operator
\[
 A_\beta:H^2_{\rho_d,N}(\Sigma)\longrightarrow L^2_{\rho_d}(\Sigma)
\]
is an isomorphism.
\end{corollary}

\begin{proof}
For $v=e^{-dx_1}u\in H^2_N(\Sigma)$, the global elliptic estimate \eqref{5-10} gives
\[
 \norm{v}_{H^2(\Sigma)}
 \le C\bigl(\norm{B_dv}_{L^2(\Sigma)}+\norm{v}_{L^2(\Sigma)}\bigr).
\]
The $L^2(\Sigma)$ estimate from Lemma~\ref{lemma 6.1} absorbs the last term, so we have
\[
 \norm{v}_{H^2(\Sigma)}\le C\norm{B_dv}_{L^2(\Sigma)}.
\]
By \eqref{1-3} for the linear weight $\rho_d=-dx_1$, this is equivalent to \eqref{6-11}.

For surjectivity, first take $g\in C_c^\infty(\Sigma)$ and define
\[
\widehat v(\xi):=P_d(\xi)^{-1}\widehat g(\xi)
\in H_N^2(\omega).
\]
The elliptic estimate on $\omega$ to $\widehat v(\xi)=P_d(\xi)^{-1}\widehat g(\xi)$  and \eqref{6-10} give
\[
\begin{aligned}
	\|\widehat v(\xi)\|_{H^2(\omega)}
	&\le C\bigl(\|\widehat g(\xi)\|_{L^2(\omega)}
	+(1+\xi^2)\|\widehat v(\xi)\|_{L^2(\omega)}\bigr)\\
	&\le C_d(1+\xi^2)\|\widehat g(\xi)\|_{L^2(\omega)}.
\end{aligned}
\]
Since $\widehat g$ is rapidly decreasing in $L^2(\omega)$, we have
\[
\int_{\mathbb R}(1+\xi^2)^2
\|\widehat v(\xi)\|_{H^2(\omega)}^2\,\mathrm d\xi<+\infty.
\]
Plancherel gives $v\in H^2(\Sigma)$.
Since $\partial_{\nu_y}\widehat v(\xi)=0$, continuity of the
normal trace and Fourier inversion give $\partial_\nu v=0$.
Thus $v\in H_N^2(\Sigma)$, and Fourier inversion of
$P_d(\xi)\widehat v(\xi)=\widehat g(\xi)$ yields $B_dv=g$.
The preceding $H^2$ estimate and density of the data then give
a solution for every $g\in L^2(\Sigma)$, and the estimate gives
uniqueness. Thus
\[
B_d:H_N^2(\Sigma)\longrightarrow L^2(\Sigma)
\]
is an isomorphism. Conjugating by $u=e^{dx_1}v$ gives the asserted weighted isomorphism for $A_\beta$.
\end{proof}

Corollary~\ref{corollary 6.1} gives the complete $L^2$ estimate \eqref{6-11} and the weighted isomorphism. We now extend the endpoint inverse to $L^p$, $1<p<+\infty$.

\begin{theorem}\label{theorem 6.1}
Let $1<p<+\infty$ and let $d$ be noncritical. Then
\begin{equation}\label{6-12}
 A_\beta:W^{2,p}_{\rho_d,N}(\Sigma)\longrightarrow L^p_{\rho_d}(\Sigma)
\end{equation}
is an isomorphism.
\end{theorem}

\begin{proof}
For $p=2$ the statement is exactly Corollary~\ref{corollary 6.1}, so assume $p\ne2$.  The conjugation and Fourier pencil are \eqref{6-3}--\eqref{6-4}. For each fixed $\xi$, the map
\[
 P_d(\xi):W^{2,p}_N(\omega)\longrightarrow L^p(\omega)
\]
is a compact perturbation of $-\Delta_y+1$, because $W^{2,p}(\omega)\Subset L^p(\omega)$ and the remaining terms are zeroth-order multipliers. Hence $P_d(\xi)$ is Fredholm of index zero. Noncriticality gives a trivial kernel, so the Fredholm alternative gives invertibility. Put
\[
 M_d(\xi):=P_d(\xi)^{-1}\in\mathcal L(L^p(\omega)).
\]  We use the operator-valued Mikhlin multiplier theorem of Weis \cite[Theorem~3.4]{Weis2001}: for UMD spaces, $\mathcal R$-boundedness of the multiplier family and its frequency-weighted first derivative implies a bounded Fourier multiplier on $L^p(\mathbb R;L^p(\omega))$. Since $L^p(\omega)$ is a UMD space for $1<p<+\infty$, it remains to prove that
\begin{equation}\label{6-13}
 \{M_d(\xi):\xi\in\mathbb R\},\qquad
 \{\xi M_d'(\xi):\xi\in\mathbb R\}
\end{equation}
are $\mathcal R$-bounded on the UMD space $L^p(\omega)$. For an $\mathcal R$-bounded family $\mathscr T\subset\mathcal L(L^p(\omega))$, we write $\mathcal R(\mathscr T)$ for its $\mathcal R$-bound.

We first treat bounded frequencies. The pencil
\[
 P_\beta(z):W^{2,p}_N(\omega)\longrightarrow L^p(\omega)
\]
is an entire analytic operator family. Fix $R>0$ and set
\[
 K_R:=\{d+i\xi:|\xi|\le R\}.
\]
Noncriticality implies that $P_\beta(z)^{-1}$ is analytic in a
neighborhood of $K_R$. By \cite[Proposition~2.6]{Weis2001}, its values
and those of its derivative on $K_R$ form $\mathcal R$-bounded families.
Together with
\[
 M_d'(\xi)=-M_d(\xi)P_d'(\xi)M_d(\xi),
\]
this implies that
\[
 \{M_d(\xi):|\xi|\le R\},\qquad
 \{\xi M_d'(\xi):|\xi|\le R\}
\]
are $\mathcal R$-bounded.

For large frequencies, write
\begin{equation}\label{6-14}
 P_d(\xi)=A_0+\xi^2+i\xi B,
 \qquad
 A_0:=-\Delta_y+d\beta-d^2,
 \qquad
 B:=\beta-2d,
\end{equation}
where $B$ denotes multiplication by the bounded function $\beta-2d$, and $A_0$ acts on $L^p(\omega)$ with domain $D(A_0)=W^{2,p}_N(\omega)$. Its principal part is the Neumann Laplacian and its lower-order perturbation is bounded. The parameter-ellipticity and Lopatinskii--Shapiro conditions for this smooth Neumann problem allow application of Denk, Hieber and Pr\"uss \cite[Theorem~8.2]{DenkHieberPruss2003}, giving a shift $\mu>0$ such that
\[
 A:=A_0+\mu
\]
is $\mathcal R$-sectorial. In particular, there exists $C_A>0$ such that
\[
 \mathcal R\bigl(\{\lambda(\lambda+A)^{-1}:\lambda>0\}\bigr)\le C_A.
\]
For $|\xi|$ large, put $\lambda=\xi^2-\mu>0$. Then $A_0+\xi^2=A+\lambda$, and if $\xi^2\ge2\mu$, we have
\[
 \xi^2(A_0+\xi^2)^{-1}
 =\frac{\xi^2}{\xi^2-\mu}
 (\xi^2-\mu)\bigl((\xi^2-\mu)+A\bigr)^{-1}.
\]
Since $1\le\xi^2/(\xi^2-\mu)\le2$, the scalar contraction property of $\mathcal R$-bounded families gives
\begin{equation}\label{6-15}
 \mathcal R\bigl(\{\xi^2R_0(\xi):|\xi|\ge R\}\bigr)\le2C_A,
 \qquad R_0(\xi):=(A_0+\xi^2)^{-1}.
\end{equation}
By \eqref{6-14}, we can factor
\[
 P_d(\xi)=(I+K_\xi)(A_0+\xi^2),
 \qquad
 K_\xi:=i\xi B R_0(\xi)
       =\frac{i}{\xi}B\,[\xi^2R_0(\xi)].
\]
The product and scalar contraction properties of $\mathcal R$-bounded families therefore yield
\[
 \kappa_R:=\mathcal R\bigl(\{K_\xi:|\xi|\ge R\}\bigr)
 \le \frac{C\|B\|_{\mathcal L(L^p(\omega))}}{R}.
\]
Choose $R$ so large that $\kappa_R<1/2$. Then, we have
\[
 \mathcal R\bigl(\{K_\xi^m:|\xi|\ge R\}\bigr)\le\kappa_R^m,
 \qquad m\ge0.
\]
Hence the Neumann series
\[
 (I+K_\xi)^{-1}=\sum_{m=0}^{+\infty}(-K_\xi)^m
\]
converges strongly, and Weis' summation lemma \cite[Lemma 2.4]{Weis2001} gives
\[
 \mathcal R\bigl(\{(I+K_\xi)^{-1}:|\xi|\ge R\}\bigr)
 \le\sum_{m=0}^{+\infty}\kappa_R^m
 =\frac1{1-\kappa_R}\le2.
\]
Since
\[
 M_d(\xi)=R_0(\xi)(I+K_\xi)^{-1},
\]
we obtain
\begin{equation}\label{6-16}
 \{\xi^2M_d(\xi):|\xi|\ge R\}
 \quad\text{is $\mathcal R$-bounded}.
\end{equation}
Together with \eqref{6-16}, the scalar contraction property shows that the three families
\[
 \{M_d(\xi):|\xi|\ge R\},\qquad
 \{\xi M_d(\xi):|\xi|\ge R\},\qquad
 \{\xi^2 M_d(\xi):|\xi|\ge R\}
\]
are $\mathcal R$-bounded. The singleton $\{B\}$ is also $\mathcal R$-bounded. Since
\[
 P_d'(\xi)=2\xi+iB,
 \qquad
 \xi M_d'(\xi)
 =-2\xi^2M_d(\xi)^2-i\xi M_d(\xi)B M_d(\xi),
\]
the product property gives
\[
 \{\xi M_d'(\xi):|\xi|\ge R\}
\]
is $\mathcal R$-bounded.  Combining the bounded-frequency and large-frequency estimates proves the two $\mathcal R$-boundedness statements in \eqref{6-13}.

Consequently, Weis \cite[Theorem~3.4]{Weis2001} implies that
\[
 Tg:=\mathcal F_{x_1}^{-1}\!\left[M_d(\xi)\widehat g(\xi)\right]
\]
defines a bounded operator
\[
 T:L^p(\Sigma)\longrightarrow L^p(\Sigma),
 \qquad \|Tg\|_{L^p(\Sigma)}\le C\|g\|_{L^p(\Sigma)}.
\]
For $g\in C_c^\infty(\Sigma)$, put $v=Tg$.
By \eqref{6-16} and the bounded-frequency estimates,
\[
\|M_d(\xi)\|_{\mathcal L(L^p(\omega))}
\le \frac{C}{1+\xi^2}.
\]
For $h\in L^p(\omega)$, applying the elliptic estimate on
$\omega$ to $\varphi=M_d(\xi)h$ gives
\[
\|\varphi\|_{W^{2,p}(\omega)}
\le C\bigl(\|h\|_{L^p(\omega)}
+(1+\xi^2)\|\varphi\|_{L^p(\omega)}\bigr)
\le C\|h\|_{L^p(\omega)},
\]
which together with $M_d'=-M_dP_d'M_d$ and $P_d'=2\xi+iB$ yields
\[
\|M_d(\xi)\|_{\mathcal L(L^p(\omega),W_N^{2,p}(\omega))}
+(1+|\xi|)
\|M_d'(\xi)\|_{\mathcal L(L^p(\omega),W_N^{2,p}(\omega))}
\le C.
\]
For $|x_1|\ge1$ and $j=0,1,2$, since $\widehat g$ and its first derivative are rapidly
decreasing in the $L^p(\omega)$ norm, Fourier inversion
in $W_N^{2,p}(\omega)$ and integration by parts in $\xi$ give

\[
\begin{aligned}
	\partial_{x_1}^jv(x_1,\cdot)
	&=\frac{1}{2\pi}\int_{\mathbb R}
	e^{ix_1\xi}(i\xi)^jM_d(\xi)\widehat g(\xi)\,\mathrm d\xi\\
	&=\frac{1}{2\pi i x_1}\int_{\mathbb R}
	\partial_\xi(e^{ix_1\xi})
	(i\xi)^jM_d(\xi)\widehat g(\xi)\,\mathrm d\xi\\
	&=-\frac{1}{2\pi i x_1}\int_{\mathbb R}
	e^{ix_1\xi}\,
	\partial_\xi\bigl((i\xi)^jM_d(\xi)\widehat g(\xi)\bigr)
	\,\mathrm d\xi.
\end{aligned}
\]
For $|x_1|\le1$, the inverse Fourier formula gives a
uniform bound. Combining these estimates yields
\[
\|\partial_{x_1}^jv(x_1,\cdot)\|_{W^{2,p}(\omega)}
\le \frac{C_g}{1+|x_1|},
\qquad x_1\in\mathbb R,\quad j=0,1,2.
\]
Since $p>1$, these bounds imply
$v\in W_N^{2,p}(\Sigma)$.
Fourier inversion of
$P_d(\xi)M_d(\xi)\widehat g(\xi)=\widehat g(\xi)$
gives $B_dv=g$.
By \eqref{5-10} and the $L^p$ bound for $T$, we have
\[
\|v\|_{W^{2,p}(\Sigma)}
\le C\|g\|_{L^p(\Sigma)}.
\]
Density then shows that
$T:L^p(\Sigma)\to W_N^{2,p}(\Sigma)$
is a bounded right inverse of $B_d$. Conversely, Fourier inversion gives $TB_dv=v$ on the smooth Neumann core, and Lemma~\ref{lemma 5.5} together with boundedness extends this identity to all $v\in W^{2,p}_N(\Sigma)$. Hence
\[
 B_d:W^{2,p}_N(\Sigma)\longrightarrow L^p(\Sigma)
\]
is an isomorphism.  Conjugating back and using \eqref{1-3} proves \eqref{6-12}.
\end{proof}

We next construct a Fredholm regularizer by gluing the two endpoint inverses to an interior inverse.

Fix $\tau_0\in\mathcal S$ and use the corresponding normalized front
$u_{\tau_0}$ and the linearization \eqref{5-17}--\eqref{5-18}. Its axial
coefficient is $b=f(u_{\tau_0})+\alpha_{\tau_0}+c_*$, with
$b_{x_1}=f'(u_{\tau_0})w$ and $w=(u_{\tau_0})_{x_1}$ as in \eqref{5-19}.
The end operators are
\begin{equation}\label{6-17}
 L_-=-\partial_{x_1}^2-\Delta_y+ b_-(y)\partial_{x_1},
 \qquad
 L_+=-\partial_{x_1}^2-\Delta_y+ b_+(y)\partial_{x_1},
\end{equation}
where
\[
  b_-(y)=f(0)+\alpha_{\tau_0}(y)+c_*,
 \qquad
  b_+(y)=f(1)+\alpha_{\tau_0}(y)+c_*.
\]
The endpoint expansions \eqref{3-4}--\eqref{3-5}, applied to $u_{\tau_0}$, together with the decay of $w$ established in the proof of Proposition~\ref{proposition 5.2}, imply that there exist $\kappa_\pm>0$ such that
\begin{equation}\label{6-18}
 |b- b_-|+|b_{x_1}|\le Ce^{\kappa_-x_1}\quad(x_1\le-1),
\end{equation}
\begin{equation}\label{6-19}
 |b- b_+|+|b_{x_1}|\le Ce^{-\kappa_+x_1}\quad(x_1\ge1).
\end{equation}

At the left end, the global linear weight is $\rho_-(x_1)=-\eta_-x_1$, corresponding to $d=\eta_-$. At the right end, $\rho_+(x_1)=\eta_+x_1=-(-\eta_+)x_1$, so $d=-\eta_+$. Notice that the reflected right-end coefficient from \eqref{5-1} satisfies $\widehat b_{\tau_0,+}=- b_+$. Hence Proposition~\ref{proposition 5.1} and Lemma~\ref{lemma 5.4} and \eqref{5-11} imply that both vertical weight lines are noncritical. Hence Theorem~\ref{theorem 6.1} gives bounded full-cylinder inverses
\begin{align}
 G_-:=L_-^{-1}&:L^p_{\rho_-}(\Sigma)\longrightarrow W^{2,p}_{\rho_-,N}(\Sigma),\label{6-20}\\
 G_+:=L_+^{-1}&:L^p_{\rho_+}(\Sigma)\longrightarrow W^{2,p}_{\rho_+,N}(\Sigma).\label{6-21}
\end{align}
These are the full-cylinder inverses with the corresponding one-sided linear weights.

\paragraph{Interior compact regularizer on a periodic cylinder.}

Fix $R>4$ and choose $\ell_R>2R+10$, for example $\ell_R=4R+20$. Set
\[
 S_R^1:=\mathbb R/\ell_R\mathbb Z,
 \qquad M_R:=S_R^1\times\omega.
\]
Choose $\zeta_R\in C_c^\infty((-\ell_R/2,\ell_R/2))$ such that
\[
\begin{aligned}
 &\zeta_R=1\quad\text{for }|x_1|\le R+4,\\
 &0<\zeta_R<1\quad\text{for }R+4<|x_1|<R+5,\\
 &\zeta_R=0\quad\text{for }|x_1|\ge R+5.
\end{aligned}
\]
Define
\[
 \widetilde b_R(x_1,y):=\zeta_R(x_1)b(x_1,y).
\]
Since $\widetilde b_R$ vanishes near the ends of the fundamental interval, it descends to a bounded continuous coefficient on $M_R$. Define
\[
 L_Rv:=-\Delta v+\partial_{x_1}(\widetilde b_Rv),
 \qquad \partial_\nu v=0\quad\text{on }S_R^1\times\partial\omega.
\]
Then $L_R=L$ on $[-R-4,R+4]\times\omega$.

For $\Lambda_R>0$ sufficiently large, standard elliptic $L^p$ theory under the Neumann condition on $M_R$ gives an isomorphism
\[
 L_R+\Lambda_R:W^{2,p}_N(M_R)\longrightarrow L^p(M_R).
\]
Set
\[
 P_R:=(L_R+\Lambda_R)^{-1}:L^p(M_R)\longrightarrow W^{2,p}_N(M_R).
\]
Then, we have
\begin{equation}\label{6-22}
 L_RP_R=I-\Lambda_RP_R,
 \qquad
 P_RL_R=I-\Lambda_RP_R.
\end{equation}
Since $W^{2,p}_N(M_R)\Subset L^p(M_R)$ and $P_R:L^p(M_R)\to W^{2,p}_N(M_R)$ is bounded, the factorization
\[
 W^{2,p}_N(M_R)\ \Subset\ L^p(M_R)
 \xrightarrow{\ P_R\ } W^{2,p}_N(M_R)
\]
shows that the restriction of $P_R$ to $W^{2,p}_N(M_R)$ is compact. Likewise, $P_R$, regarded as an operator on $L^p(M_R)$, is compact.

We now choose the cutoffs used in the gluing. Let $\chi_-,\chi_+,\chi_0$ depend only on $x_1$ and satisfy
\[
 \chi_-+\chi_0+\chi_+=1,
\]
\[
 \chi_-=1\ \text{for }x_1\le-R-2,
 \quad 0<\chi_-<1\ \text{for }-R-2<x_1<-R-1,
 \quad \chi_-=0\ \text{for }x_1\ge-R-1,
\]
\[
 \chi_+=0\ \text{for }x_1\le R+1,
 \quad 0<\chi_+<1\ \text{for }R+1<x_1<R+2,
 \quad \chi_+=1\ \text{for }x_1\ge R+2,
\]
so that $\operatorname{supp}_{x_1}\chi_0=[-R-2,R+2]\Subset(-R-3,R+3)$. Choose smooth cutoffs $\widetilde\chi_j$ satisfying
\[
\widetilde\chi_j=1
\quad\text{on a neighborhood of }
\operatorname{supp}_{x_1}\chi_j,
\qquad j\in\{-,0,+\}.
\]
For definiteness, we choose them so that
\[
 \operatorname{supp}_{x_1}\widetilde\chi_0\Subset(-R-3,R+3),
 \quad
 \operatorname{supp}_{x_1}\widetilde\chi_+'\Subset(R,R+1),
 \quad
 \operatorname{supp}_{x_1}\widetilde\chi_-'\Subset(-R-1,-R).
\]
Since $R$ determines only the locations of the fixed transition
profiles, we suppress it in the cutoff notation. The first and second
derivatives of the cutoffs are thus bounded uniformly in $R$.

To describe the transfer between $\Sigma$ and $M_R$ explicitly, set
\[
 C_R:=(-R-3,R+3)\times\omega,
 \qquad
 F_R:=(-\ell_R/2,\ell_R/2)\times\omega,
\]
and let
\[
 \pi_R:F_R\longrightarrow M_R,
 \qquad
 \pi_R(x_1,y)=([x_1]_{\ell_R},y)
\]
For $g\in L^p(C_R)$, define its zero extension $J_Rg\in L^p(M_R)$ by
\[
 (J_Rg)(\pi_R(x_1,y))=
 \begin{cases}
 g(x_1,y),&(x_1,y)\in C_R,\\
 0,&(x_1,y)\in F_R\setminus\overline{C_R}.
 \end{cases}
\]
For $v\in L^p(M_R)$, define the pullback
\[
 E_Rv:=v\circ\pi_R\in L^p(F_R).
\]
The pullback $E_R$ also maps $W^{2,p}_N(M_R)$ into $W^{2,p}(F_R)$
and preserves the lateral Neumann condition. For $\phi\in X^p_\rho$,
$\chi_0\phi$ vanishes near the axial end faces of $C_R$, so its zero
extension $J_R(\chi_0\phi)$ belongs to $W^{2,p}_N(M_R)$, and
\[
 J_RL(\chi_0\phi)=L_RJ_R(\chi_0\phi).
\]
At the $L^p$ level, restriction and zero extension give
\[
 \widetilde\chi_0E_RJ_R(\chi_0g)=\chi_0g.
\]
Since $\widetilde\chi_0$ is supported inside $F_R$,
$\widetilde\chi_0E_Rv$ extends by zero to an element of $X^p_\rho$
whenever $v\in W^{2,p}_N(M_R)$.

\paragraph{Gluing the three pieces.}
We use the commutator notation
\[
 [A,\chi]:=A\circ M_\chi-M_\chi\circ A,
\]
where $M_\chi$ denotes multiplication by $\chi$. Define
\begin{equation}\label{6-23}
 T_R
 :=\widetilde\chi_-G_-\chi_-
 +\widetilde\chi_0E_RP_RJ_R\chi_0
 +\widetilde\chi_+G_+\chi_+.
\end{equation}
Because the two-sided weight $\rho$ agrees with the corresponding linear weight on each far end, $T_R:Y^p_\rho\to X^p_\rho$ is bounded.

\paragraph{Composition estimates and compactness.}

Consider the right-end term
\[
 T_{+,R}:=\widetilde\chi_+G_+\chi_+.
\]
Using $L=L_++(L-L_+)$ on the right end and the commutator identity $L\widetilde\chi_+=\widetilde\chi_+L+[L,\widetilde\chi_+]$, we obtain
\begin{align}
 LT_{+,R}
 & =\widetilde\chi_+L_+G_+\chi_+
   +\widetilde\chi_+(L-L_+)G_+\chi_+
   +[L,\widetilde\chi_+]G_+\chi_+\notag\\
 & =\chi_+ +S_{+,R}+K_{+,R}.\label{6-24}
\end{align}
where
\[
 S_{+,R}:=\widetilde\chi_+(L-L_+)G_+\chi_+,
 \qquad
 K_{+,R}:=[L,\widetilde\chi_+]G_+\chi_+.
\]
Since
\[
 L-L_+=(b- b_+)\partial_{x_1}+b_{x_1}
\]
and $G_+:L^p_{\rho_+}(\Sigma)\to W^{2,p}_{\rho_+,N}(\Sigma)$ is bounded, the derivative-weight definition of the weighted norm gives
\begin{equation}\label{6-25}
 \|S_{+,R}\|_{\mathcal L(Y^p_\rho)}
 \le C\left(
 \|b- b_+\|_{L^\infty((R,+\infty)\times\omega)}
 +\|b_{x_1}\|_{L^\infty((R,+\infty)\times\omega)}
 \right)\longrightarrow0\quad(R\to+\infty).
\end{equation}
From the divergence form \eqref{5-18} of $L$, the commutator has the explicit form
\begin{equation}\label{6-26}
 [L,\widetilde\chi_+]z
 =-2\widetilde\chi_+'z_{x_1}
 +\bigl(-\widetilde\chi_+''+b\widetilde\chi_+'\bigr)z.
\end{equation}
By the choice of $\widetilde\chi_+$, the coefficients in \eqref{6-26} are supported in the bounded transition slab
\[
 \Omega_{+,R}:=(R,R+1)\times\omega.
\]
If $\{f_j\}$ is bounded in $Y^p_\rho$, then $z_j=G_+\chi_+f_j$ is bounded in $W^{2,p}(\Omega_{+,R})$ because the weighted and unweighted norms are equivalent on this fixed slab. The compact embedding $W^{2,p}(\Omega_{+,R})\Subset W^{1,p}(\Omega_{+,R})$, together with the boundedness of $[L,\widetilde\chi_+]:W^{1,p}(\Omega_{+,R})\to L^p(\Omega_{+,R})$ from \eqref{6-26}, shows that $[L,\widetilde\chi_+]z_j$ is precompact in $L^p(\Omega_{+,R})$.  Therefore $K_{+,R}:Y^p_\rho\to Y^p_\rho$ is compact. The left-end term is treated in the same way on $(-R-1,-R)\times\omega$.

For the middle term, because $L=L_R$ on the support of the cutoffs and $\widetilde\chi_0=1$ near $\operatorname{supp}\chi_0$, we have
\begin{align*}
 L\widetilde\chi_0E_RP_RJ_R\chi_0
 &=\widetilde\chi_0E_RL_RP_RJ_R\chi_0
   +[L,\widetilde\chi_0]E_RP_RJ_R\chi_0\\
 &=\widetilde\chi_0E_R(I-\Lambda_RP_R)J_R\chi_0
   +[L,\widetilde\chi_0]E_RP_RJ_R\chi_0\\
 &=\widetilde\chi_0E_RJ_R\chi_0
   -\Lambda_R\widetilde\chi_0E_RP_RJ_R\chi_0
   +[L,\widetilde\chi_0]E_RP_RJ_R\chi_0\\
 &=\chi_0-\Lambda_R\widetilde\chi_0E_RP_RJ_R\chi_0
   +[L,\widetilde\chi_0]E_RP_RJ_R\chi_0.
\end{align*}
Both remainder terms
\[
 -\Lambda_R\widetilde\chi_0E_RP_RJ_R\chi_0,
 \qquad
 [L,\widetilde\chi_0]E_RP_RJ_R\chi_0
\]
are compact $Y^p_\rho\to Y^p_\rho$: the first uses the compactness of $P_R$ just established, and the second follows from the same compact-transition-slab argument as above. Therefore, with
\[
 S_R:=S_{-,R}+S_{+,R},
\]
and with $K_R$ denoting the sum of the two end commutator remainders and the two displayed middle remainders, we obtain
\begin{equation}\label{6-27}
 LT_R=I+S_R+K_R,
 \qquad \|S_R\|_{\mathcal L(Y^p_\rho)}\longrightarrow0\quad(R\to+\infty),
 \qquad K_R\in\mathcal K(Y^p_\rho).
\end{equation}

\paragraph{The left composition.}

For the left composition, the exact identity on the right end is
\[
 \chi_+L=L_+\chi_++(L-L_+)\chi_++[\chi_+,L].
\]
Therefore, we have
\begin{align}
 \widetilde\chi_+G_+\chi_+L
  ={}&\widetilde\chi_+G_+L_+\chi_+
   +\widetilde\chi_+G_+(L-L_+)\chi_+\notag\\
  &+\widetilde\chi_+G_+[\chi_+,L]\notag\\
  ={}&\chi_+ +\widetilde S_{+,R}+\widetilde K_{+,R},
  \label{6-28}
\end{align}
where
\[
 \widetilde S_{+,R}:=\widetilde\chi_+G_+(L-L_+)\chi_+,
 \qquad
 \widetilde K_{+,R}:=\widetilde\chi_+G_+[\chi_+,L].
\]
The coefficient-convergence estimate gives $\|\widetilde S_{+,R}\|_{\mathcal L(X^p_\rho)}\to0$ as $R\to+\infty$. Since $\operatorname{supp}_{x_1}\chi_+'\subseteq[R+1,R+2]\Subset(R,R+3)$, restriction to
\[
 \Omega^{(2)}_{+,R}:=(R,R+3)\times\omega
\]
is bounded from $X^p_\rho$ to $W^{2,p}(\Omega^{(2)}_{+,R})$, and the compact embedding $W^{2,p}\Subset W^{1,p}$ together with the first-order form of $[\chi_+,L]$ shows that
\[
 [\chi_+,L]:X^p_\rho\longrightarrow L^p(\Omega^{(2)}_{+,R})
\]
is compact. Composing with
\[
 G_+:L^p_{\rho_+}(\Sigma)\longrightarrow W^{2,p}_{\rho_+,N}(\Sigma)
\]
and $\widetilde\chi_+$ proves that $\widetilde K_{+,R}:X^p_\rho\to X^p_\rho$ is compact. The left-end term follows by the same argument, using $\operatorname{supp}_{x_1}\chi_-'\subseteq[-R-2,-R-1]\Subset(-R-3,-R)$. For the middle term, $P_RL_R=I-\Lambda_RP_R$ gives the two compact remainders
\[
 -\Lambda_R\widetilde\chi_0E_RP_RJ_R\chi_0,
 \qquad
-\widetilde\chi_0E_RP_RJ_R[L,\chi_0],
\]
and both are compact by the compactness of $P_R$ and the bounded-slab argument above. Hence, with
\[
 \widetilde S_R:=\widetilde S_{-,R}+\widetilde S_{+,R},
\]
and $\widetilde K_R$ equal to the sum of the displayed compact remainders and the end commutator remainders, we have
\begin{equation}\label{6-29}
 T_RL=I+\widetilde S_R+\widetilde K_R,
 \qquad \|\widetilde S_R\|_{\mathcal L(X^p_\rho)}\longrightarrow0\quad(R\to+\infty),
 \qquad \widetilde K_R\in\mathcal K(X^p_\rho).
\end{equation}

Choose $R$ sufficiently large that
\[
 \|S_R\|_{\mathcal L(Y^p_\rho)}<\frac12,
 \qquad
 \|\widetilde S_R\|_{\mathcal L(X^p_\rho)}<\frac12.
\]
Then $I+S_R$ and $I+\widetilde S_R$ are invertible by the Neumann series.  Define
\[
 T^{(r)}:=T_R(I+S_R)^{-1},
 \qquad
 T^{(\ell)}:=(I+\widetilde S_R)^{-1}T_R.
\]
Using \eqref{6-27}--\eqref{6-29} directly gives
\[
 LT^{(r)}
 =(I_Y+S_R+K_R)(I_Y+S_R)^{-1}
 =I_Y+K_R(I_Y+S_R)^{-1},
\]
while
\[
 T^{(\ell)}L
 =(I_X+\widetilde S_R)^{-1}(I_X+\widetilde S_R+\widetilde K_R)
 =I_X+(I_X+\widetilde S_R)^{-1}\widetilde K_R.
\]
Here $I_X$ and $I_Y$ denote the identity operators on $X^p_\rho$ and $Y^p_\rho$, respectively.  Since a compact operator composed with a bounded operator is compact, both remainders are compact.

The following regularizer criterion is an immediate consequence of the compact-perturbation Fredholm theorems of Gohberg, Goldberg and Kaashoek \cite[Chapter~XV, Theorems~4.1--4.2]{GohbergGoldbergKaashoek}.

\begin{proposition}\label{proposition 6.1}
Let $X$ and $Y$ be Banach spaces and let $A\in\mathcal L(X,Y)$. Suppose that there exist $B_r,B_\ell\in\mathcal L(Y,X)$ such that
\[
 AB_r-I_Y\in\mathcal K(Y),\qquad B_\ell A-I_X\in\mathcal K(X).
\]
Then $A$ is Fredholm.
\end{proposition}

\begin{proof}
Write
\[
 AB_r=I_Y+K_r,\qquad B_\ell A=I_X+K_\ell,
\]
with $K_r\in\mathcal K(Y)$ and $K_\ell\in\mathcal K(X)$. Since the identity plus a compact operator is Fredholm of index zero, both $AB_r$ and $B_\ell A$ are Fredholm. Consequently, one has
\[
 \operatorname{Ker} A\subset\operatorname{Ker}(B_\ell A),
\]
and hence $\dim\operatorname{Ker} A<+\infty$. Moreover, one has
\[
 \operatorname{Ran}(AB_r)\subset\operatorname{Ran} A.
\]
Therefore
\[
 \operatorname{codim}\operatorname{Ran} A
 \le \operatorname{codim}\operatorname{Ran}(AB_r)<+\infty.
\]
Since $\operatorname{Ran}(AB_r)$ is a closed finite-codimensional subspace of $Y$, the quotient $Y/\operatorname{Ran}(AB_r)$ is finite-dimensional. The subspace $\operatorname{Ran} A/\operatorname{Ran}(AB_r)$ is therefore closed, and so is its inverse image under the quotient map. Thus $\operatorname{Ran} A$ is closed, and $A$ is Fredholm.

\end{proof}

\begin{theorem}\label{theorem 6.2}
For every fixed $\tau_0\in\mathcal S$ and every $1<p<+\infty$, the operator
\[
 L:X^p_\rho\longrightarrow Y^p_\rho
\]
is Fredholm.
\end{theorem}

\begin{proof}
Choose $R$ sufficiently large that $\|S_R\|_{\mathcal L(Y^p_\rho)}<1/2$ and $\|\widetilde S_R\|_{\mathcal L(X^p_\rho)}<1/2$.  The two regularizers constructed above satisfy
\[
 LT^{(r)}-I_Y\in\mathcal K(Y^p_\rho),
 \qquad
 T^{(\ell)}L-I_X\in\mathcal K(X^p_\rho).
\]
The conclusion follows directly from Proposition~\ref{proposition 6.1}.
\end{proof}

\section{Proof of Openness}\label{sec:linear-invertibility}

We first determine the one-ended asymptotics of the linearized solutions and identify the translation kernel.

In the kernel analysis up to Theorem~\ref{theorem 7.1},
$\operatorname{Ker} L$ denotes the nullspace of the weighted realization
\[
 L:X^p_\rho\longrightarrow Y^p_\rho,
 \qquad p>n.
\]
Thus a nullvector has the weak exponential decay encoded by the weight.
To identify its leading modes, we use
\cite[Theorem~2.1]{BerestyckiNirenberg1990Qualitative}.
For solutions of either sign, this result gives finite sums of
exponential modes, with exponentially smaller remainders for both the
solution and its derivatives; it is based on
\cite[Section~17, Theorem~5.6]{AgmonNirenberg1963}.
The inhomogeneous decomposition is Lemma~\ref{lemma 3.4}.
Here $O_{C^1}(e^{a x_1})$ denotes a remainder $r$ satisfying
$|r|+|\nabla r|\le Ce^{a x_1}$ uniformly in $y\in\overline\omega$,
where $\nabla$ is the full gradient in $(x_1,y)$.

\begin{lemma}\label{lemma 7.1}
Let $\phi\in X^p_\rho$ satisfy $L\phi=0$. Then there exist $a_\pm\in\mathbb R$ and $\varepsilon_\pm>0$ such that the following expansions hold:
\begin{equation}\label{7-1}
 \phi(x_1,y)=a_-e^{\lambda_-x_1}\varphi_-(y)
 +O_{C^1}\!\left(e^{(\lambda_-+\varepsilon_-)x_1}\right),
 \qquad x_1\to-\infty,
\end{equation}
\begin{equation}\label{7-2}
 \phi(x_1,y)=a_+e^{-\lambda_+x_1}\varphi_+(y)
 +O_{C^1}\!\left(e^{-(\lambda_++\varepsilon_+)x_1}\right),
 \qquad x_1\to+\infty.
\end{equation}
Here $\lambda_\pm=\lambda_\pm(\tau_0)$, and $\varphi_-$ and $\varphi_+$ are the normalized positive principal eigenfunctions of \eqref{5-3} at $(\tau_0,\lambda_-)$ with $s=-$ and at $(\tau_0,\lambda_+)$ with $s=+$, respectively.
\end{lemma}

\begin{proof}
We give the left-end proof.  The right end follows after the reflection $x_1^*=-x_1$ (so that $x_1^*\to-\infty$ as $x_1\to+\infty$) and the reflected coefficient $\widehat b_{\tau_0,+}$ from \eqref{5-1}.

\paragraph{Step 1: reduction to the limiting half-cylinder equation.}
On $\Sigma_-:=(-\infty,-1)\times\omega$, the equation becomes
\begin{equation}\label{7-3}
 L_-\phi=F_-,
 \qquad
 F_-=-(b- b_-)\phi_{x_1}-b_{x_1}\phi.
\end{equation}
Because $\phi\in X^p_\rho$ and $p>n$, the weighted equivalence \eqref{1-3} and the uniform translated-slab Sobolev embedding give
\begin{equation}\label{7-4}
 |\phi(x_1,y)|+|\nabla\phi(x_1,y)|\le Ce^{\eta_-x_1},
 \qquad x_1\ll-1.
\end{equation}
On a translated unit slab centered at $k<0$, $\|\phi\|_{W^{2,p}}\le Ce^{\eta_-k}\|\phi\|_{X^p_\rho}$, and $W^{2,p}\hookrightarrow C^1$ for $p>n$.  The coefficient convergence estimate \eqref{6-18} gives
\begin{equation}\label{7-5}
 |F_-(x_1,y)|\le Ce^{(\eta_-+\kappa_-)x_1}.
\end{equation}

\paragraph{Step 2: bootstrap to the principal rate.}
Assume that, for some $0<\gamma<\lambda_-$,
\[
 |\phi|+|\nabla\phi|\le Ce^{\gamma x_1}
 \qquad (x_1\ll-1).
\]
Then \eqref{7-3} and \eqref{6-18} give
\[
 |F_-|\le Ce^{(\gamma+\kappa_-)x_1}.
\]
By Lemma~\ref{lemma 3.4}, with the loss chosen as $\delta=\kappa_-/2$, one can write
\begin{equation}\label{7-6}
 \phi=\phi^0+\phi^*,
 \qquad L_-\phi^0=0,
 \qquad
 |\phi^*|+|\nabla\phi^*|
 \le C e^{(\gamma+\kappa_-/2)x_1}.
\end{equation}
By \eqref{7-6} and the assumed bound for $\phi$, we have
\[
 |\phi^0|+|\nabla\phi^0|\le Ce^{\gamma x_1},
 \qquad x_1\ll-1.
\]
Since $L_-\phi^0=0$, the translated-slab estimate \eqref{5-9} yields
\[
 \|\phi^0\|_{W^{2,p}(Q'_k)}\le Ce^{\gamma k},
 \qquad k\ll-1.
\]
Set $t=-x_1$ and translate the starting section into the interior of
the half-cylinder. For every $0<\gamma'<\gamma$, the bound above gives
\[
 e^{\gamma't}\|\phi^0(-t,\cdot)\|_{L^p(\omega)}
       \in L^p(2,+\infty).
\]
This is the growth condition defining
$\widetilde{\mathcal L}(\gamma',p,p)$ in
\cite[p.~122]{BerestyckiNirenberg1990Qualitative}.
Theorem~2.1 in \cite{BerestyckiNirenberg1990Qualitative}  therefore applies. Its estimate (2.7), for $j=0,1$,
and the embedding in (2.7)$'$ control the remainder and its full gradient.

We next examine the characteristic problem for $L_-$, recalling \eqref{6-2}:
\[
 P_{ b_-}(z)\varphi
 =-\Delta_y\varphi+z b_-(y)\varphi-z^2\varphi=0,
 \qquad \partial_\nu\varphi=0\quad\text{on }\partial\omega.
\]
At $z=0$ it reduces to
\[
 -\Delta_y\varphi=0\quad\text{in }\omega,
 \qquad \partial_\nu\varphi=0\quad\text{on }\partial\omega,
\]
so the principal eigenvalue of the transverse operator at $z=0$ is
$\mu_1=0$. Moreover, Lemma~\ref{lemma 5.4} excludes nonreal characteristic values, while Lemmas~\ref{lemma 5.2}--\ref{lemma 5.3}, together with the variational characterization \eqref{5-4}, exclude characteristic exponents in $(0,\lambda_-)$. The
positive decay of $\phi^0$ excludes all nonpositive exponents from its
asymptotic expansion.

Since $\mu_1=0$, Remark~\ref{remark 2.3} implies that
the exponential mode associated with $\lambda_-$
contains no polynomial factor in $x_1$.

By the discreteness of characteristic exponents, choose
$0<\varepsilon_-<\kappa_-/2$ sufficiently small that no exponent other
than $\lambda_-$ lies in $[\lambda_-,\lambda_-+2\varepsilon_-]$.
The asymptotic expansion in
\cite[Theorem~2.1]{BerestyckiNirenberg1990Qualitative} therefore gives
\begin{equation}\label{7-7}
 \phi^0(x_1,y)
 =a_-^0e^{\lambda_-x_1}\varphi_-(y)
 +O_{C^1}\!\left(e^{(\lambda_-+\varepsilon_-)x_1}\right),
 \qquad x_1\to-\infty,
\end{equation}
where $a_-^0\in\mathbb R$ depends on the homogeneous component in
\eqref{7-6}. In particular,
\[
 |\phi^0|+|\nabla\phi^0|\le Ce^{\lambda_-x_1}.
\]
Combining this with \eqref{7-6} gives
\begin{equation}\label{7-8}
 |\phi|+|\nabla\phi|
 \le C e^{\gamma_1x_1},
 \qquad
 \gamma_1:=\min\left\{\lambda_-,\gamma+\frac{\kappa_-}{2}\right\}.
\end{equation}
Starting from $\gamma=\eta_-$ in \eqref{7-4} and iterating \eqref{7-8} finitely many times yields
\begin{equation}\label{7-9}
 |\phi|+|\nabla\phi|\le Ce^{\lambda_-x_1},
 \qquad x_1\ll-1.
\end{equation}

\paragraph{Step 3: extraction of the leading mode.}
By \eqref{7-3}, \eqref{6-18}, and \eqref{7-9}, we have
\[
 |F_-|\le Ce^{(\lambda_-+\kappa_-)x_1}.
\]
Applying Lemma~\ref{lemma 3.4} once more with loss
$\kappa_-/2$ gives
\[
 \phi=\phi^0+\phi^*,
 \qquad L_-\phi^0=0,
 \qquad
 \phi^*=O_{C^1}\!\left(e^{(\lambda_-+\kappa_-/2)x_1}\right).
\]
Since $\phi^0=O_{C^1}(e^{\lambda_-x_1})$, the argument leading to
\eqref{7-7} applies to this new homogeneous component as well, with a
possibly different leading coefficient, which we denote by $a_-$. Thus, we have
\[
 \phi^0(x_1,y)=a_-e^{\lambda_-x_1}\varphi_-(y)
 +O_{C^1}\!\left(e^{(\lambda_-+\varepsilon_-)x_1}\right),\qquad x_1\to-\infty.
\]
Combining the homogeneous and particular parts proves \eqref{7-1}.
The reflected right-end argument yields \eqref{7-2}.
\end{proof}

The $C^1$ front asymptotics in Theorems~\ref{theorem 3.1}--\ref{theorem 3.2} and Remark~\ref{remark 3.3} give
\begin{equation}\label{7-10}
 w=B_-e^{\lambda_-x_1}\varphi_-(y)
 +O\!\left(e^{(\lambda_-+\varepsilon_-)x_1}\right),
 \qquad x_1\to-\infty,
\end{equation}
\begin{equation}\label{7-11}
 w=B_+e^{-\lambda_+x_1}\varphi_+(y)
 +O\!\left(e^{-(\lambda_++\varepsilon_+)x_1}\right),
 \qquad x_1\to+\infty,
\end{equation}
with $B_-=\lambda_-A_->0$ and $B_+=\lambda_+A_+>0$. Here
$\varphi_\pm$ are the same $L^2(\omega)$-normalized eigenfunctions as in
Lemma~\ref{lemma 7.1}. The corresponding first-derivative bounds for $w$ follow from the translated-slab bootstrap in Proposition~\ref{proposition 5.2}.

\begin{theorem}\label{theorem 7.1}
For the exponent $p>n$ fixed above, one has
\[
 \operatorname{Ker}(L:X^p_\rho\to Y^p_\rho)=\operatorname{span}\{w\}.
\]
\end{theorem}

\begin{proof}
By Proposition~\ref{proposition 5.2}, $w\in X^p_\rho$, and
\eqref{5-19} gives $Lw=0$. Hence $\operatorname{span}\{w\}\subseteq
\operatorname{Ker} L$. For the reverse inclusion, take
$\phi\in\operatorname{Ker} L$ and set
\[
 q:=\frac{\phi}{w}.
\]
From $\partial_\nu\phi=\partial_\nu w=0$ on
$\partial\Sigma$ and $w>0$, we have
\[
 \partial_\nu q
 =\frac{w\,\partial_\nu\phi-\phi\,\partial_\nu w}{w^2}
 =0\quad\text{on }\partial\Sigma.
\]
The product rule gives
\[
 L(wq)=qLw+w(-\Delta q+bq_{x_1})
       -2\nabla w\cdot\nabla q.
\]
Since $\phi=wq$ and $L\phi=Lw=0$, division by $w$ yields
\begin{equation}\label{7-12}
 -\Delta q+
 \left(be_1-2\frac{\nabla w}{w}\right)\!\cdot\nabla q=0,
 \qquad \partial_\nu q=0\quad\text{on }\partial\Sigma.
\end{equation}

The asymptotics \eqref{7-10}--\eqref{7-11} and the
derivative bounds obtained in the proof of
Proposition~\ref{proposition 5.2}
show that $\nabla w/w$ is bounded at both ends.
On a bounded middle cylinder, this ratio is bounded
since $w>0$.
Since $b$ is bounded, the coefficient vector of the
first-order term in \eqref{7-12} is bounded.
The maximum principle and the Hopf boundary lemma
therefore apply on bounded truncations.

By Lemma~\ref{lemma 7.1} and \eqref{7-10}--\eqref{7-11}, we obtain
\begin{equation}\label{7-13}
 q(x_1,\cdot)\to c_-:=\frac{a_-}{B_-}\quad(x_1\to-\infty),
 \qquad
 q(x_1,\cdot)\to c_+:=\frac{a_+}{B_+}\quad(x_1\to+\infty),
\end{equation}
uniformly in $y$.

If $c_-=c_+=c$, then $q-c$ satisfies \eqref{7-12} and its Neumann condition, and tends to zero uniformly at both ends. The maximum principle and Hopf boundary lemma on bounded cylinders yield $q\equiv c$ and hence $\phi=cw$.

Assume $c_-\ne c_+$.  Replacing $\phi$ by $-\phi$ if necessary, we may suppose $c_-<c_+$.  Set
\begin{equation}\label{7-14}
 \widetilde\phi:=\frac{\phi-c_-w}{c_+-c_-},
 \qquad
 \widetilde q:=\frac{\widetilde\phi}{w}
 =\frac{q-c_-}{c_+-c_-}.
\end{equation}
Because \eqref{7-12} has no zeroth-order term, $\widetilde q$ satisfies the same equation and Neumann condition, while
\[
 \widetilde q(-\infty,\cdot)=0,
 \qquad
 \widetilde q(+\infty,\cdot)=1.
\]
The maximum principle together with the Hopf lemma yields
\begin{equation}\label{7-15}
 0<\widetilde q<1\quad\text{on }\overline\Sigma,
\end{equation}
so $\widetilde\phi=w\widetilde q>0$.

The principal coefficient of $\widetilde\phi$ at the left end is zero by construction. Hence Lemma~\ref{lemma 7.1} gives a $\delta>0$ such that
\begin{equation}\label{7-16}
 0<\widetilde\phi(x_1,y)\le Ce^{(\lambda_-+\delta)x_1},
 \qquad x_1\ll-1.
\end{equation}
On the other hand, $\widetilde\phi$ satisfies
\[
 \Delta\widetilde\phi
 -( b_-(y)+h_1(x_1,y))\widetilde\phi_{x_1}
 -h_2(x_1,y)\widetilde\phi=0,
\]
where
\[
 h_1=b- b_-,
 \qquad h_2=b_{x_1},
 \qquad h_1,h_2\to0\quad(x_1\to-\infty).
\]
Apply Theorem~\ref{theorem 3.3} with $a=0$, $\beta=b_-$,
$h_1=b-b_-$ and $h_2=b_{x_1}$. Its sign condition holds since
$\mu_1=0$ and
$|\omega|^{-1}\int_\omega b_-\,\mathrm{d}y=m_->0$.
Therefore, for every $\varepsilon>0$, there is $C_\varepsilon>0$ such that
\begin{equation}\label{7-17}
 \widetilde\phi(x_1,y)\ge C_\varepsilon e^{(\lambda_-+\varepsilon)x_1},
 \qquad x_1\ll-1.
\end{equation}
Choose $0<\varepsilon<\delta$.  Combining \eqref{7-16} and \eqref{7-17} gives
\[
 C_\varepsilon\le Ce^{(\delta-\varepsilon)x_1}\longrightarrow0,
 \qquad(x_1\to-\infty),
\]
a contradiction.  Hence $c_-=c_+$, and the first case yields $\phi\in\operatorname{span}\{w\}$.
\end{proof}

We next determine the cokernel and prove invertibility after fixing the phase. We compute the cokernel at $p=2$ and then use the local elliptic
estimate \eqref{5-9} to return to the fixed exponent $p>n$
used in the nonlinear problem.

\begin{lemma}\label{lemma 7.2}
Let $p>n$ be fixed.
\begin{enumerate}[label=\textup{(\roman*)}]
\item If $\phi\in X^2_\rho$ and $L\phi=0$, then $\phi\in X^p_\rho$.
\item If $g\in Y^p_\rho$ and $\phi\in X^2_\rho$ satisfies $L\phi=g$, then $\phi\in X^p_\rho$.
\end{enumerate}
Consequently, one has
\[
 \operatorname{Ker}(L:X^2_\rho\to Y^2_\rho)=\operatorname{span}\{w\}.
\]
\end{lemma}

\begin{proof}
Set $v=e^\rho\phi$. By \eqref{1-3}, $\phi\in X^2_\rho$ implies $v\in H^2(\Sigma)$. Since
\[
 L\phi=-\Delta\phi+b\phi_{x_1}+b_{x_1}\phi,
\]
a direct calculation gives
\begin{equation}\label{7-18}
 \mathcal L_\rho v:=e^\rho L(e^{-\rho}v)
 =-\Delta v+(b+2\rho')v_{x_1}
 +\bigl(b_{x_1}+\rho''-(\rho')^2-b\rho'\bigr)v.
\end{equation}
All lower-order coefficients are bounded. If $L\phi=g$, then $\mathcal L_\rho v=G:=e^\rho g$. In case (i), $G=0$. In case (ii), $G\in L^p(\Sigma)$ by assumption and also $G\in L^2(\Sigma)$ because $L\phi\in Y^2_\rho$. Interpolation therefore gives $G\in L^r(\Sigma)$ for every $2\le r\le p$.

Write $\mathcal L_\rho=-\Delta+a\partial_{x_1}+q$,
where $a,q\in L^\infty(\Sigma)$.
Starting with $v\in W_N^{2,2}(\Sigma)$, suppose that
$v\in W_N^{2,r}(\Sigma)$ for some $2\le r<p$.
If $r<n$, set
\[
 \frac1{r^*}=\frac1r-\frac1n,
 \qquad s=\min\{p,r^*\};
\]
if $r\ge n$, take $s=p$.
Sobolev embedding gives $v\in W^{1,s}(\Sigma)$.
Since $G\in L^s(\Sigma)$ and the lower-order coefficients
are bounded, we have
\[
 -\Delta v=G-a v_{x_1}-qv=:F\in L^s(\Sigma).
\]
Local elliptic regularity up to the lateral boundary gives
$v\in W_{\mathrm{loc}}^{2,s}(\overline\Sigma)$.
Applying \eqref{5-9} to $-\Delta v=F$ and summing over
the translated slabs yields
\[
 \|v\|_{W^{2,s}(\Sigma)}
 \le C_s\bigl(\|F\|_{L^s(\Sigma)}
             +\|v\|_{L^s(\Sigma)}\bigr)<+\infty.
\]
Thus $v\in W_N^{2,s}(\Sigma)$, and \eqref{5-10} gives
\begin{equation}\label{7-19}
 \|v\|_{W^{2,s}(\Sigma)}
 \le C_s\bigl(\|G\|_{L^s(\Sigma)}
             +\|v\|_{L^s(\Sigma)}\bigr).
\end{equation}
Iterating finitely many times gives $v\in W_N^{2,p}(\Sigma)$.
By \eqref{1-3}, $\phi\in X^p_\rho$.

If $\phi\in X^2_\rho$ and $L\phi=0$, part (i) places $\phi$ in $X^p_\rho$. Hence Theorem~\ref{theorem 7.1} gives $\phi\in\operatorname{span}\{w\}$. For the reverse inclusion, Proposition~\ref{proposition 5.2} gives $w\in X^2_\rho$ and \eqref{5-19} gives $Lw=0$.
\end{proof}

The divergence form \eqref{5-18} of $L$ gives the codomain restriction at every exponent.
Recall the zero-integral subspace \eqref{5-15}. For $1<r<+\infty$, define
\[
 m(g):=\int_\Sigma g(x_1,y)\,\mathrm{d} x_1\,\mathrm{d} y,
 \qquad
 Y^r_{\rho,0}:=\ker m.
\]
Since $e^{-\rho}\in L^{r'}(\Sigma)$, $m$ is continuous on $Y^r_\rho$ and $Y^r_{\rho,0}$ is a closed codimension-one subspace.

\begin{lemma}\label{lemma 7.3}
For every $1<r<+\infty$, one has
\[
 \operatorname{Ran}(L:X^r_\rho\to Y^r_\rho)\subset Y^r_{\rho,0}.
\]
\end{lemma}

\begin{proof}
For $\phi\in\mathscr D_N$ from Lemma~\ref{lemma 5.5}, the divergence identity
\[
 L\phi=-\Delta\phi+\partial_{x_1}(b\phi)
\]
gives $\int_\Sigma L\phi=0$. The conclusion for all $\phi\in X^r_\rho$ follows from the density of $\mathscr D_N$ and the continuity of $m$.
\end{proof}

We first work at $p=2$. Let $L':(Y^2_\rho)^*\to(X^2_\rho)^*$ be the Banach transpose of $L:X^2_\rho\to Y^2_\rho$. Since $L$ is Fredholm, its cokernel is identified with $\ker L'$ by the annihilator of its closed range. We therefore determine $\ker L'$ through the formal adjoint. Under the unweighted integral pairing, $(L^2_\rho(\Sigma))^*$ is identified with $L^2_{-\rho}(\Sigma)$. Throughout, $L^\#$ denotes the opposite-weight Neumann realization
\[
 L^\#:H^2_{-\rho,N}(\Sigma)\longrightarrow L^2_{-\rho}(\Sigma)
\]
of the formal adjoint expression
\begin{equation}\label{7-20}
 L^\#\psi=-\Delta\psi-b\psi_{x_1},
 \qquad \partial_\nu\psi=0.
\end{equation}
To characterize the kernel of the Banach transpose, we use the following lemma.

\begin{lemma}\label{lemma 7.4}
Let $L':(L^2_\rho(\Sigma))^*\to(X^2_\rho)^*$ be the Banach transpose. If $\Lambda\in\operatorname{Ker} L'$ and $\psi\in L^2_{-\rho}(\Sigma)$ represents $\Lambda$ by
\begin{equation*}
 \Lambda(g)=\int_\Sigma g\psi,
\end{equation*}
then $\psi\in H^2_{-\rho,N}(\Sigma)$ and $L^\#\psi=0$. Conversely, every such $\psi$ represents an element of $\operatorname{Ker} L'$. Consequently, for the opposite-weight Neumann operator $L^\#$ with differential expression \eqref{7-20}, we have
\begin{equation}\label{7-21}
 \operatorname{Ker} L'\cong\operatorname{Ker} L^\#.
\end{equation}
\end{lemma}

\begin{proof}
Consider the operator $A$ in $L^2(\Sigma)$ defined by
\[
 A:=e^\rho Le^{-\rho},\qquad D(A)=H_N^2(\Sigma).
\]
A direct calculation gives
\begin{equation}\label{7-22}
 Av=-\Delta v+a(x)v_{x_1}+q(x)v,
 \qquad a=b+2\rho',\quad
 q=b_{x_1}+\rho''-(\rho')^2-b\rho'.
\end{equation}
The coefficients $a,q$ are bounded. Let $B$ denote the operator in $L^2(\Sigma)$ associated with the formal adjoint expression of $A$ and the Neumann condition:
\begin{equation}\label{7-23}
 B=-\Delta-a\partial_{x_1}
   -\bigl(\rho''+(\rho')^2+b\rho'\bigr)
   =e^{-\rho}L^\#e^\rho,
 \qquad D(B)=H_N^2(\Sigma).
\end{equation}
The Hilbert-space adjoint $A^*$ is defined on
\[
 D(A^*)=\bigl\{z\in L^2(\Sigma):\ \exists g\in L^2(\Sigma)\text{ such that }
 (Av,z)_{L^2}=(v,g)_{L^2}\text{ for every }v\in H_N^2(\Sigma)\bigr\},
\]
with $A^*z=g$; the element $g$ is unique since $H_N^2(\Sigma)$ is dense in $L^2(\Sigma)$. We claim that $A^*=B$.
For any $v,z\in H_N^2(\Sigma)$, integration by parts and the
homogeneous Neumann boundary conditions on the lateral boundary give
\[
 \begin{aligned}
 (Av,z)_{L^2}-(v,Bz)_{L^2}
 &=\int_{\partial\Sigma}
 \bigl(-\partial_\nu v\,\overline z
       +v\,\partial_\nu\overline z\bigr)\,\mathrm{d}S=0.
 \end{aligned}
\]
We obtain
\[
 B\subseteq A^*.
\]
To justify the large-parameter invertibility, let $A_{\mathrm N}=-\Delta_N$ on
$L^2(\Sigma)$ with $D(A_{\mathrm N})=H_N^2(\Sigma)$. Since $A_{\mathrm N}$ is nonnegative and
self-adjoint, the spectral theorem gives $\sigma(A_{\mathrm N})\subseteq[0,+\infty)$;
in particular, $R_\lambda:=(A_{\mathrm N}+\lambda)^{-1}$ exists for every $\lambda>0$.
The spectral theorem also gives
\[
 \|R_\lambda\|_{\mathcal L(L^2(\Sigma))}\le\frac1\lambda.
\]
For $g\in L^2(\Sigma)$, let $h=R_\lambda g\in H_N^2(\Sigma)$. Multiplying
$-\Delta h+\lambda h=g$ by $\overline h$, integrating over $\Sigma$,
and taking the real part yield
\[
 \begin{aligned}
 \|\nabla h\|_{L^2(\Sigma)}^2+\lambda\|h\|_{L^2(\Sigma)}^2
 &=\operatorname{Re}(g,h)_{L^2}\\
 &\le\frac1{4\lambda}\|g\|_{L^2(\Sigma)}^2
       +\lambda\|h\|_{L^2(\Sigma)}^2.
 \end{aligned}
\]
Consequently, we have
\[
 \|\partial_{x_1}R_\lambda\|_{\mathcal L(L^2(\Sigma))}
 \le\frac1{2\sqrt\lambda}.
\]
Write $A=A_{\mathrm N}+C_A$ and $B=A_{\mathrm N}+C_B$. For
$C=c_1(x)\partial_{x_1}+c_0(x)$ with $c_0,c_1\in L^\infty(\Sigma)$, we have
\[
 \|CR_\lambda\|_{\mathcal L(L^2(\Sigma))}
 \le\frac{\|c_1\|_{L^\infty(\Sigma)}}{2\sqrt\lambda}
 +\frac{\|c_0\|_{L^\infty(\Sigma)}}{\lambda}.
\]
Since $C_A$ and $C_B$ have bounded first- and zeroth-order coefficients, we have
\[
 \|C_A R_\lambda\|_{\mathcal L(L^2(\Sigma))}
 +\|C_B R_\lambda\|_{\mathcal L(L^2(\Sigma))}
 =O(\lambda^{-1/2}+\lambda^{-1})\longrightarrow0
 \quad(\lambda\to+\infty).
\]
Since $A+\lambda=(I+C_A R_\lambda)(A_{\mathrm N}+\lambda)$ and likewise for
$B+\lambda$, a Neumann-series argument shows that both are invertible
in $L^2(\Sigma)$, with domain $H_N^2(\Sigma)$, for all sufficiently
large $\lambda>0$.

Let $z\in D(A^*)$ and set $g=(A^*+\lambda)z$. By invertibility of $B+\lambda$, there exists $v\in D(B)$ satisfying $(B+\lambda)v=g$. As $B\subseteq A^*$, we have
\[
 (A^*+\lambda)(z-v)=0.
\]
Since $A+\lambda$ is surjective, we have
\[
 \ker(A^*+\lambda)
   =\operatorname{Ran}(A+\lambda)^\perp=\{0\}.
\]
Thus $z=v\in D(B)$, so $A^*\subseteq B$, and we obtain
\begin{equation}\label{7-24}
 A^*=B,\qquad D(A^*)=H_N^2(\Sigma).
\end{equation}

Now let $\Lambda\in\ker L'$ and let $\psi\in L^2_{-\rho}(\Sigma)$ represent it. Then it holds that
\begin{equation}\label{7-25}
 \int_\Sigma(L\phi)\psi\,dx=0,
 \qquad \phi\in X^2_\rho.
\end{equation}
Put $v_\phi=e^\rho\phi\in H_N^2(\Sigma)$ and $v=e^{-\rho}\psi\in L^2(\Sigma)$. Then \eqref{7-25} becomes
\[
 (Av_\phi,v)_{L^2}=0,\qquad v_\phi\in H_N^2(\Sigma).
\]
It follows from \eqref{7-24} that $v\in D(A^*)=D(B)$ and $Bv=0$. By \eqref{7-23} and the weighted norm equivalence \eqref{1-3}, we obtain
\[
 \psi=e^\rho v\in H^2_{-\rho,N}(\Sigma),
 \qquad L^\#\psi=0.
\]
Conversely, if $\psi\in H^2_{-\rho,N}(\Sigma)$ satisfies $L^\#\psi=0$, then $v=e^{-\rho}\psi\in D(B)=D(A^*)$ and $A^*v=0$. Hence the bounded functional
\[
 \Lambda_\psi(g):=\int_\Sigma g\psi\,dx,
 \qquad g\in L^2_\rho(\Sigma),
\]
belongs to $\ker L'$. Thus the correspondence $\psi\mapsto\Lambda_\psi$, where $\Lambda_\psi(g)=\int_\Sigma g\psi\,dx$, is a bijection from $\ker L^\#$ onto $\ker L'$; this proves \eqref{7-21}.
\end{proof}

The function $1$ belongs to $H^2_{-\rho,N}(\Sigma)$ because $e^{-\rho}\in H^2(\Sigma)$, and $L^\#1=0$. We next show that it is the only adjoint nullvector.

\begin{lemma}\label{lemma 7.5}
\[
 \operatorname{Ker} L^\#=\operatorname{span}\{1\}.
\]
\end{lemma}

\begin{proof}
Let $\psi\in H^2_{-\rho,N}(\Sigma)$ satisfy $L^\#\psi=0$. Recall the positive translation mode $w=(u_{\tau_0})_{x_1}$ from \eqref{5-19}. By \eqref{5-18}, its equation $Lw=0$ takes the form
\[
 -\Delta w+\partial_{x_1}(bw)=0.
\]
Define
\begin{equation}\label{7-26}
 J:=\nabla w-bwe_1.
\end{equation}
Then $\operatorname{div}J=0$ and $J\cdot\nu=0$ on $\partial\Sigma$. Let $\chi_R=\chi_R(x_1)$ be equal to one on $|x_1|\le R$, vanish on $|x_1|\ge R+1$, and satisfy $|\chi_R'|\le C$. Multiplying $L^\#\psi=0$ by $\chi_R^2w\psi$ and integrating gives
\begin{align}\label{7-27}
 0={}&\int_\Sigma\chi_R^2w|\nabla\psi|^2
 +\int_\Sigma\chi_R^2\psi J\cdot\nabla\psi
 +2\int_\Sigma\chi_Rw\psi\nabla\chi_R\cdot\nabla\psi.
\end{align}
Since $\operatorname{div}J=0$ and $J\cdot\nu=0$, integration by parts gives
\[
 \frac12\int_\Sigma\chi_R^2J\cdot\nabla(\psi^2)
 =-\int_\Sigma\chi_R\psi^2J\cdot\nabla\chi_R.
\]
For the cutoff-gradient term, Young's inequality gives
\[
 2\left|\int_\Sigma \chi_Rw\psi\nabla\chi_R\cdot\nabla\psi\right|
 \le \frac12\int_\Sigma\chi_R^2w|\nabla\psi|^2
    +2\int_\Sigma w\psi^2|\nabla\chi_R|^2.
\]
Combining this estimate with the divergence-free identity for $J$ yields
\begin{equation}\label{7-28}
 \frac12\int_\Sigma\chi_R^2w|\nabla\psi|^2
 \le C\int_{S_R^+\cup S_R^-}(w+|J|)\psi^2,
\end{equation}
where $S_R^+=(R,R+1)\times\omega$ and $S_R^-=(-R-1,-R)\times\omega$. The principal asymptotics of $w$ and the elliptic bootstrap in Proposition~\ref{proposition 5.2} give
\[
 w+|J|\le Ce^{-\lambda_+x_1}\quad(x_1\gg1),
 \qquad
 w+|J|\le Ce^{\lambda_-x_1}\quad(x_1\ll-1).
\]
By \eqref{5-8} and \eqref{5-11}, we have $2\eta_+<\lambda_+(\tau_0)$ and $2\eta_-<\lambda_-(\tau_0)$. These inequalities imply the key tail estimate
\begin{equation}\label{7-29}
 \int_{S_R^+\cup S_R^-}(w+|J|)\psi^2
 \le C\int_{S_R^+\cup S_R^-}|e^{-\rho}\psi|^2\longrightarrow0,
 \qquad(R\to+\infty),
\end{equation}
because $e^{-\rho}\psi\in L^2(\Sigma)$. Hence $\nabla\psi=0$, and connectedness of $\Sigma$ implies that $\psi$ is constant.
\end{proof}

\begin{proposition}\label{proposition 7.1}
At $p=2$, one has
\[
 \operatorname{codim}\operatorname{Ran} L=1,
 \qquad
 \operatorname{ind} L=0,
 \qquad
 \operatorname{Ran} L=Y^2_{\rho,0}.
\]
\end{proposition}

\begin{proof}
By Theorem~\ref{theorem 6.2}, the operator $L:X^2_\rho\to Y^2_\rho$ is Fredholm.
Fredholm range--kernel duality, Lemma~\ref{lemma 7.4}, and Lemma~\ref{lemma 7.5} give
\[
 \operatorname{codim}\operatorname{Ran} L=\dim\operatorname{Ker} L'=1.
\]
By Lemma~\ref{lemma 7.2}, $\dim\operatorname{Ker} L=1$. Therefore, we have
\[
 \operatorname{ind} L=\dim\operatorname{Ker} L-\operatorname{codim}\operatorname{Ran} L=1-1=0.
\]
The inclusion from Lemma~\ref{lemma 7.3} is between closed subspaces of $Y^2_\rho$ having the same codimension one, and therefore we have
\[
 \operatorname{Ran} L=Y^2_{\rho,0}.
\]
\end{proof}

We now return to the fixed exponent $n<p<+\infty$. Let
\[
 \mathcal C_0:=\left\{g\in C_c^\infty(\overline\Sigma):\int_\Sigma g=0\right\}.
\]
If $g\in\mathcal C_0$, then we have $g\in Y^2_{\rho,0}$, and Proposition~\ref{proposition 7.1} gives a solution $\phi\in X^2_\rho$ of $L\phi=g$. By Lemma~\ref{lemma 7.2}, $\phi\in X^p_\rho$. Thus, we have
\begin{equation}\label{7-30}
 \mathcal C_0\subset\operatorname{Ran}(L:X^p_\rho\to Y^p_\rho).
\end{equation}
For $g\in Y^p_{\rho,0}$, the standard density of compactly supported smooth functions in the weighted $L^p$ space gives $g_j\in C_c^\infty(\overline\Sigma)$ with $g_j\to g$ in $Y^p_\rho$ as $j\to+\infty$. Choose $\theta\in C_c^\infty(\Sigma)$ with $\int_\Sigma\theta=1$ and set
\[
 \widetilde g_j=g_j-\left(\int_\Sigma g_j\right)\theta.
\]
Since $m$ is continuous and $m(g)=0$, we have $\widetilde g_j\in\mathcal C_0$ and $\widetilde g_j\to g$ in $Y^p_\rho$ as $j\to+\infty$. Thus $\mathcal C_0$ is dense in $Y^p_{\rho,0}$. By \eqref{7-30}, this density, and Lemma~\ref{lemma 7.3}, we obtain
\[
 Y^p_{\rho,0}\subseteq\overline{\operatorname{Ran}L}
 \subseteq Y^p_{\rho,0}.
\]
By Theorem~\ref{theorem 6.2}, $L:X^p_\rho\to Y^p_\rho$ is Fredholm and therefore has closed range. Theorem~\ref{theorem 7.1} gives its kernel. Consequently, we have
\begin{equation}\label{7-31}
 \operatorname{Ran} L=Y^p_{\rho,0},
 \qquad
 \operatorname{Ker} L=\operatorname{span}\{w\}.
\end{equation}

Recall the phase functional
\begin{equation}\label{7-32}
 \ell(\phi)=\frac1{|\omega|}\int_\omega\phi(0,y)\,\mathrm{d}y.
\end{equation}
Since $w>0$, we have $\ell(w)>0$.

\begin{theorem}\label{theorem 7.2}
For every fixed $n<p<+\infty$, the operator
\begin{equation}\label{7-33}
 (L,\ell):X^p_\rho\longrightarrow Y^p_{\rho,0}\times\mathbb{R}
\end{equation}
is a bounded isomorphism.
\end{theorem}

\begin{proof}
If $L\phi=0$ and $\ell(\phi)=0$, then $\phi=aw$ by Theorem~\ref{theorem 7.1}. Since $\ell(w)>0$, $a=0$. Thus the map is injective. Given $(g,s)\in Y^p_{\rho,0}\times\mathbb{R}$, choose $\phi_0\in X^p_\rho$ with $L\phi_0=g$ using \eqref{7-31}, and set
\[
 \phi=\phi_0+\frac{s-\ell(\phi_0)}{\ell(w)}w.
\]
Then $L\phi=g$ and $\ell(\phi)=s$. The bounded inverse theorem gives boundedness of the inverse.
\end{proof}

We now return to the perturbation problem formulated in Section~\ref{sec:local-continuation} and prove that the continuation set is relatively open.
\begin{theorem}\label{theorem 7.3}
The set $\mathcal S$ is relatively open in $[0,1]$.
\end{theorem}
\begin{proof}
Fix $\tau_0\in\mathcal S$. We have $\mathscr G(0,\tau_0)=0$.
By Proposition~\ref{proposition 5.3} and Lemma~\ref{lemma 5.7},
the map
\[
 \mathscr G:\mathcal U\times I
 \longrightarrow Y^p_{\rho,0}\times\mathbb R
\]
is $C^1$, where $\mathcal U$ and $I$ are neighborhoods of
$0$ and $\tau_0$, respectively.
Moreover, its derivative at $(0,\tau_0)$ is
\[
D_h\mathscr G(0,\tau_0)=(L,\ell).
\]
By Theorem~\ref{theorem 7.2}, this derivative is a bounded isomorphism. The Banach-space implicit-function theorem therefore yields an open interval $I_0$ with $\tau_0\in I_0$ and a unique $C^1$ map
\[
 h:I_0\longrightarrow X^p_\rho,
\]
which we write as $h=h(\tau)$ and which satisfies
\[
h(\tau_0)=0,\qquad \mathscr G(h(\tau),\tau)=0.
\]
Hence $U_\tau=u_{\tau_0}+h(\tau)$ solves \eqref{1-5} with $c=c_*$, has the prescribed end states, and satisfies the phase normalization $\Phi(U_\tau)=0$ from \eqref{1-8}.
The maximum principle and the Hopf lemma give $0<U_\tau<1$.
The endpoint sign conditions \eqref{1-7} hold along the mean-preserving
path, so Theorem~\ref{theorem 4.4} gives $(U_\tau)_{x_1}\ge0$.
Lemma~\ref{lemma 4.1} then gives $(U_\tau)_{x_1}>0$.
Thus all sufficiently close parameters belong to $\mathcal S$.
\end{proof}
\section{Proof of Closedness and Theorem~\ref{theorem 1.1}}\label{sec:global-continuation}

Define
\begin{equation}\label{8-1}
 G(s):=H(s)-sH(1),
 \qquad 0\le s\le1.
\end{equation}
Then, we have
\[
 G(0)=G(1)=0,
 \qquad
 G''(s)=f'(s)<0.
\]

\begin{lemma}\label{lemma 8.1}
$G$ is strictly concave and
\begin{equation}\label{8-2}
 G(s)>0,\qquad(0<s<1).
\end{equation}
Moreover, there is $c_0>0$ such that
\begin{equation}\label{8-3}
 G(s)\ge c_0s(1-s),
 \qquad(0\le s\le1).
\end{equation}
\end{lemma}

\begin{proof}
A strictly concave function with zero values at both endpoints lies strictly above its chord on $(0,1)$. For the second assertion, $G(s)/(s(1-s))$ extends continuously to $[0,1]$, with endpoint values
\[
 G'(0)=f(0)-H(1)>0,
 \qquad
 -G'(1)=H(1)-f(1)>0.
\]
Its minimum is therefore positive.
\end{proof}

To establish closedness, we first derive an axial first integral.

\begin{proposition}\label{proposition 8.1}
Every cylindrical wave front at parameter $\tau$ satisfies
\begin{equation}\label{8-4}
 \frac{\,\mathrm{d}}{\,\mathrm{d} x_1}\left(\frac1{|\omega|}\int_\omega u(x_1,y)\,\mathrm{d} y\right)
 =\frac1{|\omega|}\int_\omega
 \bigl[H(u(x_1,y))+(\alpha_\tau(y)+c_*)u(x_1,y)\bigr]\,\mathrm{d} y.
\end{equation}
\end{proposition}

\begin{proof}
Integrate the parameter-$\tau$ equation in \eqref{1-5} over $\omega$ at fixed $x_1$. The lateral Neumann condition gives
\[
 -\frac{\,\mathrm{d}}{\,\mathrm{d} x_1}\int_\omega u_{x_1}\,\mathrm{d} y
 +\int_\omega(f(u)+\alpha_\tau+c_*)u_{x_1}\,\mathrm{d} y=0.
\]
Hence, we have
\[
 \frac{\,\mathrm{d}}{\,\mathrm{d} x_1}
 \left[
 -\int_\omega u_{x_1}\,\mathrm{d} y
 +\int_\omega\bigl(H(u)+(\alpha_\tau+c_*)u\bigr)\,\mathrm{d} y
 \right]=0.
\]
The bracketed quantity is constant. The proof of
Theorem~\ref{theorem 4.1} gives $u_{x_1}(x_1,\cdot)\to0$ uniformly
as $x_1\to-\infty$. Together with the left end state, this makes
the constant zero and proves \eqref{8-4}.
\end{proof}

We next construct the planar front at $\tau=0$, which supplies the starting point for continuation.

At $\tau=0$ we have $\alpha_0\equiv\bar\alpha$. Seeking a planar solution $u(x_1,y)=U(x_1)$ gives
\[
 -U''+\bigl(f(U)+\bar\alpha+c_*\bigr)U'=0.
\]
Since $\bar\alpha+c_*=-H(1)$ and $G'(U)=f(U)-H(1)$, we obtain
\[
 \frac{\,\mathrm{d}}{\,\mathrm{d} x_1}\bigl[-U'+G(U)\bigr]=0.
\]
The left state gives zero integration constant, hence we have
\begin{equation}\label{8-5}
 U'=G(U).
\end{equation}

\begin{theorem}\label{theorem 8.1}
There is a unique, up to translation, strictly increasing solution of \eqref{8-5} satisfying
\[
 U(-\infty)=0,
 \qquad
 U(+\infty)=1.
\]
After translation it satisfies $U(0)=1/2$. Hence $0\in\mathcal S$.
\end{theorem}

\begin{proof}
By Lemma~\ref{lemma 8.1}, $G(s)>0$ for $0<s<1$. Define
\[
 F:(0,1)\longrightarrow\mathbb R,
 \qquad
 F(r):=\int_{1/2}^{r}\frac{\,\mathrm{d} s}{G(s)}.
\]
Then $F'(r)=1/G(r)>0$, so $F$ is strictly increasing. Moreover, it holds that
\[
 G(s)\sim G'(0)s\quad(s\to0^+),
 \qquad
 G(s)\sim -G'(1)(1-s)\quad(s\to1^-).
\]
Consequently $F(r)\to-\infty$ as $r\to0^+$ and $F(r)\to+\infty$ as $r\to1^-$. Thus $F$ is a bijection from $(0,1)$ onto $\mathbb R$. Set
\[
 U(x_1):=F^{-1}(x_1).
\]
Differentiating $F(U(x_1))=x_1$ gives $U'=G(U)>0$. The endpoint behavior of $F$ gives $U(-\infty)=0$ and $U(+\infty)=1$, while $F(1/2)=0$ gives $U(0)=1/2$. If $\widetilde U$ is any other connecting solution, separation of variables shows that $F(\widetilde U(x_1))=x_1-a$ for some constant $a$. Hence $\widetilde U(x_1)=U(x_1-a)$, proving uniqueness up to translation.
\end{proof}

We now pass to a convergent sequence of parameters and establish local compactness of the corresponding normalized fronts.

Let
\[
 \tau_j\in\mathcal S,
 \qquad
 \tau_j\to\tau_*\in[0,1],\quad\text{as }j\to+\infty,
\]
and let $u_j$ be normalized by
\begin{equation}\label{8-6}
 \frac1{|\omega|}\int_\omega u_j(0,y)\,\mathrm{d} y=\frac12.
\end{equation}
Each satisfies
\[
 -\Delta u_j+a_j(x_1,y)(u_j)_{x_1}=0,
 \qquad
 a_j=f(u_j)+\alpha_{\tau_j}+c_*.
\]
Since $0<u_j<1$, $\norm{a_j}_{L^\infty(\Sigma)}$ is uniformly bounded.

\begin{lemma}\label{lemma 8.2}
For every $R>0$ and $1<p<+\infty$ there exists $C_{R,p}$ independent of $j$ such that
\[
 \norm{u_j}_{W^{2,p}((-R,R)\times\omega)}\le C_{R,p}.
\]
\end{lemma}

\begin{proof}
Apply the standard interior and boundary $W^{2,p}$ estimates on $(-R-1,R+1)\times\omega$:
\[
 \norm{u_j}_{W^{2,p}((-R,R)\times\omega)}
 \le C\left(
 \norm{-\Delta u_j+a_j(u_j)_{x_1}}_{L^p((-R-1,R+1)\times\omega)}
 +\norm{u_j}_{L^p((-R-1,R+1)\times\omega)}
 \right).
\]
The first term is zero and the second is uniformly bounded by $0\le u_j\le1$.
\end{proof}

Fix $p>n$. Lemma~\ref{lemma 8.2} gives a uniform $W^{2,p}$ bound
on each bounded axial slab. By weak compactness, the compact embedding
into $C^{1,\gamma}$ on the closure of each slab, and a diagonal
argument, there is a subsequence, still denoted by $u_j$, such that, as $j\to+\infty$,
\begin{equation}\label{8-7}
 u_j\rightharpoonup u_*\quad\text{in }W^{2,p}_{\mathrm{loc}}(\overline\Sigma),
 \qquad
 u_j\to u_*\quad\text{in }C^{1,\gamma}_{\mathrm{loc}}(\overline\Sigma),
\end{equation}
for every $0<\gamma<1-n/p$. The weak convergence passes the
second derivatives to the limit. The strong convergence up to the
lateral boundary and the uniform convergence $\alpha_{\tau_j}\to
\alpha_{\tau_*}$ as $j\to+\infty$ pass the first-order term and the Neumann condition
to the limit. Thus, we have
\begin{equation}\label{8-8}
 \begin{cases}
 -\Delta u_*+\bigl(f(u_*)+\alpha_{\tau_*}+c_*\bigr)(u_*)_{x_1}=0,
 \quad \text{in }\Sigma,\\
 \partial_\nu u_*=0,\quad \text{on }\partial\Sigma,
 \end{cases}
\end{equation}
with
\begin{equation}\label{8-9}
 0\le u_*\le1,
 \qquad
 (u_*)_{x_1}\ge0,
 \qquad
 \frac1{|\omega|}\int_\omega u_*(0,y)\,\mathrm{d} y=\frac12.
\end{equation}
By \eqref{8-4}, \eqref{8-7}, and $\tau_j\to\tau_*$, passing to the limit as $j\to+\infty$ gives the first integral
\begin{equation}\label{8-10}
 \frac1{|\omega|}\int_\omega(u_*)_{x_1}(x_1,y)\,\mathrm{d} y
 =\frac1{|\omega|}\int_\omega
 \bigl[H(u_*)+(\alpha_{\tau_*}+c_*)u_*\bigr](x_1,y)\,\mathrm{d} y.
\end{equation}

\begin{lemma}\label{lemma 8.3}
The limit $u_*$ is not constant.
\end{lemma}

\begin{proof}
If $u_*\equiv\theta$, the phase condition in \eqref{8-9} gives $\theta=1/2$. Substitution into \eqref{8-10} and the speed formula \eqref{1-6} give
\[
 0=H(1/2)+(\bar\alpha+c_*)\frac12
 =H(1/2)-\frac12H(1)=G(1/2).
\]
This contradicts $G(1/2)>0$ from Lemma~\ref{lemma 8.1}.
\end{proof}

\begin{lemma}\label{lemma 8.4}
\[
 (u_*)_{x_1}>0\quad\text{in }\overline\Sigma.
\]
\end{lemma}

\begin{proof}
Put $w_*=(u_*)_{x_1}\ge0$. The local $W^{2,p}$ estimate
\eqref{5-9} gives uniform bounds on translated slabs, and hence
$u_*\in C_b^{1,\gamma}(\overline\Sigma)$ for $0<\gamma<1-n/p$.
The boundedness of $u_*$ and the translated-slab estimates allow us
to apply the axial difference-quotient argument in
Lemma~\ref{lemma 4.1}. Thus we have
$w_*\in W^{2,p}_{\mathrm{loc}}(\overline\Sigma)$ and
\begin{equation}\label{8-11}
 \begin{cases}
 -\Delta w_*+b_*\partial_{x_1}w_*+f'(u_*)w_*^2=0,\quad \text{in }\Sigma,\\
 \partial_\nu w_*=0,\quad \text{on }\partial\Sigma,
 \end{cases}
\end{equation}
with $b_*=f(u_*)+\alpha_{\tau_*}+c_*.$
If $w_*\equiv0$, equation \eqref{8-8} reduces to a Neumann harmonic problem on the connected domain $\omega$, so $u_*$ is constant,
contrary to Lemma~\ref{lemma 8.3}. The strong maximum principle and
the lateral Hopf lemma therefore give $w_*>0$ in $\overline\Sigma$.
\end{proof}

\begin{lemma}\label{lemma 8.5}
There exist constants $a,b\in[0,1]$ such that
\begin{equation}\label{8-12}
 u_*(x_1,\cdot)\to a\quad\text{as }x_1\to-\infty,
 \qquad
 u_*(x_1,\cdot)\to b\quad\text{as }x_1\to+\infty
\end{equation}
uniformly in $y$, with $0\le a<b\le1$. Moreover, $\nabla u_*\to0$ uniformly at both ends.
\end{lemma}

\begin{proof}
We treat the right end. Monotonicity and boundedness imply that, for every fixed $y\in\overline\omega$, the limit
\[
 u_*^+(y):=\lim_{x_1\to+\infty}u_*(x_1,y)
\]
exists. The global bound $u_*\in C_b^{1,\gamma}(\overline\Sigma)$ established in the proof of Lemma~\ref{lemma 8.4} makes the family $\{u_*(x_1,\cdot):x_1\in\mathbb R\}$ equicontinuous on the compact set $\overline\omega$. By the Arzel\`a--Ascoli theorem, every sequence of sections with
$x_1\to+\infty$ has a uniformly convergent subsequence, whose limit
must be $u_*^+$ by pointwise convergence. Thus the convergence to
$u_*^+$ is uniform in $y$, and $u_*^+\in C(\overline\omega)$.

It remains to identify this limit. Let $x_k\to+\infty$ be arbitrary and define
\[
 v_k(x_1,y):=u_*(x_1+x_k,y).
\]
The uniform translated-slab $W^{2,p}$ bounds yield, after extraction, $v_k\to V$ as $k\to+\infty$ in $C^{1,\eta}_{\mathrm{loc}}(\mathbb R\times\overline\omega)$ for every $0<\eta<1-n/p$. The already established uniform convergence implies $V(x_1,y)=u_*^+(y)$. Thus $V$ is independent of $x_1$. Passing to the limit in the translated equation \eqref{8-8} and its lateral Neumann condition shows that $u_*^+$ solves
\[
 -\Delta_yu_*^+=0,\quad\text{in }\omega,
 \qquad \partial_\nu u_*^+=0,\quad\text{on }\partial\omega.
\]
Multiplying by $u_*^+$ and integrating by parts over $\omega$ gives $\int_\omega|\nabla_yu_*^+|^2\,\,\mathrm{d}y=0$. Since $\omega$ is connected, $u_*^+$ is a constant, denoted by $b\in[0,1]$. Therefore, we have
\[
 u_*(x_1,\cdot)\longrightarrow b,
 \qquad\text{uniformly in }y\text{ as }x_1\to+\infty.
\]

We now prove gradient decay by interpolation. Put $z=u_*-b$ and use
the translated slabs $Q''_k=(k-\tfrac12,k+\tfrac12)\times\omega$ and $Q'_k$,
whose axial intervals satisfy
$(k-\tfrac12,k+\tfrac12)\Subset(k-1,k+1)$. Then, we have
\[
 \|\nabla z\|_{L^\infty(Q''_k)}
 \le C
 \|z\|_{L^\infty(Q'_k)}^{\frac{\gamma}{1+\gamma}}
 \|z\|_{C^{1,\gamma}(Q'_k)}^{\frac1{1+\gamma}},
\]
where $C$ is independent of $k$. The second factor is uniformly bounded because $u_*\in C_b^{1,\gamma}(\overline\Sigma)$, while the first tends to zero as $k\to+\infty$ by the uniform convergence to $b$. Hence $\nabla u_*\to0$ uniformly at the right end.

The left end is treated in the same way and yields a constant $a\in[0,1]$ together with uniform convergence and gradient decay. Monotonicity gives $a\le b$. If $a=b$, then $a\le u_*(x_1,y)\le b$ for every $(x_1,y)$, so $u_*$ would be constant, contradicting Lemma~\ref{lemma 8.4}. Hence $a<b$.
\end{proof}

\begin{proposition}\label{proposition 8.2}
The constants in Lemma~\ref{lemma 8.5} satisfy
\[
 a=0,
 \qquad
 b=1.
\]
\end{proposition}

\begin{proof}
Let $x_1\to-\infty$ in \eqref{8-10}. Uniform convergence and derivative decay give
\[
 0=H(a)+(\bar\alpha+c_*)a=H(a)-aH(1)=G(a).
\]
Similarly, we have $G(b)=0$. By Lemma~\ref{lemma 8.1}, the only zeros of $G$ in $[0,1]$ are $0$ and $1$. Since $a<b$, we have $a=0$ and $b=1$.
\end{proof}

\Needspace{4\baselineskip}
\begin{theorem}\label{theorem 8.2}
The set $\mathcal S$ is relatively closed in $[0,1]$.
\end{theorem}

\begin{proof}
Let $\tau_j\in\mathcal S$ and $\tau_j\to\tau_*$. By the compactness argument following Lemma~\ref{lemma 8.2}, there exists a subsequence, still denoted by $u_j$, converging as in \eqref{8-7} to a profile $u_*$ which solves \eqref{8-8} and satisfies \eqref{8-9}. Moreover, Lemmas~\ref{lemma 8.3}--\ref{lemma 8.5} and Proposition~\ref{proposition 8.2} show that
\[
 (u_*)_{x_1}>0,\qquad u_*(-\infty,y)=0,\qquad
 u_*(+\infty,y)=1.
\]
Strict axial monotonicity and the two end states imply $0<u_*<1$.
Thus $u_*$ is a normalized cylindrical wave front at parameter $\tau_*$,
and $\tau_*\in\mathcal S$.
\end{proof}

\begin{proof}[Proof of Theorem~\ref{theorem 1.1}]
By Theorem~\ref{theorem 8.1}, $0\in\mathcal S$. By Theorem~\ref{theorem 7.3}, $\mathcal S$ is relatively open, and by Theorem~\ref{theorem 8.2}, it is relatively closed in $[0,1]$. Since $[0,1]$ is connected, we obtain
\[
 \mathcal S=[0,1].
\]
In particular, $1\in\mathcal S$, which gives the desired cylindrical wave front. The speed is given by \eqref{1-6}. Theorem~\ref{theorem 4.4} and Lemma~\ref{lemma 4.1} give strict axial monotonicity, and the two end states then imply $0<u<1$. Uniqueness up to translation follows from Theorem~\ref{theorem 4.5}, while Theorems~\ref{theorem 3.1}--\ref{theorem 3.2} provide the precise endpoint asymptotics.
\end{proof}

\paragraph{Acknowledgments.}
This work was carried out while Y.~Cai was visiting McGill University as a Ph.D. trainee supported by the China Scholarship Council (CSC No.~202506170047). Y.~Cai thanks McGill University for its hospitality and the CSC for financial support. The research of C.~Liu was partially supported by the Science and Technology Development Plan Project of Jilin Province, China (No.~20250102009JC). The research of M.~Mei was partially supported by NSERC of Canada Grant RGPIN-2022-03374 and the National Natural Science Foundation of China (No.~W2431005).

\paragraph{Declaration.} This is an original study, no AI is applied for mathematical ideas and proofs.

\end{document}